\documentclass[11pt,a4paper,reqno]{amsart}
\usepackage[margin=29mm,top=26mm,bottom=26mm,headheight=14pt,headsep=13pt]{geometry}
\usepackage[T1]{fontenc}
\usepackage{amsaddr}
\usepackage{lmodern,mathtools,amssymb,booktabs,microtype,enumitem}
\usepackage{xcolor}
\definecolor{refblue}{HTML}{153D60}
\usepackage[pdfencoding=auto,colorlinks=true,linkcolor=refblue,citecolor=refblue,
 urlcolor=refblue,bookmarksnumbered,pdfdisplaydoctitle,
 pdftitle={The independence ratio of random regular graphs and the limits of factors of iid (extended version)},
 pdfauthor={Endre Csóka, Viktor Harangi},
 pdfsubject={Probabilistic combinatorics. Extended version},
 pdfkeywords={Random regular graph, independent set, factor of iid, local algorithm},pdflang={en}]{hyperref}
\usepackage{bookmark}
\allowdisplaybreaks[2]
\setlist{itemsep=1pt,topsep=3pt,parsep=0pt,leftmargin=2em}
\setlist[enumerate]{label=\textup{(\roman*)}}
\numberwithin{equation}{section}
\newtheorem{thm}{Theorem}[section]
\newtheorem{lem}[thm]{Lemma}
\newtheorem{prop}[thm]{Proposition}
\newtheorem{cor}[thm]{Corollary}
\theoremstyle{definition}

\newcommand{\E}{\mathbb E}
\newcommand{\PP}{\mathbb P}
\newcommand{\dd}{\,\mathrm d}
\newcommand{\one}{\mathbf 1}
\newcommand{\eps}{\varepsilon}
\newcommand{\emp}{\varnothing}
\newcommand{\A}{\mathsf A}
\newcommand{\B}{\mathsf B}
\newcommand{\M}{\mathsf M}
\newcommand{\OO}{\mathsf O}
\newcommand{\Ze}{Z_{\mathrm e}}
\newcommand{\sv}{S_{\mathrm v}}
\newcommand{\se}{S_{\mathrm e}}
\newcommand{\cL}{\mathcal L}
\newcommand{\cM}{\mathcal M}
\newcommand{\cV}{\mathcal V}
\newcommand{\F}{\mathcal F}
\newcommand{\Err}{\mathcal D}
\newcommand{\id}{\mathrm{Id}}
\newcommand{\KL}[2]{D_{\mathrm{KL}}(#1\Vert #2)}
\newcommand{\var}{\operatorname{Var}}

\newcommand{\code}[1]{\texttt{#1}}
\newcommand{\lead}[1]{\par\smallskip\noindent\textit{#1.}\enspace}
\newcommand{\HH}{\psi}
\newcommand{\qc}{q_{\mathrm c}}
\newcommand{\cE}{\mathcal E}
\newcommand{\bA}{\overline A}
\newcommand{\bB}{\overline B}
\newcommand{\bV}{\overline v}
\newcommand{\norm}[1]{\lVert #1\rVert}
\newcommand{\NN}{\mathcal N}
\begin{document}
\title[Independent sets on random regular graphs]{The independence ratio of random regular graphs\\ and the limits of factors of iid}
\author[E. Csóka and V. Harangi]{%
  Endre Csóka\textsuperscript{1} and Viktor Harangi\textsuperscript{1,2}}
\address{\footnotesize
  \textsuperscript{1}\,Alfréd Rényi Institute of Mathematics, Budapest, Hungary\\
  \textsuperscript{2}\,ELTE Eötvös Loránd University, Budapest, Hungary}
\thanks{Endre Csóka and Viktor Harangi were supported by NRDI grant KKP~138270.}
\begin{abstract}
We prove that the limiting independence ratio $\rho_d$ of a random
$d$-regular graph equals the 1-RSB prediction for every $d\ge20$. This was
previously established by Ding, Sly and Sun for sufficiently large $d$.
For $3\le d\le19$, the 1-RSB prediction is known to be a strict upper bound on $\rho_d$.
We also prove that for every $d\ge18$, $\rho_d$ is strictly larger than the
supremum of the densities of factor-of-iid independent sets on the infinite
$d$-regular tree.

With many of the crucial ideas already present in our earlier work, we used AI to develop new arguments and complete the proofs of the main results.
\end{abstract}
\maketitle

\section{Introduction}

Fix an integer $d\ge3$. For $n>d$ with $nd$ even, let $G_{n,d}$ be chosen uniformly from the simple $d$-regular graphs on $\{1,\ldots,n\}$. Write $I(G)$ for the maximum cardinality of an independent set in $G$. By the interpolation theorem of Bayati, Gamarnik and Tetali \cite[Theorem~3]{BGT}, there is a constant $\rho_d$ such that
\[
                  I(G_{n,d})/n\xrightarrow{\PP}\rho_d \qquad(n\to\infty).
\]

Following \cite[Eq.~(2)]{H}, we write the factorized one-step replica symmetry breaking (1-RSB) prediction for the limiting independence ratio $\rho_d$ as
\begin{equation}\label{eq:var}
 A_d=\min_{\substack{\lambda>1\\0\le u\le1}}
 \frac{\log\!\big(1+(\lambda-1)(1-u)^d\big)
        -\tfrac d2\log\!\big(1-(1-\lambda^{-1})u^2\big)}
      {\log\lambda}.
\end{equation}
Lelarge and Oulamara \cite[Section~3.2]{LO} proved that $\rho_d\le A_d$ for all $d\ge3$.

\begin{thm}\label{th:exact}
For every $d\ge20$ we have $\rho_d=A_d$. In particular,
\[
                 0.19480887448551<\rho_{20}<0.19480887448552 .
\]
\end{thm}

This proves the conjecture of Barbier, Krzakala, Zdeborov\'a and Zhang \cite{BKZZ} on the maximum density of an independent set. Together with Harangi's bound $\rho_d<A_d$ for $3\le d\le19$ \cite{H}, Theorem~\ref{th:exact} shows that the 1-RSB bound is sharp if and only if $d\ge20$.

Let $T_d$ be the infinite $d$-regular tree and fix $o\in V(T_d)$. A \emph{factor-of-iid independent set} is a random independent set $J\subseteq V(T_d)$ obtained as an $\operatorname{Aut}(T_d)$-equivariant measurable function of iid uniform $[0,1]$ labels on the vertices. Let $L_d=\sup_J\PP(o\in J)$, where the supremum is over all such $J$. Approximation by finite-radius rules gives $L_d\le\rho_d$ for every $d\ge3$ (Section~\ref{sec:stars}).

\begin{thm}\label{th:iid}
For every $d\ge18$ we have $L_d<\rho_d$. In particular,
\begin{align*}
 L_{18}&<0.2068029<0.206803\le\rho_{18}<A_{18},\\
 L_{19}&<0.20058705<0.2005952\le\rho_{19}<A_{19}.
\end{align*}
\end{thm}

For $3\le d\le17$, we have $L_d\le\rho_d<A_d$, but it remains open whether $L_d<\rho_d$. Tables~\ref{tab:lower}--\ref{tab:factors} compare the bounds by method.

\subsection{Previous work}\label{sec:history}
The complement of a maximum independent set is a minimum vertex cover. In 2005, Rivoire \cite{Riv} obtained a population dynamics estimate for the minimum vertex cover density in degree three. In terms of independent sets, his estimate was $0.45076\pm0.00007$ (as reported in \cite[Section~1.4]{H}), suggesting that $\rho_3$ might be smaller than $A_3\simeq0.45086$. In 2009, Zhang, Zeng and Zhou \cite[Fig.~8]{ZZZ} compared the stability of the finite- and zero-temperature cavity solutions for vertex cover in degrees $5$ and $20$.

\lead{The 1-RSB prediction}
In June 2013, Barbier, Krzakala, Zdeborov\'a and Zhang \cite[Sections~1.2.2 and~3]{BKZZ} predicted the threshold $d=20$ from a stability analysis of the hard-core model. Their type-II stability test, which they attribute to Rivoire, measures the propagation of a perturbation of a single message on the tree. At the predicted maximum density the 1-RSB solution passes this test for $d\ge20$ and fails it for $3\le d\le19$. They conjectured that $\rho_d=A_d$ for $d\ge20$ and predicted further replica symmetry breaking at high fugacity for $3\le d\le19$. This instability suggested that $\rho_d<A_d$ in the latter range \cite[Section~3.1]{H}, although the stability test alone yields no such bound.

\lead{Rigorous bounds}
In their October 2013 preprint, Ding, Sly and Sun \cite{DSS} proved that $\rho_d=A_d$ for all sufficiently large $d$, without specifying a threshold. They also determined the logarithmic correction to $nA_d$ and proved tightness of the fluctuations about the corrected value. Theorem~\ref{th:exact} extends their result for the limiting ratio to the full conjectured range.

Barbier et al.\ \cite[Section~1.2]{BKZZ} observed that interpolation gives the upper bound $\rho_d\le A_d$. Lelarge and Oulamara \cite[Section~3.2]{LO} derived this bound for every $d\ge3$ from a general interpolation inequality. In a preprint posted in April 2022 and published in 2023, Harangi \cite[Sections~4--5]{H} proved $\rho_d<A_d$ for all $3\le d\le19$ by considering more general trial distributions. In degrees $17$ and $19$ the improvement follows from his extended one-step bound, denoted by $1^{+}$-RSB. Appendix~\ref{ap:strict} gives a short proof of Harangi's strict inequality using a perturbation of his three-atom bound.

\lead{Factors of iid}
Lyons and Nazarov \cite[Introduction]{LN} report a 2009 conjecture of B.~Szegedy that the attainable densities of independent sets on random regular graphs coincide with those of factors of iid on the tree. In particular, this would give $L_d=\rho_d$. Gamarnik and Sudan \cite{GS} proved $L_d<\rho_d$ for all sufficiently large $d$ by coupling two runs of a local algorithm. As $d\to\infty$, the bounds of Bollob\'as and Frieze--{\L}uczak \cite{Bol,FL} give $\rho_d\sim 2\log(d)/d$, whereas the construction of Lauer and Wormald \cite{LW} and the upper bound of Rahman and Vir\'ag \cite{RV} give $L_d\sim\log(d)/d$.

Gerencs\'er and Harangi \cite[Theorems~4.3, 5.2 and~12.1]{GH} combined the second moment method with local improvements to obtain lower bounds on $\rho_d$. They proved $L_d<\rho_d$ for every $d\ge403$. Their construction yields a spatial Markov property for the indicator process of an independent set. The Markov property in Theorem~\ref{th:markov} concerns a marking that also records possible exchanges in an asymptotically maximum independent set.

For $d=18,19$, proving $L_d<A_d$ would not suffice for Theorem~\ref{th:iid}, since $\rho_d<A_d$. In both cases we give a lower bound on $\rho_d$ that exceeds our upper bound on $L_d$.

\subsection{The root formula}\label{sec:expression}
Put $D=d-1$. For $0<q<1$, write
\begin{equation}\label{parameters}
\begin{aligned}
 y&=1-q, & t&=y^D, & \lambda&=\frac{q(1-t)}{yt},\\
 c&=1-\lambda^{-1},& Z&=1+q-t,& \Ze&=1-cq^2 .
\end{aligned}
\end{equation}
Define
\begin{equation}\label{dss}
 \alpha(q)=\frac{q(1-t+dt/2)}{Z},\qquad
 f(q)=\log Z-\frac d2\log\Ze-\alpha(q)\log\lambda .
\end{equation}
Let $q_*$ be the unique zero of $f$ with $\lambda>1$. Then
\begin{equation}\label{eq:target}
                   A_d=\alpha(q_*).
\end{equation}
Indeed, for fixed $\lambda>1$ the minimum in $u$ in \eqref{eq:var} occurs at the $q$ in \eqref{parameters}. At that point the numerator is $\log Z-\tfrac d2\log\Ze$. Minimizing over $\lambda$ gives $f(q)=0$. Appendix~\ref{ap:roots} proves uniqueness and \eqref{eq:target}. The identities $\Ze=(1-cq)Z$ and $\alpha(q)=(qy+dq^2/(2\lambda))/\Ze$ recover the parametrization in the introduction to \cite{DSS}. All logarithms are natural.

\lead{The stability test in these variables}
The left side of the type-II test in \cite[Eq.~(19)]{BKZZ} is
\begin{equation}\label{eq:typeII}
 \chi_d=\frac{D^2}{\lambda}\left(\frac{q_*}{1-q_*}\right)^2
       =\frac{D^2 q_*(1-q_*)^{D-1}}{1-(1-q_*)^D},
 \qquad \lambda=\lambda(q_*).
\end{equation}
The type-II stability condition is $\chi_d<1$. Appendix~\ref{ap:roots} proves $\chi_d>1$ for $3\le d\le19$ and $\chi_d<1$ for $d\ge20$. In particular,
\[
  1.00181<\chi_{19}<1.00182,\qquad
  0.99141<\chi_{20}<0.99142 .
\]
The same quantity enters two distinct arguments. Along the perturbation of Harangi's three-atom bound in Appendix~\ref{ap:strict}, the first derivative vanishes and the second derivative has the sign of $1-\sqrt{\chi_d}$. Hence $\chi_d>1$ implies $\rho_d<A_d$. Under the Markov law associated with $q_*$, the expected number of continuations from a given free endpoint through $k$ successive free pairs is $\chi_d^k$. For $\chi_d<1$ this tends to zero, a fact used in the proof of the matching lower bound in Sections~\ref{sec:lower}--\ref{sec:finish}.

\subsection{Local algorithms}
The following consequence of Theorem~\ref{th:iid} applies to local algorithms whose radius $r_n$ may grow with $n$.

\begin{cor}\label{cor:local}
Suppose each vertex of $G_{n,d}$ applies the same rule to the rooted isomorphism class of its iid-labelled ball of radius $r_n$, where $D^{2r_n}=o(n)$. The rule may depend on $n$. If the output $J_n$ is independent with high probability and $d\ge18$, then for some $\eps_d>0$ depending only on $d$,
\[
             \PP\big\{|J_n|\le I(G_{n,d})-\eps_d n\big\}\longrightarrow1 .
\]
\end{cor}
\begin{proof}
A uniform vertex has a tree ball of radius $r_n+1$ except with probability $O_d(D^{2r_n}/n)$. Two independently chosen uniform vertices have disjoint tree balls of that radius with the same error bound. Indeed, exposing the balls in the configuration model uses $O_d(D^{r_n})$ slots, and each new partner has probability $O_d(D^{r_n}/n)$ of causing a collision. Conditioning on simplicity preserves the bounds \cite{W}.

Let $p_n$ be the probability that the rule selects the root of $T_d$. A conflict with a neighbour is visible within radius $r_n+1$, so on the tree its probability is $o(1)$ by the hypothesis on $J_n$. Erase every selected vertex with a selected neighbour. This gives an independent factor, whence $p_n\le L_d+o(1)$. The one- and two-root estimates give $\E|J_n|/n=p_n+o(1)$ and $\var(|J_n|/n)=o(1)$. Take $\eps_d=(\rho_d-L_d)/2$.
\end{proof}

\subsection{Plan of the proof}
\lead{Frozen configurations}
Following Ding, Sly and Sun \cite{DSS}, we successively pair vertices of an independent set with neighbours that can replace them. We call these pairs \emph{free} and forget which endpoint was chosen. The unpaired vertices of the independent set are called \emph{fixed}. The resulting \emph{frozen configuration} is specified by a local pattern, called a star, at each vertex. The order in which the pairs are formed imposes a constraint on the edges between them. Counting configurations subject to this constraint recovers $\rho_d\le A_d$ for $d\ge20$ and determines the star distribution in the case of equality (Sections~\ref{sec:stars} and~\ref{sec:rate}). For $d\ge20$, Theorem~\ref{th:markov} identifies the local limit of these markings for asymptotically maximum independent sets on typical random regular graphs. In this limit the branches are independent conditional on the central star. For $3\le d\le19$ no Markov law in the family associated with \eqref{eq:pq} can occur as such a limit.

\lead{The factor bound}
We use the coupling of Gamarnik and Sudan \cite{GS}. Given a finite-radius rule, we apply it to two labellings, the second obtained from the first by independently resampling each label with probability $\theta$. As $\theta$ varies from $0$ to $1$, the joint star law after a fixed number of pairing rounds varies continuously from the diagonal coupling to the product coupling. For $d\ge20$, if $L_d=\rho_d=A_d$, approximation by finite-radius rules would yield limiting couplings at every sufficiently small positive distance from the product coupling. This contradicts Lemma~\ref{lem:isolate}, which shows that the product coupling is isolated among reversible couplings of nonnegative exponential rate. For $d=18,19$ we exclude a specific intermediate value of the probability that the root is fixed in both copies (Section~\ref{sec:local}).

\lead{The lower bound}
We sample a pairing together with a marking whose star frequencies are close to a prescribed law. We allow a small proportion of incompatible edges. As this proportion tends to zero, we show that the marking yields an independent set of the required density up to a vanishing error. To transfer this bound to the uniform pairing model, exponential concentration reduces the problem to proving that the relative entropy per vertex of the pairing law with respect to the uniform law tends to zero. We bound this entropy using conditionally independent copies of the marking given the pairing. A reversible change of partners at a uniform vertex yields a distributional equation for the conditional probabilities (Sections~\ref{sec:lower} and~\ref{sec:entropy}). In Section~\ref{sec:finish} we verify the resulting criterion at $A_d$ for $d\ge20$ and at the lower bounds of Theorem~\ref{th:iid} for $d=18,19$.

The proof is computer-assisted. Appendices~\ref{ap:roots}--\ref{ap:switch} supply the auxiliary arguments for the main theorems. Appendices~\ref{ap:further}--\ref{ap:rigidity} of this extended version study the other solutions of the distributional equation and the equality cases in the interpolation bounds. Appendix~\ref{ap:bounds} compares lower and upper bounds. Appendix~\ref{ap:check} describes the certificates and their verification by integer arithmetic.

\section{Frozen configurations}\label{sec:stars}

\subsection{Local optimality}
The upper bounds for $\rho_d$ and $L_d$ start from the same observation. Both optima admit a description on $T_d$ in which a local change cannot improve the density.

A marked graph sequence converges locally if the law of the marked ball about a uniform vertex converges at every fixed radius. We call the sequence \emph{locally tree-like} if the unmarked limit is $T_d$. Randomly identifying each tree ball with a ball in $T_d$ gives an automorphism-invariant limit. We use two types of invariant independent sets on $T_d$.
\begin{enumerate}
\item A process of maximum density in the weak closure of the laws of finite-radius independent set factors. We call such a process a \emph{factor optimizer}.
\item A local limit of asymptotically maximum independent sets on locally tree-like $d$-regular graphs $G$. These are sets of size $I(G)-o(|V(G)|)$.
\end{enumerate}
In (i) we take the closure of the output laws, with no labels retained. It is compact since the output alphabet is finite, and the density is continuous. Its maximum equals $L_d$. Indeed, condition a factor's root bit on the labels within radius $r$ and round the conditional mean to the nearer bit. As $r\to\infty$ the error probability tends to zero by martingale convergence. Erase every selected vertex with a selected neighbour. This gives independent sets and increases the error probability by at most a factor $d+1$, since an error after erasure requires a rounding error within distance one. Every fixed-radius independent rule transfers to $G_{n,d}$ by using it on tree balls and erasing conflicts. Its density converges by the two-root estimate in Corollary~\ref{cor:local}. This also proves $L_d\le\rho_d$ for all $d\ge3$.

\lead{Local optimality}
In either case no equivariant measurable operation on the marked tree can produce an independent set of higher density, even with fresh iid labels. Approximate the operation by a fixed-radius rule and erase conflicts as above. In (i) the rule preserves the closure, since fresh labels can be generated from independent coordinates of the original labels. In (ii) apply the rule on tree balls in the finite graph, return zero elsewhere and erase conflicts. Local convergence transfers any strict gain in expected density to the finite graphs, contradicting asymptotic maximality.

In particular, there is almost surely no finite improvement. Otherwise an improvement inside a ball of some fixed radius $k$ is possible at the root with positive probability. Keep eligible centres whose fresh label is smallest within distance $2k+1$, breaking ties between improvements with extra labels. The changes are disjoint and noninteracting. By mass transport, their density gain is at least the positive density of retained centres. We use throughout that expected mass sent from the root equals expected mass received there for any invariant nonnegative transport. This follows by interchanging two vertices in $T_d$ and summing.

\subsection{Pairing and peeling}
Fix an independent set $I$ as in (i) or (ii). We want to retain the size of $I$ while forgetting choices that can be reversed. Initially call all vertices of $I$ \emph{fixed}. In each round, each unpaired vertex outside $I$ with exactly one remaining fixed neighbour requests that neighbour. Pair the applicant and its neighbour and call both vertices \emph{free}. All requests in a round are made simultaneously.

Why is this rule unambiguous? No unpaired vertex outside $I$ can have zero remaining fixed neighbours, and no fixed vertex can have two applicants. In the first case add the outside vertex, and in the second replace the common neighbour by both applicants. To remove an obstruction from a previously paired vertex of $I$, switch its pair to its other end. This can only create obstructions from strictly earlier rounds, since the newly used end had a unique fixed neighbour at its round. Distinct branches cannot meet or have a cross-edge on a tree. We would obtain a finite improvement. The statuses stabilize pointwise, and every unpaired vertex outside $I$, called \emph{blocked}, has at least two final fixed neighbours.

On a finite graph accept one request at each requested vertex, breaking ties by independent labels. After any finite number of rounds the free pairs are \emph{peelable}. This means that the pairs can be removed one by one so that one end of the pair being removed has no neighbour in any other remaining pair. Indeed, take the reverse order of formation. The original inside end has no neighbour among other inside ends. An applicant accepted in the same or an earlier round could not have been adjacent to it, since the applicant had only its own partner as a fixed neighbour.

Conversely, given a peeling order, select the exposed end of each removed pair. The earlier selected end has no neighbour in any later pair. We can therefore recover an independent set of the original size from the fixed vertices and the unoriented pairs.

\subsection{Encoding a star}
Number the $d$ half-edges at each vertex, calling them slots. On the tree use independent uniform numberings. Place a bit in each direction along an edge. A vertex receives ones on the slots indexed by $S\subseteq[d]$. A legal star sends a one on slot $i$ exactly when all \emph{other} incoming bits are zero. The letter on that slot and the score of the star are
\[
  E_i(S)=(\one_{\{S\subseteq\{i\}\}},\one_{\{i\in S\}}),\qquad
  w(S)=\one_{\{S=\emp\}}+\tfrac12\one_{\{|S|=1\}}.
\]
We write $\A=10$, $\B=01$, $\M=11$, $\OO=00$, and $\bar e$ for reversal of the two bits of $e$. Letters across an edge must be reversals. In the configuration above, put $\A$ on all fixed slots, $\B$ opposite them, $\M$ on both ends of a pair edge, and $\OO$ elsewhere. Free vertices have no fixed neighbours. The three types of legal stars are therefore
\[
\begin{array}{cclc}
\toprule
  &S&\text{letters}&w(S)\\
\midrule
 \text{fixed}&\emp&d\text{ copies of }\A&1\\
 \text{free}&\{i\}&\M\text{ at }i,\ \OO\text{ elsewhere}&1/2\\
 \text{blocked}& |S|\ge2 &\B\text{ on }S,\ \OO\text{ elsewhere}&0\\
\bottomrule
\end{array}
\]
Each free pair contributes a total score of one. Thus $\E w(S)$ at the root equals the original density, by mass transport within pairs. After finitely many rounds an unpaired vertex outside $I$ can still have fewer than two fixed neighbours. Record such exceptions by their full vectors of $\B,\OO$ letters, with score zero. Their limiting density vanishes as the number of rounds grows.

\subsection{Counting types}
A \emph{type} is the empirical distribution of the words at the vertices, where a word lists the letters on a star in slot order. We also use tuples of words to study several markings of the same graph. For a law $P$ of words or tuples let $r_P$ be the law of the letter or tuple of letters at a uniform common slot. Call $P$ \emph{reversible} if $r_P$ is invariant under simultaneous reversal of the letters. This is necessary for the slots to be matched. Write $H$ for entropy in nats and set
\begin{equation}\label{eq:rate}
              \Gamma(P)=H(P)-\tfrac d2 H(r_P).
\end{equation}
In the configuration model we pair the $dn$ numbered slots uniformly. The expected number of compatible markings of a feasible empirical type $P$ is $\exp\{n\Gamma(P)+O(\log n)\}$. Assign the words by a multinomial coefficient. Two different reversed letters each occurring $k$ times contribute $k!$ bijections. A self-reversed letter occurring an even $k$ times contributes $(k-1)!!$. Divide by $(dn-1)!!$ and use Stirling's formula. This applies to any fixed finite alphabet, including exceptional words.

We will use this count to rule out limiting types with $\Gamma(P)<0$. Since the number of types is polynomial, with high probability no type of expected count below $e^{-\sqrt n}$ occurs. The same argument applies if we count only markings with a prescribed property. Conditioning on simplicity preserves these high probability events \cite{W}.

Here and below we use the following order of limits.
\begin{enumerate}
\item For a factor optimizer, first use a fixed finite-radius rule and a fixed number of pairing rounds. Empirical frequencies converge in probability to the tree frequencies by Corollary~\ref{cor:local}. Next take rules approaching the optimizer. Finally let the number of rounds tend to infinity.
\item In the counting arguments for (ii), we restrict to \emph{typical} $G_{n,d}$. This means that we impose graph events of probability tending to one on which the graph is locally tree-like, $I(G_{n,d})/n\to\rho_d$ and the type exclusions hold for all markings. A diagonal choice accommodates the countably many fixed radii, tolerances and restrictions used below. Take subsequential local limits of the original sets, then increase the number of rounds.
\end{enumerate}
\lead{Numbering the slots}
For (ii) the independent sets may be chosen after seeing the entire graph. We explain why the counting argument still applies with independent uniform slot numbers in the limit. Conditional on the simple graph, the configuration model numbers the slots by independent uniform permutations. On a set of graphs of probability tending to one, the conditional probability of any failure of the type exclusions is $o(1)$, by Markov's inequality. Now fix any marking on such a graph. For fixed radius, every numbered ball frequency has conditional variance $O_d(1/n)$, since disjoint balls use independent permutations. Thus we can choose a numbering satisfying the exclusions and approximating the uniformly numbered ball laws. The choice may depend on the marking.

In both cases a fixed number of rounds is local, with no ties in the limiting tree process. Continuity of entropy now gives $\Gamma(P)\ge0$ for the final star law. The same reasoning applies to joint laws of local rules, as in the entropy inequalities of \cite{CHV,BBS}.

\section{The cost of orienting the pairs}\label{sec:rate}

The known bound $\rho_d\le A_d$ controls the density. To prove the factor gap we also need the star law in the equality case. For either limiting process of Section~\ref{sec:stars}, we first count legal markings at a given density, then estimate how many of them admit a peeling order.

Let $\alpha$ be the mean score, and $M$ the density of free pairs, counted once each. Thus the densities of fixed, free and blocked vertices are $\alpha-M$, $2M$ and $1-\alpha-M$. Put
\begin{equation}\label{eq:masses}
  h=1-2\alpha,\qquad a=\alpha-M,\qquad m=2M/d,\qquad o=h+Dm .
\end{equation}
The letter law at a uniform slot is $r=(o,a,a,m)$ in the order $\OO,\A,\B,\M$. The two copies of $a$ count the two orientations of an edge incident to a fixed vertex, while $m$ counts the two slots of each pair edge.

We have $h>0$. Indeed, $\alpha\le\rho_d\le1/2$ by transfer and regularity. At density $\alpha$ the ordinary first moment for independent sets has exponential rate
\[
  \tfrac d2H(\alpha,\alpha,1-2\alpha)-D H(\alpha,1-\alpha).
\]
This follows by matching all selected slots to unselected ones, and the rate at $\alpha=1/2$ is negative.

\subsection{The entropy maximizer at given pair density}
Blocked words have total mass $h+a$ and contribute $da$ incoming ones per vertex. Their conditional mean size $da/(h+a)$ is at least two, so $a/h\ge2/(d-2)$. In the interior define
\begin{equation}\label{eq:params}
  B(x)=(1+x)^D-1,\qquad z=\frac{Dx}{B(x)},\qquad
  \frac ah=\frac{x}{1-z},\qquad C=\frac a{xB(x)},\qquad s=\frac{Dm}{o}.
\end{equation}
The maximum-entropy star law with these data is
\begin{equation}\label{eq:family}
       p(\emp)=a,\qquad p(\{i\})=m,\qquad p(S)=Cx^{|S|}\quad(|S|\ge2).
\end{equation}
Indeed, $C((1+x)^d-1-dx)=h+a$, and the mass of blocked words containing a given slot is $CxB(x)=a$. The conditional mean size of a blocked word increases from $2$ to $d$ as $x$ increases from zero to infinity, since its derivative in $\log x$ is its variance. Hence $x$ is unique and $x/(1-z)$ increases strictly. On blocked words $\log p$ is affine in $|S|$, and it is constant on singletons. Consequently $\E_P\log p=\E_p\log p$ for every reversible law $P$ with these parameters. The edge law is also fixed. With $\psi(u)=u\log u$, $\psi(0)=0$, this gives
\begin{align}
 \Gamma(P)&=\Sigma-\KL{P}{p},\notag\\
 \Sigma=\Gamma(p)&=D\psi(a)-M\log m-(h+a)\log C-da\log x+\tfrac d2\psi(o)
                 \label{eq:Sigma}
\end{align}
Here $\KL{P}{p}=\sum_S P(S)\log(P(S)/p(S))$. We use continuous limits at the boundary.

There are two natural conditional probabilities under $p$. At an $\OO$ slot the chance of a free star is $s$, and at a $\B$ slot the chance of a blocked word of size precisely two is $z=DCx^2/a$. Thus $s$ controls the continuation of free pairs and $z$ that of paths through blocked vertices with two fixed neighbours. When $s=z$, solving \eqref{eq:params} gives
\begin{equation}\label{eq:pq}
 p_q(S)=\frac{\lambda^{\one_{\{S=\emp\}}}q^{|S|}y^{d-|S|}}Z,\qquad
 q=\frac{x}{1+x}.
\end{equation}
Here $y,t,\lambda,Z,\Ze$ are as in \eqref{parameters}. The edge distribution is that of two independent Bernoulli$(q)$ bits with the weight of $11$ divided by $\lambda$, then normalized by $\Ze$. In particular $a=q(1-t)/Z$, $m=qt/Z$. The two functions in \eqref{dss} are exactly the density and the exponential rate of this law,
\[
           \E_{p_q}w=\alpha(q),\qquad \Gamma(p_q)=f(q).
\]

\begin{lem}[Peeling bound]\label{lem:rate}
For both processes in the counting argument, the limiting star law $P$ satisfies
\begin{equation}\label{eq:necessary}
   0\le \Gamma(P)+dh\,\ell_D\big(M/(dh)\big)
      \le \Sigma+dh\,\ell_D\big(M/(dh)\big)=:\mathcal U(\alpha,M),
\end{equation}
where
\[
 \ell_D(\zeta)=\min_{v\ge0}\tfrac12\big[v+2\zeta\log(1+Dv)-(1+2D\zeta)\log(1+v)\big].
\]
The correction is strictly negative precisely when $Ds>1$.
\end{lem}
\begin{proof}
Fix a finite star array, allowing exceptions, and the matching of its $\M$ slots. We count in the unconditioned configuration model. Given compatibility, the $\OO$ slots are paired uniformly. Each of the $j$ free pairs has $D$ such slots at each end. The remaining $\OO$ slots are exterior to the free pairs. Their number is $K=dn-2di$ for an original set of size $i$. Indeed, subtract $2d(i-j)$ slots on edges incident to fixed vertices and $2dj$ slots for the pair edges and the free $\OO$ slots. Lemma~\ref{lem:delete} and its first application in Appendix~\ref{ap:delete} bound the probability of a successful slot deletion by
\[
                (K+2Dj+1)\exp\{K\ell_D(j/K)\}.
\]
Every simple peelable configuration passes this test. We count successes over all pairings and divide by the probability of simplicity only at the end. This costs a bounded factor for fixed $d$ and does not change the rate. Now $K/n\to dh$, $j/n\to M$, so the type exclusion in Section~\ref{sec:stars} and continuity yield \eqref{eq:necessary}. The minimizer is $v=(2(D-1)\zeta-1/D)_+$, which is positive just when $Ds>1$.
\end{proof}

\subsection{Optimization}
Write $V=\alpha/h$, $u=M/h$, $J(v)=v(1-v)^{D-1}$, and
\[
     A(x)=x/(1-z)=V-u,\qquad
     s=\frac{2Du}{d+2Du},\qquad u_c=\frac{d}{2D(D-1)} .
\]
At fixed $V$, we have $0\le u\le V-2/(d-2)$. Differentiating \eqref{eq:Sigma} cancels the terms from the variation of $x$ by the mean constraint, and gives
\[
    \partial_u(\Sigma/h)=\log\frac{C x^d o^D}{a^D m}=\log\frac{J(z)}{J(s)}.
\]
At $\zeta=u/d$ the derivative $\ell_D'(\zeta)$ is $\log[(1+Dv)/(1+v)^D]$ at the minimizer. Therefore
\begin{equation}\label{eq:opt}
     \partial_u(\mathcal U/h)
             =\log\frac{J(z)}{J(\min\{s,1/D\})}.
\end{equation}
Indeed for $u>u_c$ the minimizer is $v=2(D-1)u/d-1/D$ and $(1+Dv)/(1+v)^D=J(s)/J(1/D)$. Thus the correction replaces $s$ by $1/D$ as soon as $u$ exceeds $u_c$. Above $u_c$ the derivative is strictly negative except possibly at one point, since $J$ is maximal at $1/D$ and $z$ increases with $u$.

We record the parameter estimates used below. Their proof, including the location of the zero, is in Appendix~\ref{ap:roots}.
\begin{lem}\label{lem:params}
Let $x_c$ be the positive solution of $(1+x_c)^D=1+D^2x_c$, and $\qc=x_c/(1+x_c)$. Thus $Dz=1$ at $\qc$. Then $\alpha$ is strictly increasing and $f$ strictly decreasing on $[\qc,1)$. For $d\ge20$ we have $\qc<q_*<2\log(d)/d$ and at $q=q_*$,
\begin{equation}\label{eq:stable}
 q<1/4,\qquad \lambda>27,\qquad
 D^2g<1,\qquad Dj^2<1,\qquad g=m/o,\quad j=q/(1-t).
\end{equation}
For $3\le d\le19$ we have $f(\qc)<0$ and $q_*<\qc$.
\end{lem}

\begin{prop}\label{prop:upper}
For $d\ge20$ the density in either application of Lemma~\ref{lem:rate} is at most $A_d$. Equality forces the one-star law $p_*=p_{q_*}$.
\end{prop}
\begin{proof}
Suppose $\alpha\ge A_d$. The curve $s=z$ has
\[
    V=V_1(x)=A(x)+\frac{dz}{2D(1-z)}
          =\frac{\alpha(q)}{1-2\alpha(q)} .
\]
By Lemma~\ref{lem:params} this is strictly increasing on $[x_c,\infty)$ and $V>V_1(x_c)=A(x_c)+u_c$. On $[0,u_c]$ we thus have $x>x_c$ and $z<1/D$. The sign in \eqref{eq:opt} is the sign of $z-s$, or equivalently of $V_1(x)-V$. It changes exactly once from positive to negative as $u$ increases. Above $u_c$ the rate decreases. Hence the unique maximum is attained on $s=z$ with $\alpha(q)=\alpha$, $q\ge q_*$. There the correction vanishes and $\mathcal U=f(q)\le0$. Both \eqref{eq:necessary} and \eqref{eq:Sigma} must be equalities, forcing $q=q_*$ and $P=p_*$.
\end{proof}

\section{The local limit and the factor bound}\label{sec:local}

\subsection{The Markov law}
Given a slot-symmetric star law $p$ with reversible edge law $r$, let $\mathcal T(p)$ be the following process on $T_d$. Condition on the independent uniform numbering of all slots. Draw the root star from $p$. Given this star, grow the $d$ branches independently. The only information passed along an edge is its letter. Across a slot with letter $e$, sample the next star from $p$ conditioned to have $\bar e$ at the returning slot, then continue independently in its forward branches. In particular, if $v_i$ is the neighbour at slot $i$ and $j_i$ its returning slot, then
\[
  \PP\{S_{v_i}=s_i,\ 1\le i\le d\mid S_0=s_0\}
   =\prod_{i=1}^d p\big(s_i\mid E_{j_i}=\overline{E_i(s_0)}\big).
\]
Thus for compatible words on any finite connected subtree $W$,
\begin{equation}\label{eq:markov}
   \PP_{\mathcal T(p)}\{S_v=s_v,\ v\in W\}
      =\frac{\prod_{v\in W}p(s_v)}{\prod_{uv\in E(W)} r(e_{uv})},
\end{equation}
where $e_{uv}$ is the letter at either end of the edge. The denominator accounts for conditioning once on each edge. Incompatible patterns and patterns using a letter of zero marginal have probability zero. By reversibility the expression is independent of the starting vertex.

\begin{thm}\label{th:markov}
For $d\ge20$, the frozen configuration obtained from any local limit of asymptotically maximum independent sets on typical $G_{n,d}$ has law $\mathcal T(p_*)$. For $3\le d\le19$ no law $\mathcal T(p_q)$, $0<q<1$, is such a limit.
\end{thm}

Here freezing is performed in the tree limit. Equivalently, on the finite graphs one first fixes the number of pairing rounds, lets $n\to\infty$ and then increases the number of rounds. The conclusion concerns the stars after the choices within pairs have been forgotten. The exclusion for $d\le19$ is specific to the family \eqref{eq:pq}.

\begin{proof}
For $d\ge20$ the key observation is that the expected number of markings of near-optimal type has arbitrarily small exponential rate, whereas a fixed deviation from the Markov law has exponentially small probability. Use Theorem~\ref{th:exact}, whose proof below is independent of this assertion. By Proposition~\ref{prop:upper} the star marginal is $p_*$ and $\Gamma(p_*)=0$. Fix a radius and an error tolerance. For any assignment of stars with type close to $p_*$, pair compatible letter classes uniformly. Exposure of a fixed ball samples each successive word from the corresponding conditional distribution up to a vanishing error, since every letter class has linear size. The expected empirical ball law is therefore close to \eqref{eq:markov}, uniformly as the type approaches $p_*$. This remains true with a small fraction of exceptional words.

Two possible choices of a partner during exposure can be coupled by switching two edges in the completed pairing, which affects only a bounded number of balls. The exposure martingale and Azuma's inequality, applied to finitely many ball types, bound the probability of a deviation exceeding the tolerance by $e^{-cn}$ with $c>0$ uniform in a sufficiently small type neighbourhood. Shrink the neighbourhood until $\Gamma<c/2$. By \eqref{eq:rate} the expected number of markings in it with bad ball frequencies is $o(1)$. Applying this for all fixed radii and rational tolerances proves the assertion in every subsequential limit. Indeed, for each limit of the original bits, the star type after $k$ rounds tends to $p_*$. For fixed ball radius the probability of a subsequent change is at most the size of the ball enlarged by one layer times the probability of pairing the root after round $k$. This tends to zero by pointwise stabilization. Thus the same limit law holds along every subsequence.

Now suppose that $3\le d\le19$ and that the limit has law $\mathcal T(p_q)$. Consider the auxiliary forest on fixed vertices in Lemma~\ref{lem:forest} below. A blocked star of size two joins its fixed neighbours by one auxiliary edge. Under $\mathcal T(p_q)$ each of the $D$ forward directions independently continues this forest with probability $z$. If $Dz>1$, the associated Galton--Watson process survives with positive probability. With positive probability three infinite branches meet at a fixed root. This contradicts Lemma~\ref{lem:forest}. Thus $Dz\le1$, so $q\ge\qc$ and $\Gamma(p_q)=f(q)\le f(\qc)<0$ by Lemma~\ref{lem:params}, also impossible.
\end{proof}

\subsection{Two runs}
Approximate a factor optimizer by finite-radius independent set rules. Run each rule twice, independently refreshing each input label with probability $\theta$ in the second run, and perform a fixed number of pairing rounds in both runs. Include any tie-breaking randomness in the input. The joint star law varies continuously from the diagonal to the independent coupling, since only finitely many labels enter. Read both outputs in the same independent uniform ordering of the slots. Slot symmetry gives the product law at $\theta=1$. For each $\theta$ the joint law is reversible and has nonnegative rate by \eqref{eq:rate} and local transfer.

We also need a constraint on the joint edge table $Q$. Given the refresh mask, the shared labels and the slot numbering (together denoted by $\mathcal H$), the two letters $E,E'$ at a specified slot are conditionally iid. Thus for every real vector $b$ indexed by the letters,
\[
           b^\top Qb=\E[b(E)b(E')]=\E\big[\E[b(E)\mid\mathcal H]^2\big]\ge0 .
\]
In particular $Q$ is positive semidefinite.

Fix a continuous statistic of the joint star law and a value strictly between its two limiting endpoint values. First choose the number of rounds large, then the approximation sufficiently close for this number of rounds. The two endpoints still straddle the chosen value. The intermediate value theorem supplies a refresh probability giving precisely that value. Along a sequence with the number of rounds tending to infinity, take a subsequential limit of these joint laws. Both marginals then equal the final one-star law. Exchangeability of the two runs, reversibility, positive semidefiniteness and nonnegative rate all persist. This use of the resampling argument of \cite{GS} requires no uniform continuity as the radius grows.

\begin{lem}\label{lem:isolate}
For $d\ge20$ the independent coupling $p_*^{\otimes2}$ is isolated among the reversible couplings of $p_*$ with itself having nonnegative rate.
\end{lem}
\begin{proof}
Let $\Pi$ be a coupling and $Q$ its joint letter law. Write $r=r_{p_*}$. Since $\Gamma(p_*)=0$, the rate is a difference of two mutual informations,
\[
          \Gamma(\Pi)=-\KL{\Pi}{p_*^{\otimes2}}
                            +\tfrac d2\KL{Q}{r^{\otimes2}} .
\]
We show that the cost of correlating stars dominates the gain from correlating letters near the product law.

Write $\Pi=(1+u)p_*^{\otimes2}$. Both single-coordinate conditional means of $u$ vanish. Use the $L^2$ spaces for the product laws on stars and letters. The joint edge law is $(1+Au/\sqrt d)\,r^{\otimes2}$, where $A$ maps into $\cV=L^2_0(r)\otimes L^2_0(r)$, with adjoint
\[
            A^*v(S,T)=d^{-1/2}\sum_{i=1}^d v(E_i(S),E_i(T)).
\]
Indeed, every slot has marginal $r$, so the displayed expression already has zero conditional means. Let $R$ be letter reversal and $\mathcal R=R\otimes R$. Then $Au$ is even under $\mathcal R$. Expanding both relative entropies gives
\[
  \Gamma((1+u)p_*^{\otimes2})
       =-\tfrac12\|u\|^2+\tfrac14\|Au\|^2+O_d(\|u\|^3).
\]

Let $K$ take conditional expectation from another slot given the first. In the order $\A,\B,\M,\OO$, with $g,j$ as in \eqref{eq:stable},
\[
 K=\begin{pmatrix}
 1&0&0&0\\ 0&j&0&1-j\\ 0&0&0&1\\0&j-g&g&1-j
 \end{pmatrix},\qquad AA^*=\id+D K\otimes K .
\]
The $\B$ row conditions $D$ independent bits on at least one success. The last row follows from exchangeability of the slots, which makes $K$ self-adjoint in $L^2(r)$. The second identity separates equal and distinct slot indices. The characteristic polynomial of $RK$ is $(X-1)(X+j)(X^2-g)$. Both operators preserve constants and the centred subspace. By \eqref{eq:stable} the spectral radius of $D(RK)\otimes(RK)$ on $\cV$ is $D\max(j^2,g)<1$.

It remains to show that $\|Au\|^2<2\|u\|^2$ whenever $u\ne0$ and $Au$ is even. Write $\cV_\pm$ for the two eigenspaces of $\mathcal R$, and $\Pi_+$ for projection onto $\cV_+$. The self-adjoint family
\[
          \mathcal R-sD K\otimes K,\qquad 0\le s\le1,
\]
is invertible throughout, as is seen by multiplying by $\mathcal R$ on the left. Its negative index is therefore $\dim\cV_-$ even at $s=1$, where the operator equals $2\Pi_+-AA^*$. If $y=Au\ne0$ were even with $\|y\|^2\ge2\|u\|^2$, every $v=ty+z$, $z\in\cV_-$, would satisfy
\[
       \|A^*v\|^2\ge\frac{\langle u,A^*v\rangle^2}{\|u\|^2}
                   =\frac{t^2\|y\|^4}{\|u\|^2}\ge2\|\Pi_+v\|^2 .
\]
This gives a nonpositive subspace of dimension $\dim\cV_-+1$, a contradiction. Thus the quadratic term is strictly negative in every nonzero admissible direction. Compactness of the unit sphere proves isolation.
\end{proof}

\lead{The gap for $d\ge20$}
Suppose $L_d=\rho_d$. By Theorem~\ref{th:exact}, proved independently in Section~\ref{sec:finish}, we have $\rho_d=A_d$. Proposition~\ref{prop:upper} forces the marginal $p_*$. Use the distance from $p_*^{\otimes2}$ as the statistic. Its limiting value is positive on the diagonal and zero at independence. Choosing an intermediate value inside the isolating neighbourhood contradicts Lemma~\ref{lem:isolate}. Hence $L_d<\rho_d$.

\subsection{The two boundary degrees}
In degrees $18$ and $19$ the product need not have zero rate. We obtain a narrower range of possible pair densities using the following restriction on the fixed vertices.

\begin{lem}\label{lem:forest}
In either locally optimal process of Section~\ref{sec:stars}, join the two fixed neighbours of each blocked vertex having exactly two fixed neighbours. After iteratively deleting vertices of degree at most one from this auxiliary forest, the remainder almost surely has maximum degree at most two.
\end{lem}

The proof in Appendix~\ref{ap:delete} uses an exchange of fixed vertices for the blocked vertices representing auxiliary edges. A branching core would have a positive excess of edges over vertices in density. We thin it so this gain exceeds the cost of conflicts between components. In finite approximations the auxiliary graph can consequently be made acyclic by removing $o(n)$ edges. Its counting cost and the overlap test give the following bounds.

\begin{prop}\label{prop:lowupper}
We have $L_{18}<0.2068029$ and $L_{19}<0.20058705$.
\end{prop}
\begin{proof}
Suppose an optimizer has density at least the indicated bound. Let $a$ be its final fixed density. By Lemma~\ref{lem:band} in Appendix~\ref{ap:overlap}, the overlap
\[
                        \xi(a)=2a_ca-a_c^2+\Delta
\]
lies strictly between $a^2$ and $a$, with $(a_c,\Delta)=(0.1875,0.0133)$ for $d=18$ and $(0.182,0.01523)$ for $d=19$. The two-run argument supplies a joint star law with both roots fixed with probability $\xi(a)$, and with nonnegative rate. Lemma~\ref{lem:plane} of the same appendix gives strictly negative rate at this overlap.
\end{proof}

\section{A criterion for the lower bound}\label{sec:lower}

To prove $\rho_d\ge\alpha$ we will sample a graph together with stars of mean score $\alpha$. This creates two tasks. We must be able to orient almost all free pairs, and we must control the bias in the graph distribution. The first is a branching process calculation. For the second we give a criterion involving only probability laws on four nonnegative coordinates.

We use the parameters in \eqref{eq:params} subject to
\begin{equation}\label{eq:branch}
   Ds<1,\qquad s\le z,\qquad J(s)=J(z),\qquad \Sigma\ge0 .
\end{equation}
The first inequality lets us orient almost every free pair. The equation for $J$ is the stationarity condition in \eqref{eq:opt}. For $d\ge20$ we take $s=z$. For $d=18,19$ we use the other branch, $s<1/D<z$. On both branches define
\begin{equation}\label{eq:scales}
\begin{gathered}
  q=x/(1+x),\quad y=1-q,\quad \lambda=xB(x),\quad R=(1-z)/(1-s),\\
  \beta=1-R^D,\qquad \Lambda=\lambda R^d,\qquad
  \sv=C/y^d,\qquad \se=o/y^2 .
\end{gathered}
\end{equation}
The relation $J(s)=J(z)$ gives $s/z=R^{D-1}$. Substituting in \eqref{eq:params} gives $m/(Cx)=Rs/z=R^D$, $1-R=z\beta$ and $\Lambda=om/C^2$. In particular $0<R\le1$, with $R=1$ precisely when $s=z$.

\subsection{The distributional equation}
A branch sends four nonnegative weights $v=(Y,X,U,W)$, one for each possible letter $\OO,\A,\B,\M$ at its end of the edge. For example, a fixed centre requires $\B$ at the other end of each incident edge, so its weight is proportional to the product of the incoming $U$ coordinates. We consider probability laws $\omega$ with
\begin{equation}\label{eq:mean}
  Y\le U,\qquad W\le X,\qquad X+RU=1,\qquad
                   \E_\omega v=\bV:=(y,q,y/R,qR^D).
\end{equation}
The weights obtained by joining two branches along an edge, or $d$ branches at a vertex, are
\begin{align}
 E(v,v')&=YY'+XU'+UX'+WW'/\Lambda,\label{eq:E}\\
 V(v_1,\ldots,v_d)&=\Lambda\prod_i U_i+\sum_i W_i\prod_{j\ne i}Y_j
   +\sum_{|S|\ge2}\prod_{i\in S}X_i\prod_{j\notin S}Y_j .\label{eq:V}
\end{align}
The four terms of $E$ correspond to the four compatible ordered pairs of letters. The three terms of $V$ correspond to fixed, free and blocked stars. To combine $D$ independent branches into a new branch, leave the last slot open. Collect the coefficients of $v$ in $V(v,v_1,\ldots,v_D)$ and write
\[
                   V(v,v_1,\ldots,v_D)=E(v,v^\dagger).
\]
This determines the outgoing weights $v^\dagger$. Explicitly,
\begin{align}
 G&=\prod_i Y_i,\qquad P=\prod_i(Y_i+X_i),\qquad
 B_1=\sum_i(X_i-W_i)\prod_{j\ne i}Y_j,\notag\\
 v^\dagger&=\left(P-G-B_1,\ \Lambda\prod_i U_i,\ P-G,\ \Lambda G\right).
                   \label{eq:update}
\end{align}
For instance, an outgoing $\B$ requires at least one other incoming one and contributes $P-G$. For an outgoing $\OO$, the terms with just one incoming one must use $W_i$ in place of $X_i$, explaining the subtraction of $B_1$.

The recursive condition on $\omega$ is that for every continuous function $\varphi$ satisfying $\varphi(tv)=t\varphi(v)$ for $t\ge0$,
\begin{equation}\label{eq:fp}
   \E_\omega\varphi(v)=\frac{\sv}{\se}\E\varphi(v^\dagger),
                 \qquad \frac{\sv}{\se}=\frac y{R(1-y^D)}.
\end{equation}
Equivalently, draw $D$ independent inputs from $\omega$, bias the output law by $(\sv/\se)(X^\dagger+RU^\dagger)$ and divide the output by $X^\dagger+RU^\dagger$. The result must again have law $\omega$. A zero output has zero sampling weight.

Define the functional
\begin{equation}\label{eq:F}
 \F(\omega)=\sv\E_{\omega^{\otimes d}}\psi(V)
         -\tfrac d2\se\E_{\omega^{\otimes2}}\psi(E)-\alpha\log\Lambda .
\end{equation}
Substitution of the means gives $(\sv/\se)\bV^\dagger=\bV$, with all $D$ inputs equal to $\bV$. Also $\sv V(\bV,\ldots,\bV)=\se E(\bV,\bV)=1$. Thus the constant law $\delta_{\bV}$ satisfies \eqref{eq:fp} and gives $\F=\Sigma$ (see the entropy calculation in Section~\ref{sec:entropy}). The criterion asks whether any other solution has larger value.

\begin{thm}[Planting criterion]\label{th:plant}
Suppose the star law \eqref{eq:family} is strictly positive and satisfies \eqref{eq:branch}. If $\F(\omega)\le\Sigma$ for every solution of \eqref{eq:mean} and \eqref{eq:fp}, then $\rho_d\ge\alpha$.
\end{thm}

The last hypothesis cannot be omitted. On the branch $s<1/D<z$ the conditions in \eqref{eq:branch} hold even slightly above $A_d$ for $3\le d\le19$. Proposition~\ref{prop:excess} shows that some solution then has $\F>\Sigma$.

\subsection{Why relative entropy suffices}
We first allow a small proportion of the edges to carry incompatible letters. This makes every local change have positive weight away from the boundary of the type window. Fix $0<\kappa<1$. We prescribe star frequencies close to $p$, and the frequencies of letters at the ends of a uniform directed edge close to
\begin{equation}\label{eq:noise}
    P^\kappa(e,f)=(1-\kappa)r_e\one_{\{f=\bar e\}}+\kappa r_e r_f .
\end{equation}
Choose uniformly among feasible joint types whose counts in each cell are within $\sqrt n$ of their targets. Given the type, choose the marking and pairing jointly and uniformly. Let $D_{n,\kappa}$ be the relative entropy of the resulting \emph{pairing marginal} with respect to the uniform pairing.

\begin{lem}[Entropy cost]\label{lem:cost}
For every subsequential limit $h_*$ of $D_{n,\kappa}/n$, taking $n\to\infty$ first and $\kappa\downarrow0$ second, there exists a random probability law $\omega$ satisfying \eqref{eq:mean} and \eqref{eq:fp} almost surely such that
\begin{equation}\label{eq:cost}
                    0\le h_*\le\E\F(\omega)-\Sigma .
\end{equation}
\end{lem}
Section~\ref{sec:entropy} proves the lemma. The cost is a property of the graph law, whereas the planted experiment also provides a particular marking. The uncertainty of the marking given the graph is the link between the two quantities.

\begin{proof}[Proof of Theorem~\ref{th:plant}]
\lead{Recovering an independent set}
For fixed $\kappa$ all pools of slots used in a finite exposure have linear size. The marked neighbourhood of a uniform vertex therefore converges to the tree obtained by sampling a root word from $p$, a partner letter $f$ given $e$ from $P^\kappa(e,f)/r_e$, and then its word conditioned on $f$. As $\kappa\downarrow0$ this becomes $\mathcal T(p)$.

Discard endpoints of mismatched edges and any free pairs meeting them, at a loss of $O_d(\kappa)n+o(n)$ in score. Also discard vertices incident to loops or multiple edges and their partners, at a cost of $o_{\PP}(n)$ by local convergence. Keep every remaining fixed vertex and peel pairs as in Section~\ref{sec:stars}.

If peeling stops, each endpoint of every remaining pair has a neighbour in another remaining pair. Starting at any such endpoint, step to such a neighbour and then cross its pair edge. This walk can continue for arbitrarily many steps. In the limiting tree, from a given free end the expected number of length-$k$ continuations is $(Ds)^k$. Indeed the chance of a free end across each of the $D$ other slots is $s$, and crossing its pair edge gives fresh branches. For each fixed $k$ this bounds the limiting expected fraction of unpeeled ends from above. Since $Ds<1$, their fraction vanishes in probability in the iterated limit. Orienting the peeled pairs gives an independent set of density at least $\alpha-o_{\PP}(1)$.

\lead{Transferring the bound to the uniform pairing}
By Lemma~\ref{lem:cost} and the hypothesis on $\F$, all iterated limit points of $D_{n,\kappa}/n$ equal zero. These costs per vertex are bounded by \eqref{eq:entropyX} below. Hence the planted law cannot put probability tending to one on an exponentially rare event.

For a multigraph, we forbid selecting any vertex carrying a loop. Under uniform pairing, changing two pairs changes $I$ by at most two. The exposure martingale gives exponential concentration of $I/n$ about its mean. The mean tends to $\rho_d$ because simplicity has probability bounded away from zero and conditional on simplicity $I/n\to\rho_d$ in probability. If $\rho_d<\alpha$, the event $A=\{I/n\ge(\alpha+\rho_d)/2\}$ thus has uniform probability at most $e^{-cn}$ for some $c>0$. By data processing,
\[
                 D_{n,\kappa}\ge cn\,\PP_{\rm planted}(A)-\log2 .
\]
The planted probability tends to one in the iterated limit, a contradiction.
\end{proof}

\section{Entropy of the planted model}\label{sec:entropy}

We prove Lemma~\ref{lem:cost}. Write $\mathsf G$ for the pairing of the numbered slots, $\mathsf X$ for the list of stars, and $\NN=(dn-1)!!$. We first express the cost $D_{n,\kappa}$ in terms of the entropy of $\mathsf X$ given $\mathsf G$. Several copies of the marking on the same pairing bound this entropy by a difference of local entropies. Finally, a reversible switch identifies the conditional laws entering that difference. Throughout we take $n\to\infty$ at fixed $\kappa>0$ before letting $\kappa\downarrow0$.

\subsection{The type window}
Allowing the type to vary by order $\sqrt n$ has two uses. A bounded local change almost always stays in the window, and the relative weight of that change depends asymptotically only on the affected words and edges.

For a star type $p_n$ and symmetric directed edge type $P_n$ with row marginal $r_n=r_{p_n}$, the expected number of markings of that type under uniform pairing is
\begin{equation}\label{eq:noisycount}
 Z_n=\frac{n!}{\prod_S(np_n(S))!}
 \frac{\prod_e (dn r_n(e))!}
 {\NN \prod_{e<f}(dnP_n(e,f))!\,
    \prod_e 2^{dnP_n(e,e)/2}(dnP_n(e,e)/2)!}.
\end{equation}
This follows by sorting slots according to the partner letter and then matching within classes. Here $dnP_n(e,e)$ counts slots and is even. If there are $L_n$ feasible types in the window, the joint density relative to uniform pairing times counting measure on words is $b_n=(L_nZ_n)^{-1}$ within the window and zero outside.

A change of boundedly many words and pairs stays in the window with probability $1-o(1)$ by the lattice count in Appendix~\ref{ap:switch}.

Set $K(e,f)=P^\kappa(e,f)/(r_e r_f)$. Uniformly in the window, Stirling's formula gives
\[
  n^{-1}\log Z_n\longrightarrow\Sigma_\kappa
         :=H(p)-dH(r)+\tfrac d2 H(P^\kappa).
\]
For a bounded change with both types in the window, factorial ratios in \eqref{eq:noisycount} give
\begin{equation}\label{eq:tiltratio}
 \frac{b_n'}{b_n}=(1+o(1))
 \frac{\prod_{\rm new} p(S)\prod_{\rm new} K(e,f)}
      {\prod_{\rm old} p(S)\prod_{\rm old} K(e,f)} .
\end{equation}
Products run over affected vertices and unoriented edges, each once. The cancellation is detailed in Appendix~\ref{ap:switch}.

The two entropies of interest satisfy
\begin{equation}\label{eq:entropyX}
 H(\mathsf G)=\log\NN-D_{n,\kappa},\qquad
 H(\mathsf X\mid\mathsf G)=n\Sigma_\kappa+D_{n,\kappa}+o(n).
\end{equation}
Indeed $H(\mathsf G,\mathsf X)=\log\NN+\log L_n+\E\log Z_n$ by the formula for $b_n$, and $\log L_n=O_d(\log n)$. The second identity follows by subtraction. In particular $H(\mathsf X\mid\mathsf G)\le nd\log2$ gives $D_{n,\kappa}=O_d(n)$.

\subsection{A small sample of observations}
Distant marks may still be correlated given the graph. Revealing the marks at a small random sample of locations makes any fixed number of fresh uniform locations nearly independent in the conditional law.

Let $T=\lfloor n^{1/3}\rfloor$. Choose $j$ uniformly from $\{0,\ldots,T-1\}$, independently of everything else, and observe the words at $j$ iid uniform vertices and all their neighbours in slot order. Denote by $\mathcal A$ the data consisting of the pairing, the list of vertices and the observations. They reveal only $o(n)$ additional bits about the marking. Given the pairing, the sampled locations are independent of the marking, so its conditional law is obtained by restricting the original weights $b_n$ to agreement with the observations and renormalizing.

Conditionally on $\mathcal A$ and on any fixed number $k$ of fresh iid uniform locations, the joint law of their neighbourhood marks differs from the product of its marginals by $o(1)$ in mean total variation. Indeed, let $h_i$ be the average entropy of the marks at one more location conditional on the pairing, $i$ observations and all sampled locations. The chain rule gives the average relative entropy from the product as
\[
 \frac1T\sum_{j=0}^{T-1}\sum_{i=0}^{k-1}(h_j-h_{j+i})
         \le \frac{k(k-1)(d+1)d\log 2}{2T}.
\]
The sum over $j$ telescopes for each $i$, and one observation contains at most $(d+1)d$ bits. Apply Pinsker's inequality. This also applies to uniform directed edges by sampling a uniform vertex and then a slot.

\lead{Conditional tables}
Given $\mathcal A$, for each vertex form the conditional probability table of $(S,f_1,\ldots,f_d)$, where $f_i$ is the letter at the opposite end of slot $i$. For each directed edge form the table of its two letters. Take their empirical laws, denoted $\cM_{\rm v},\cM_{\rm e}$. Choosing a uniform vertex and projecting its table onto $(E_i(S),f_i)$ at a uniform slot $i$ gives exactly the empirical edge-table law. Pass to a subsequence on which $D_{n,\kappa}/n\to h_\kappa$ and the two empirical laws converge jointly in distribution. We use the same symbols for the random limits. Almost surely their barycentres are
\begin{equation}\label{eq:centres}
 p(S)\prod_i K(E_i(S),f_i)r_{f_i},\qquad P^\kappa(e,f),
\end{equation}
respectively. Indeed these are the limits of the empirical distributions of the actual local states by one- and two-root exposure. Conditioning preserves convergence to a constant in $L^1$.

\subsection{Counting several copies}
Given $\mathcal A$, sample $k$ independent copies $\mathsf X^1,\ldots,\mathsf X^k$ of the entire marking. All copies use the same pairing and agree on the observations. The empirical joint word type and directed edge type converge in distribution to
\[
    P_k=\int p_{\rm v}^{\otimes k}\dd\cM_{\rm v},\qquad
    B_k=\int p_{\rm e}^{\otimes k}\dd\cM_{\rm e},
\]
where $p_{\rm v}$ denotes the word marginal of a vertex table and $p_{\rm e}$ the whole edge table. In fact their conditional means have these forms at finite $n$, and the conditional variances vanish in mean by the two-location estimate, with an error at most $k$ times that for one copy.

Each additional copy contributes the conditional entropy of one marking, up to $o(n)$. We pay the entropy cost of the pairing only once. By conditioning and \eqref{eq:entropyX},
\begin{align*}
 H(\mathsf G,\mathsf X^1,\ldots,\mathsf X^k)
 &\ge H(\mathsf G)+kH(\mathsf X\mid\mathcal A)\\
 &\ge \log\NN+(k-1)D_{n,\kappa}+kn\Sigma_\kappa-o(n).
\end{align*}
For an upper bound, first specify the joint type, with $O_k(\log n)$ entropy, then count using \eqref{eq:noisycount} on the product alphabet. Let $r_k$ be the first marginal of $B_k$. Subtracting $\log\NN$, dividing by $n$ and taking the limit gives
\[
 (k-1)h_\kappa+k\Sigma_\kappa\le
           \E[H(P_k)-dH(r_k)+\tfrac d2 H(B_k)] .
\]
Now let $\kappa\downarrow0$ along a further subsequence with $h_\kappa\to h_*$ and jointly converging empirical laws. In this limit $\Sigma_\kappa\to\Sigma$ and $H(B_k)=H(r_k)$, since the opposite tuple is determined by reversal. A mixture of $k$ iid words has entropy at most $k\int H(p_{\rm v})\dd\cM_{\rm v}+2^d\log(k+1)$, since, given its count vector, the sequence is uniform over all orderings, independently of the mixing parameter. The vector has at most $(k+1)^{2^d}$ values. By concavity $H(r_k)\ge k\int H(p_{{\rm e},1})\dd\cM_{\rm e}$, with subscript $1$ denoting the first marginal. Dividing by $k$ and sending $k\to\infty$ gives
\begin{equation}\label{eq:post}
 \Sigma+h_*\le\E\left[
 \int H(p_{\rm v})\dd\cM_{\rm v}
       -\tfrac d2\int H(p_{{\rm e},1})\dd\cM_{\rm e}\right].
\end{equation}

It remains to identify the random tables in \eqref{eq:post}.

\subsection{A reversible switch}\label{sec:switch}
Return to fixed positive $\kappa$. We remove the local weights in \eqref{eq:tiltratio} so that a change of partners acts by simply permuting letters. For vertex and edge states write
\[
       W_{\rm v}(S,\mathbf f)=p(S)\prod_i K(E_i(S),f_i),\qquad
       W_{\rm e}(e,g)=K(e,g).
\]
For a table $U$ of either kind let
\[
       c(U)=\sum_b\frac{U(b)}{W(b)},\qquad
       \widehat U(b)=\frac{U(b)}{c(U)W(b)},\qquad
       j(U)=
       \begin{cases}2^{-d}c(U)&\text{at a vertex},\\
                     c(U)&\text{at an edge}.\end{cases}
\]
By \eqref{eq:centres} the mean of $j$ under each limiting empirical law is one, almost surely. We call the law of $\widehat U$ under the bias $j(U)$ the \emph{reweighted law}. At this stage every $W$ is bounded above and away from zero.

\begin{lem}\label{lem:switch}
Conditionally on $\cM=(\cM_{\rm v},\cM_{\rm e})$, there is a law $\nu_\kappa$ of probability vectors on the four letters, with mean $r$, such that the reweighted edge and vertex tables have the respective distributions
\begin{equation}\label{eq:switch}
     \widehat U_{\rm e}(e,g)=u_1(e)u_2(g),\qquad
     \widehat U_{\rm v}(S,\mathbf f)=2^{-d}\prod_{i=1}^d u_i(f_i),
     \qquad u_i\ \text{iid with law }\nu_\kappa .
\end{equation}
\end{lem}
\begin{proof}
A single switch suffices. We describe its action on the tables here and justify the passage to conditional laws in Appendix~\ref{ap:switch}.

Choose a uniform root and an ordered list of $d$ distinct uniform edges, independently oriented. Add an independent uniform word $S^\circ\subseteq[d]$. The switch exchanges the root word $S$ with $S^\circ$ and reconnects the slots by
\[
 \big((a_i,b_i),(u_i',v_i')\big)
           \ \longleftrightarrow\
 \big((a_i,u_i'),(b_i,v_i')\big),\qquad 1\le i\le d .
\]
Here $a_i$ is root slot $i$, $b_i$ its partner and $(u_i',v_i')$ the selected edge. After switching, the new list is $(b_i,v_i')_{i=1}^d$. Use the identity if there is a loop at the root, a selected edge meets the root, or an affected vertex lies among the observed vertices or their neighbours. These exclusions are symmetric and have probability $o(1)$ by finite exposure. On the other choices the operation is an involution preserving the observations. With $f_i,e_i,g_i$ the letters at $b_i,u_i',v_i'$, it acts on the selected states by
\begin{equation}\label{eq:permute}
 \tau:\quad \big((S,\mathbf f), (e_i,g_i)_{i=1}^d,S^\circ\big)
 \longmapsto \big((S^\circ,\mathbf e), (f_i,g_i)_{i=1}^d,S\big).
\end{equation}

Multiply the joint law by $2^{-d}/(W_{\rm v}\prod_i W_{{\rm e},i})$ on the selected star and edges, then normalize. The factors in \eqref{eq:tiltratio} cancel. By Lemma~\ref{lem:permute} the following statement holds conditionally on the limiting empirical laws. Draw a reweighted vertex table and $d$ reweighted edge tables independently and take their product with the uniform word law. This random probability table has the same distribution after permuting its entries by $\tau$.

Let $\nu_\kappa$ be the law of the first marginal of a reweighted edge table. Reversal gives the same law for the second marginal, and \eqref{eq:centres} gives mean $r$. In \eqref{eq:permute} the new vertex receives its word from the independent uniform draw and its exterior letters from $d$ different independent edge tables. This gives the vertex formula in \eqref{eq:switch}. Each new edge receives one letter from the old vertex table and one from a separate edge table. By the vertex formula their marginal vectors are independent with law $\nu_\kappa$, proving the edge formula as well.
\end{proof}

\subsection{From tables to branch weights}
Continue to condition on $\cM$. We undo the change of weights in Lemma~\ref{lem:switch}. For independent $u_i\sim\nu_\kappa$ form the arrays
\begin{equation}\label{eq:arrays}
 K(e,f)u_1(e)u_2(f),\qquad
 p(S)\prod_{i=1}^d K(E_i(S),f_i)u_i(f_i).
\end{equation}
To recover each original law, bias the sampling law by the total mass of its array and divide the array by this mass. Indeed the total mass is $1/j(U)$ and the normalized table is $U$. In particular, projecting the vertex table onto a uniform slot gives the edge table in distribution. This consistency holds already for the empirical laws, by conditioning on the same observations. By symmetry we can take the last slot. The $D$ other branches determine the vector at the vertex end of that edge,
\[
 u^\dagger(e)=
  \sum_{S:E_d(S)=e}p(S)\prod_{i=1}^D\sum_f K(E_i(S),f)u_i(f).
\]
Dividing the edge table by $K$, taking the first marginal and testing by any continuous one-homogeneous $\varphi$ gives
\[
                 \E\varphi(u)=\E\varphi(u^\dagger).
\]
Indeed the two unnormalized edge arrays are $K(e,f)u_1(e)u_2(f)$ and $K(e,f)u^\dagger(e)u_d(f)$. Homogeneity cancels the sampling bias in both representations, and the last incoming vector has mass one.

\subsection{Removing the noise}
By compactness we may take joint subsequential limits of the random laws $\nu_\kappa$ and the empirical laws as $\kappa\downarrow0$. The last equation and \eqref{eq:arrays} pass to the limit by continuity. In \eqref{eq:arrays} a zero array may be normalized arbitrarily, since its sampling weight vanishes. All divisions by $K$ have been made at positive $\kappa$.

In the limit set $v_e=u_e\bV_e/r_e$ in the order $\OO,\A,\B,\M$. The mean is $\bV$. In \eqref{eq:arrays} the four surviving edge entries are $\se$ times the terms of \eqref{eq:E}. The word entries at a vertex are $\sv$ times the corresponding terms of \eqref{eq:V}. For instance,
\[
 \se yq/R=a,\quad\se q^2R^{2D}/\Lambda=m,\quad
 \sv\Lambda(y/R)^d=a,\quad\sv qR^D y^D=m .
\]
To see the scale in \eqref{eq:fp}, let $\widetilde v_e=u^\dagger_e\bV_e/r_e$. Projecting the unnormalized vertex array onto its last slot gives both $\sv V(v,v_1,\ldots,v_D)$ and $\se E(v,\widetilde v)$ as total mass for arbitrary last input $v$. Since $V=E(v,v^\dagger)$ and the pairing $E$ is nondegenerate, $\widetilde v=(\sv/\se)v^\dagger$.

The order restrictions in \eqref{eq:mean} now follow from subcriticality. Put $a_-=\E(Y-U)_+$, $b_-=\E(W-X)_+$ and $c_1=(\sv/\se)D y^{D-1}$. By \eqref{eq:update} and \eqref{eq:fp}, $a_-\le c_1 b_-$. Also
\[
 \left(\prod_i Y_i-\prod_i U_i\right)_+
 \le\sum_i(Y_i-U_i)_+\prod_{j\ne i}Y_j ,
\]
as is seen by replacing $U_i$ by $\min(U_i,Y_i)$ and telescoping. Thus $b_-\le\Lambda c_1 a_-$. Since $\Lambda c_1^2=D^2m/o=Ds<1$, both expectations vanish. Finally bias the law by $N(v)=X+RU$ and divide $v$ by $N(v)$. The order restrictions give $N(v)>0$ for every nonzero vector in this cone, and $\E N=1$. Multilinearity preserves the table representations and \eqref{eq:fp}. The resulting law $\omega$ satisfies \eqref{eq:mean}.

\subsection{Entropy cancellation}
Denote the individual terms of $V$ and $E$ by $V_S$ and $E_e$. The mixture representations give
\begin{align*}
 \int H(p_{\rm v})\dd\cM_{\rm v}
       &=\sv\E_{\omega^{\otimes d}}\big[\psi(V)-\textstyle\sum_S\psi(V_S)\big],\\
 \int H(p_{{\rm e},1})\dd\cM_{\rm e}
       &=\se\E_{\omega^{\otimes2}}\big[\psi(E)-\textstyle\sum_e\psi(E_e)\big].
\end{align*}
Expand the logarithm of each monomial. Each slot contributes exactly as one end of an edge. To see this, fix one input and sum all terms containing its coordinate $v_e$. Including the scale factor, their total mean is $r_e$ by \eqref{eq:centres} and reversal symmetry. Since the other inputs are independent of this one, the coefficient of $\E\psi(v_e)$ in either expansion is $r_e/\bV_e$. The $d$ slots therefore cancel the two ends counted $d/2$ times. The explicit powers of $\Lambda$ leave
$-a\log\Lambda-(d/2)m\log\Lambda=-\alpha\log\Lambda$.
Continuity handles zero entries. The expression in brackets in \eqref{eq:post} is thus $\F(\omega)$, proving Lemma~\ref{lem:cost}. At the constant law the two marginals are $p$ and $r$, giving $\F(\delta_{\bV})=\Sigma$.

The distributional equation also cancels the first-order error when we replace a solution by a nearby law of the same mean. This will be used in Appendix~\ref{ap:far}.
\begin{lem}\label{lem:station}
If $\omega$ solves \eqref{eq:mean} and \eqref{eq:fp}, then for every finite signed measure $\eta$ on the normalized cone with $\int v\dd\eta(v)=0$,
\[
               \left.\frac{\dd}{\dd t}\F(\omega+t\eta)\right|_{t=0}=0.
\]
\end{lem}
\begin{proof}
Differentiation singles out one input $v$ with coefficients $d\sv$ and $-d\se$. Use $V=E(v,v^\dagger)$ and apply \eqref{eq:fp} to the homogeneous test
\[
 w\longmapsto N(w)\psi(E(v,w)/N(w))
             =\psi(E(v,w))-E(v,w)\log N(w),
\]
extended continuously at zero. Since $N=1$ on the input law, only the term $E(v,v^\dagger)\log N(v^\dagger)$ remains in the difference. It is linear in $v$, so integrates to zero against $\eta$.
\end{proof}

\section{Proof of the main theorems}\label{sec:finish}

\subsection{The scalar equation for \texorpdfstring{$d\ge20$}{d at least 20}}
Take $p=p_*$, so $\Sigma=0$ and $Ds=D^2g<1$. Here $R=1$. The inequalities $Y\le U$, $W\le X$ hold with equality in mean and hence almost surely. Thus
\[
            v=(1-X,X,1-X,X),\qquad \E X=q=q_* .
\]
Write $\nu$ for the law of $X$, $A=\lambda-1$ and $Z_D=1+At=Z/\Ze$. With $G=\prod_{i=1}^D(1-X_i)$, equation \eqref{eq:fp} becomes
\begin{equation}\label{eq:scalar}
    \int l\dd\nu=\frac1{Z_D}\E\left[(1+AG)
                   l\left(\frac{\lambda G}{1+AG}\right)\right]
\end{equation}
for every continuous $l$ on $[0,1]$. Since $\sv=1/Z$ and $\se=1/\Ze$, the functional becomes
\begin{equation}\label{eq:scalarF}
 F(\nu)=\frac{\E\psi(1+A\prod_{i=1}^d(1-X_i))}{Z}
       -\frac{d\,\E\psi(1-cX_1 X_2)}{2\Ze}-\alpha(q)\log\lambda .
\end{equation}
Two explicit solutions will be important. The constant law $\delta_q$ gives $F=f(q)=0$. At the Bernoulli law $B_q=(1-q)\delta_0+q\delta_1$ the product $G$ is one precisely when all $D$ inputs are zero. The biased probability of this event is $\lambda t/Z_D=q$, so $B_q$ solves \eqref{eq:scalar}. It also gives $F=0$, since $\lambda y^d/Z+dq^2/(2\lambda\Ze)=\alpha(q)$.

\begin{lem}\label{lem:scalar}
For $d\ge20$, every other mean-$q$ solution of \eqref{eq:scalar} satisfies $F(\nu)<0$.
\end{lem}

Appendix~\ref{ap:scalar} proves the lemma. The equation removes the $d$-fold product in \eqref{eq:scalarF}, leaving a comparison of two one-dimensional expectations and a positive semidefinite kernel. The two equality cases require separate estimates. Proposition~\ref{prop:third} shows that solutions with strictly negative value do exist.

\subsection{The equation in degrees 18 and 19}
Harangi's bounds give $\rho_d<A_d$ here, as recalled in Appendix~\ref{ap:strict}. We need an attainable density above the factor bound of Proposition~\ref{prop:lowupper}. For each target $\alpha$ in Table~\ref{tab:plant}, let $x$ be a zero of $J(z)-J(s)$ in $[x_0-10^{-8},x_0+10^{-8}]$, with $a=h x/(1-z)$ and $M=\alpha-a$. Opposite endpoint signs and bisection give a zero with the displayed bounds. In each case $Ds<1<Dz$ and $\Sigma>0$, so \eqref{eq:branch} holds. Here $R<1$ and we must retain all four coordinates. The parameter $q=x/(1+x)$ for these lower bounds differs from $q_*$.

\begin{table}[htbp]
\caption{Parameters for the two lower bounds. The last three columns give open intervals.}\label{tab:plant}
\centering\small
\begin{tabular}{@{}cllccc@{}}
\toprule
$d$&\multicolumn{1}{c}{$\alpha$}&\multicolumn{1}{c}{$x_0$}&$Ds$&$Dz$&$10^6\Sigma$\\
\midrule
18&0.206803&0.3008584723&$(.9946,.9947)$&$(1.0054,1.0055)$&$(20.77,20.78)$\\
19&0.2005952&0.28706960676&$(.9992,.9993)$&$(1.0007,1.0008)$&$(3.03,3.04)$\\
\bottomrule
\end{tabular}
\end{table}

Let $\pi$ be the law of $\xi=X$, put $\eta=1-\xi=RU$ and define
\begin{equation}\label{eq:theta}
\begin{gathered}
 \gamma=0.7c,\qquad C_0=qy/(1-\gamma q),\qquad
 H_\pi=\frac1{C_0}\E\frac{\xi(1-\xi)}{1-\gamma\xi},\\
 \theta_\pi=1-H_\pi=\frac{1-\gamma}{qy(1-\gamma q)}
                     \E\frac{(\xi-q)^2}{1-\gamma\xi}.
\end{gathered}
\end{equation}
The last identity follows from $\E\xi=q$. Both expressions are nonnegative. Thus $\theta_\pi$ measures dispersion on a scale from zero (only at $\delta_q$) to one (only at $B_q$). The next two lemmas cover this entire interval for the parameters in Table~\ref{tab:plant}.

\begin{lem}\label{lem:near}
A solution of \eqref{eq:mean} and \eqref{eq:fp} with $\theta_\pi\le0.0381$ is constant.
\end{lem}
\begin{lem}\label{lem:far}
A solution of \eqref{eq:mean} and \eqref{eq:fp} with $H_\pi\le0.9619$ satisfies $\F(\omega)<\Sigma$.
\end{lem}

Appendix~\ref{ap:near} uses the recursion to compare fluctuations in the four coordinates. Appendices~\ref{ap:far} and~\ref{ap:projection} replace $Y,W$ by functions of $\xi$ and bound the loss in this replacement. Lemma~\ref{lem:station} is what makes the error small enough in both degrees.

\begin{proof}[Proof of Theorems~\ref{th:exact} and~\ref{th:iid}]
For $d\ge20$ the constant and Bernoulli laws give $F=0$. Lemma~\ref{lem:scalar} gives $F<0$ for every other solution. As $\Sigma=0$, Theorem~\ref{th:plant} yields $\rho_d\ge A_d$. Proposition~\ref{prop:upper} gives the reverse inequality. This proves $\rho_d=A_d$ and justifies the use of this equality in Section~\ref{sec:local}, where Lemma~\ref{lem:isolate} yields $L_d<\rho_d$.

For $d=18,19$, Lemmas~\ref{lem:near} and~\ref{lem:far} cover all solutions since $H_\pi+\theta_\pi=1$. In the first case $\F=\Sigma$ and in the second $\F<\Sigma$. Theorem~\ref{th:plant} gives $\rho_d\ge\alpha$ for the corresponding entry in Table~\ref{tab:plant}. Proposition~\ref{prop:lowupper} gives $L_{18}<0.2068029$ and $L_{19}<0.20058705$. Together with $\rho_d<A_d$ from Appendix~\ref{ap:strict}, these inequalities prove Theorem~\ref{th:iid}.
\end{proof}

\section*{Use of AI and author responsibility}
Our earlier work, including unpublished partial results and proof sketches, provided much of the mathematical framework for this paper. Some of this work was done jointly with Ferenc Bencs (see \cite[slides~32--36]{Slides}). We also benefited from a private discussion with Gábor Pete.

Building on these ideas, we used \mbox{ChatGPT 6.3 Astra} to develop new arguments and complete the proofs of the main results. It also wrote and ran the programs for the rigorous numerical computations described in Appendix~\ref{ap:check} and helped prepare the manuscript. We used \mbox{Claude Fable 5.2} to examine the planting argument and run exploratory simulations.

Each author takes full responsibility for the entire content of the paper and its \mbox{supplementary material}.

\section*{Acknowledgements}
We thank Ferenc Bencs and Gábor Pete for helpful discussions.

\appendix

\section{The threshold in the formula}\label{ap:roots}

\subsection{The unique minimizer}\label{ap:min}
We first justify \eqref{eq:target} for every $d\ge3$. Let $N(\lambda,u)$ denote the numerator in \eqref{eq:var}. Differentiating in $u$ gives
\[
 \partial_u N=\frac{dc\,[u(1-(1-u)^D)-\lambda(1-u)^d]}
 {(1+(\lambda-1)(1-u)^d)(1-cu^2)},\qquad c=1-\lambda^{-1}.
\]
The ratio $u(1-(1-u)^D)/(1-u)^d$ increases strictly from zero to infinity. Thus the unique minimizing $u$ is $q$ from \eqref{parameters}. At this point
\[
 N(\lambda,q)=\log Z-\tfrac d2\log\Ze,\qquad
 \partial_{\log\lambda}N(\lambda,q)
 =\frac{\lambda y^d}Z+\frac{dq^2}{2\lambda\Ze}=\alpha(q).
\]
Since $\partial_u N=0$, the same derivative holds along the minimizing curve. Hence
\begin{equation}\label{eq:envelope}
 \frac{\dd}{\dd\log\lambda}\frac{N(\lambda,q)}{\log\lambda}
          =-\frac{f(q)}{(\log\lambda)^2},\qquad
 f'(q)=-\alpha'(q)\log\lambda .
\end{equation}

There is just one change of sign of $\alpha'$ on $(0,1)$. Indeed,
\begin{align*}
 2Z^2\alpha'(q)
 &=(1-t)(2+(d-2)t)-Dq y^{D-1}(d+(d-2)q)\\
 &=2-2D^2y^{D-1}+3(D^2-1)y^D-D(D-1)y^{D+1}-(D-1)y^{2D}.
\end{align*}
This polynomial in $y$ has three sign changes. At $y=1$ it has a double zero with second derivative $-D(D-1)(D+1)$. It is negative just to the left of one and positive at zero. Descartes' rule of signs gives exactly one root in $(0,1)$, so $\alpha'$ changes from negative to positive as $q$ increases.

Let $q_0$ correspond to $\lambda=1$, so $q_0=(1-q_0)^D<1/2$ and $f(q_0)=0$. We claim $\alpha'(q_0)<0$. At $q=q_0$ the expression for $2yZ^2\alpha'(q)$ factors as
\[
 -(1+(D-1)q)\big[Dq(1+q)-(1-q)(2-q)\big].
\]
For $b(v)=v(1+v)\log(1/v)$, the bracket equals
$[b(q)-b(1-q)]/\log(1/(1-q))$. The difference $b(v)-b(1-v)$ vanishes at $0$ and $1/2$ by continuity. It is strictly concave between them, since its second derivative is $w^{-1}-w+2\log w<0$ for $w=(1-v)/v>1$. This proves the claim.

On $q>q_0$, equation \eqref{eq:envelope} now shows that $f$ first increases and then decreases. As $q\uparrow1$, we have $Z\to2$, $\Ze\sim2y$, $\lambda\sim y^{-d}$ and $\alpha=1/2+O(y)$, so $f(1-)=(1-d/2)\log2<0$. There is exactly one zero $q_*$ in $(q_0,1)$. The first identity in \eqref{eq:envelope} therefore gives the unique minimum in \eqref{eq:var}, of value $\alpha(q_*)$.

\lead{Comparison with the cavity notation}
In \cite[Eqs.~(11)--(14)]{BKZZ} take $K=d$, $\bar q=q$ and denote their reweighting parameter by $u=\log\lambda$. We retain $y=1-q$. Their fixed point equation (11) gives precisely $\lambda$ in \eqref{parameters}. Their normalizations are $Z^{\rm f}=Z/\lambda$ and $Z^{\rm e}=\Ze$. With these conventions the expression on the right of their printed equation (14) is
\[
  \frac{e^{-u}(1-y^d)}{Z^{\rm f}}-\frac{d e^{-u}q^2}{2Z^{\rm e}}
  =1-\frac{\lambda y^d}{Z}-\frac{dq^2}{2\lambda\Ze}
  =1-\alpha(q).
\]
Thus that expression gives the complementary vertex-cover density. The packing densities in their Tables~1 and~2 correspond to $\alpha(q_*)$. Their complexity in (12) is
\[
  u(1-\alpha(q))+\log Z^{\rm f}-\tfrac d2\log Z^{\rm e}=f(q).
\]
The condition of zero complexity agrees with \eqref{eq:target}. Their two stability tests (15) and (19) have left sides $Dj^2$ and $D^2g=\chi_d$, respectively, at $q_*$ in the notation of \eqref{eq:stable}.

\subsection{Locating the zero relative to the branching threshold}
We prove Lemma~\ref{lem:params}. The function $B(x)/x$ increases strictly from $D$ to infinity. Its level $D^2$ occurs at $x_c>1/D$, since $(1+1/D)^D<e<1+D$. Hence $\lambda(\qc)=D^2x_c^2>1$. On the curve $s=z$ we have
\[
       D^2g=Dz=\frac{D^2x}{B(x)}=\frac{D^2 qy^{D-1}}{1-t}.
\]
This decreases through one at $\qc$. For $q\ge\qc$ the derivative formula now gives
\[
       2Z^2\alpha'(q)\ge(1-t)\left(2-\frac{d+(d-2)q}{D}\right)
                 =\frac{(1-t)(D-1)y}{D}>0 .
\]
Thus $f$ decreases strictly on this interval.

It follows that the sign of $f(\qc)$ determines which side of $\qc$ contains $q_*$.

\lead{Finite ranges}
Set $T=1+2x_c+D^{-2}$. At $\qc$, substitution of $t=1/(1+D^2 x_c)$ gives
\begin{equation}\label{eq:fc}
        f(\qc)=\log D-\frac{D-1}2\log T+\frac{D-1}{DT}\log(Dx_c).
\end{equation}
For $d=3$ we have $x_c=2$. For $4\le d\le20$, 86 bisections on $[1/D,2]$ followed by \eqref{eq:fc} give the following bounds, including the case $d=3$ (\code{roots.py}).
\begin{center}\small
\begin{tabular}{@{}crr@{\qquad}crr@{}}
\toprule
$d$&Lower&Upper&$d$&Lower&Upper\\
\midrule
3--17&$-0.007792$&$-0.001358$&19&$-0.000104$&$-0.000103$\\
18&$-0.000719$&$-0.000718$&20&$0.000486$&$0.000487$\\
\bottomrule
\end{tabular}
\end{center}
For $20\le d\le999$ let $b_d$ be the corresponding integer in \code{finite.json}. The signs of $f$ at $(b_d\pm1)10^{-12}$ are positive at the left endpoint and negative at the right. After 64 more bisections for $d\le22$, \code{finite.py} verifies \eqref{eq:stable} on each resulting interval. In particular $D^2g<1$ identifies the zero as $q_*$, and interval evaluation of $\alpha$ gives the bounds in Theorem~\ref{th:exact}. The right endpoints are below $2\log(d)/d$.

\subsection{All larger degrees}\label{ap:qtail}
Suppose $d\ge1000$ and write $w=Dx_c$. Then $w>7$, since $(1+7/D)^D<e^7<1121<1+7D$. Also $x_c<1/10$, since $(11/10)^D>1+D^2/10$ at $D=160$ and the right side subsequently grows by a factor at most $(161/160)^2<11/10$. Put $S=DT$. Using $(1+x_c)^D=1+Dw$ in \eqref{eq:fc} gives
\[
 f(\qc)=\frac{D-1}2\log\frac{(1+x_c)^2}{T}+\log(1+x_c)
         -\log(1+1/(Dw))-\frac{1+2w+1/D}{S}\log w .
\]
By $\log u\ge1-1/u$ the first term times $S$ is at least
$\frac{159}{320}\frac{120}{121}(w^2-1)>0.49(w^2-1)$.
Also $S\log(1+x_c)\ge w$, $S\log(1+1/(Dw))\le T/w<0.16$ and $\log w<1+w/7$ by the tangent at seven. Hence
\[
  S f(\qc)>0.49(w^2-1)+w-0.16-(2w+1.01)(1+w/7)>0 ,
\]
where the quadratic is positive and increasing from seven onwards.

At $Q=2\log(d)/d$ we have $t_Q=(1-Q)^D\le e^Q/d^2\le1.1/d^2$. Thus $D^2g(Q)<1$. Using $\log Z\le Q$, $-\log\Ze\le Q^2/(1-Q^2)$ and $\lambda\ge 2d\log(d)(1-t_Q)$ gives
\[
 \frac{f(Q)}{Q}\le1+\frac{\log d}{1-Q^2}
 -\frac{\log d+\log(2\log d)+\log(1-t_Q)}{1+Q/(1-t_Q)}<0 .
\]
For the last sign, multiply through by the positive denominator. The first two terms then exceed $\log d$ by at most
$1+Q/(1-t_Q)+1.12Q\log d<2.2$, whereas $\log(2\log d)+\log(1-t_Q)>2.2$. Here $Q<0.014$ and $(\log d)^2/d$ decreases. This proves $\qc<q_*<Q$. Finally $\lambda(q_*)>w^2>49$ and
$Dj^2\le DQ^2/(1-1/(1+7D))^2<1$. This completes the proof of Lemma~\ref{lem:params}.

\subsection{Strict inequality below the threshold}\label{ap:strict}
We rederive the strict improvement $\rho_d<A_d$ of \cite[Sections~4--5]{H} for $3\le d\le19$. Take $q=q_*$ and $r=\sqrt\lambda>1$. Harangi's three-atom bound \cite[Section~4, (9)]{H} gives, for any probability vector $(\tau_0,\tau_{1/2},\tau_1)$,
\begin{align*}
 \rho_d\log\lambda&\le \log V-\tfrac d2\log E,\\
 V&=1+(r-1)d\tau_0^{d-1}\tau_{1/2}+(\lambda-1)\tau_0^d,\\
 E&=1+(r^{-1}-1)(1-\tau_0)^2+(\lambda^{-1}-r^{-1})\tau_1^2 .
\end{align*}
Setting $\tau_{1/2}=0$ gives precisely the two-atom expression in \eqref{eq:var} with $u=\tau_1$. Starting from its minimizer $(y,0,q)$, move mass to the middle atom in the proportion that cancels the first derivatives of both $V$ and $E$. More explicitly, set
\[
 (\tau_0,\tau_{1/2},\tau_1)=(y-v,(1+r)v,q-rv),\qquad
 0\le v\le\min(y,q/r).
\]
Writing $k=r-1/r$ gives
\[
 V(v)=1+(\lambda-1)(y-v)^D(y+Dv),\qquad E(v)=\Ze-kv^2.
\]
Let $B(v)=\log V(v)-\tfrac d2\log E(v)$. We have $B(0)=A_d\log\lambda$ and $B'(0)=0$. Since $\Ze/Z=y/(1-t)$,
\[
 B''(0)=\frac{dk}{\Ze}\left(1-Dr y^{D-1}\frac{\Ze}{Z}\right)
       =\frac{dk}{\Ze}\left(1-\sqrt{\chi_d}\right).
\]
For $3\le d\le19$ we have $q_*<\qc$ and hence $\chi_d=Dz>1$. Thus for all sufficiently small $v>0$,
\[
                   \rho_d\le B(v)/\log\lambda<A_d.
\]
The same inequality $Dz>1$ that rules out $\mathcal T(p_{q_*})$ in Theorem~\ref{th:markov} makes the second derivative negative. The proof uses no subtraction of rounded values. As a quantitative check, the single choice $v=1/25000$ gives
\[
           A_d-\rho_d\ \ge\ A_d-B(v)/\log\lambda>7\cdot10^{-12}
           \qquad(3\le d\le19)
\]
by the interval calculation in Appendix~\ref{ap:check}.

\section{Two deletion estimates}\label{ap:delete}

Both peeling the free pairs and deleting leaves of the auxiliary forest ask whether a random pairing can be exhausted by local deletions. The same estimate applies to both. The distinction lies in which slots we protect from deletion.

\subsection{Deletion in a uniform pairing}
Let $2b$ slots be uniformly paired. For each subset $S$ of the slots let $P(S)\subseteq S$ be its protected slots, with $P$ monotone under inclusion and $P(P(S))=P(S)$. Delete any unprotected slot and its partner, stopping when no such slot remains. Success, denoted by $\mathcal A$, means that all slots are deleted. This event is independent of the order. A nonempty terminal set in one order is a union of pairs, and none of these pairs can be the first to be removed from that set in another order.

\begin{lem}\label{lem:delete}
Let $U_i$ be independent uniforms on $[0,1]$, $S_t=\{i:U_i\le t\}$ and
$T_i=\inf\{t:i\in P(S_t)\}$, with $\inf\emp=1$. For any nondecreasing $f:[0,1]\to[0,1]$ with $f(1)=1$ and positive denominator,
\begin{equation}\label{eq:delete}
       \PP(\mathcal A)\le(2b+1)
       \frac{\E\prod_{i=1}^{2b} f(T_i)}
             {(\int_0^1 2u f(u)^2\dd u)^b}.
\end{equation}
\end{lem}
\begin{proof}
Construct the pairing using the $U_i$. Choose an unprotected slot using only the previously exposed pairs, continuing arbitrarily if stuck. Pair it to the slot with the largest remaining value other than its own. When $2j$ slots remain, their values are conditionally iid uniform on $[0,v_{j+1}]$, where $v_{j+1}$ was the previous partner value and $v_{b+1}=1$. The location of the next maximum is uniform and independent of its value $v_j$. This proves the assertion inductively and shows that the resulting uniform pairing is independent of the successive partner values. On $0<v_1<\cdots<v_b<1$ their density is
\[
  \prod_{j=1}^b\frac{(2j-1)v_j^{2j-2}}{v_{j+1}^{2j-1}}
      =(2b-1)!!\,\frac{\prod_j v_j}{v_1}
      \ge \frac{b!\,2^b}{2b+1}\prod_j v_j
\]
by $\binom{2b}{b}4^{-b}\ge1/(2b+1)$.

Fix $t<1$ and consider the first deletion touching $P(S_t)$. Its starting slot cannot belong to $P(S_t)$, since the current set contains $P(S_t)$ and $P(P(S_t))=P(S_t)$. The partner must therefore have value at most $t$. Subsequent partner values are even smaller. On success we must delete all these protected slots, so
\[
   \#\{i:T_i\le t\}=|P(S_t)|\le2\#\{j:v_j\le t\}.
\]
Ordering both lists gives $\prod_i f(T_i)\ge\one_{\mathcal A}\prod_j f(v_j)^2$. Take expectations and compare the density above with that of the order statistics of $b$ iid draws of density $2u$.
\end{proof}

\subsection{The cost of peeling free pairs}
Use the $2b=K+2Dj$ slots in Lemma~\ref{lem:rate}. Exterior slots are never protected. The remaining slots on a free pair are protected precisely while both ends have at least one slot. This is a monotone idempotent rule. After deleting exterior slots and their partners one can release the slots on the opposite end of any pair whose first end has become empty. More precisely, delete a free pair if one end has no remaining ordinary edge to a remaining free vertex, including either vertex of that pair. The slots of its other end can then be removed with their partners. Each deletion step can only release more pairs, so this procedure removes all pairs exactly on success. On a simple graph an ordinary edge within one pair is impossible, and the test is precisely peelability. Uniformity here is for the unrestricted pairing of the slots, before conditioning the graph to be simple.

At each slot of a free pair, $T_i$ is the maximum of its own value and the minimum on the opposite end. Put $F(u)=\int_u^1f(t)\dd t$. Integrating over the larger $u$ of the two minima gives the factor contributed by one free pair to the numerator,
\[
 V_f=2D\int_0^1 fF^{D-1}\big[(F+uf)^D-F^D\big]\dd u .
\]
Indeed there are $2D$ choices for the slot realizing $u$, and at least one value on the other side must be below $u$. Different pairs contribute independently. For $v>0$ put $a_0=e^{-v}$, $c_0=1-a_0$ and choose
\[
  F(u)=\begin{cases}
    \sqrt{a_0(1-u^2/c_0)},&0\le u\le c_0,\\
    1-u,&c_0\le u\le1,
  \end{cases}
  \qquad f=-F'.
\]
The two derivatives agree at $c_0$, and $f$ is nondecreasing. On the first interval $F(F+uf)=a_0$ and $\int_0^{c_0} f/F=v/2$. Integrating gives
\[
     V_f=a_0^D(1+Dv),\qquad \int_0^1 2u f(u)^2\dd u=a_0(1+v).
\]
For $v=0$ take $f=1$. The logarithm of $V_f^j/[a_0(1+v)]^b$, divided by $K$, is the expression minimized in Lemma~\ref{lem:rate}, with $\zeta=j/K$. Twice its derivative in $v$ is
$v[1+Dv-2D(D-1)\zeta]/[(1+v)(1+Dv)]$. This gives the asserted minimum and \eqref{eq:necessary}.

\subsection{Why the auxiliary forest cannot branch}
\begin{proof}[Proof of Lemma~\ref{lem:forest}]
Denote the auxiliary forest by $H$. Its edges correspond to blocked vertices with two fixed neighbours, which we call their midpoints. To take a midpoint into the independent set, remove its two fixed neighbours and switch the obstructing pairs as in Section~\ref{sec:stars}. The switching region is finite since pairing times strictly decrease along each branch. Any collection of edges in a single component of $H$ can be used simultaneously. The unique path between two of their midpoints lies in that component, whereas the switching branches consist of free vertices off the component. An intersection or cross-edge would create a cycle in $T_d$.

Measure vertex density at the original root and edge density by half the expected degree, counting zero outside the subgraph. By mass transport, edge density equals midpoint density. Call edge density minus vertex density the excess. If the subgraph left after all leaf deletions has a vertex of degree at least three with positive probability, it has positive excess by invariance and minimum degree two. Remove all edges whose switching regions extend beyond radius $R$ of their midpoints, choosing $R$ large enough to retain positive excess. Repeat leaf deletion. Excess cannot decrease, since the density of edges removed in each round is at most that of vertices removed. Bounded degrees give the same conclusion at the limit.

Let $b_*>0$ be the remaining density of vertices of degree at least three, called branch vertices. Every path leaving a branch vertex through degree-two vertices reaches another branch vertex almost surely. Otherwise all vertices on a one-sided infinite such path could send unit mass to the last branch vertex, contradicting mass transport. Suppress the degree-two paths and omit components with no branch vertices, obtaining a forest $J$ with degrees in $[3,d]$.

We thin $J$ so that a branch point costs order $t^3$ in probability while a conflict between different components costs only order $t^4$. To make the survival probability of a directed branch independent of its degree, we use different opening probabilities at different degrees.

Condition on the entire construction so far. For $0<t<1$, independently open each vertex of degree $k$ in $J$ with probability
\[
            p_k=\frac{t}{1-(1-t)^{k-1}}\in[1/(d-1),1] .
\]
A directed edge receives a signal from its tail if an infinite open path starts there and avoids that edge. Every such signal has probability $t$. Indeed, start the finite-depth tests with boundary signals certain. If the incoming probabilities from the other branches lie in $[t,t+e]$, independence gives outgoing probability at least $t$ and excess at most
\[
  e\max_{3\le k\le d}
       \frac{(k-1)(1-t)^{k-2}}{1+(1-t)+\cdots+(1-t)^{k-2}} .
\]
The multiplier is strictly below one, and the tests decrease to the infinite-path event.

Keep edges with signals in both directions. An edge survives with probability $t^2$. At an open vertex the number of incoming signals has law $\operatorname{Bin}(k,t)$, and if at least two arrive, exactly that many incident edges survive. Otherwise none survive. All choices use fresh iid labels, and the infinite-path test is measurable as a decreasing limit. Reinsert the suppressed paths of the surviving edges and discard isolated vertices. The minimum degree is two, and the density of vertices with degree at least three is at least $b_*t^3/(d-1)$, by considering three specified incoming branches. Thus the excess is at least $b_*t^3/(2(d-1))$, irrespective of the lengths of the paths.

Any original auxiliary edge survives with conditional probability at most $t^2$. Survival events in different original components are independent. Remove every surviving edge whose midpoint is within $2R+1$ of a surviving midpoint of a different original component. By a union bound the lost density is at most $|B_{2R+1}|t^4$, where $B_l$ is a radius-$l$ ball in $T_d$. For sufficiently small $t$ the excess stays positive. We can now select all remaining midpoints, remove their fixed endpoints once each, and perform the switches. Within a component the operations are compatible and across components they are separated. Switches have zero net density cost by mass transport. The excess is therefore a positive density gain, contradicting local optimality.
\end{proof}

\subsection{Counting the forest condition}
In the finite approximations we can make the auxiliary graph acyclic by removing $o(n)$ edges. Indeed, after $k$ parallel leaf deletions remove edges incident to vertices of remaining degree at least three. Their density tends to zero as $k\to\infty$ after local convergence, by Lemma~\ref{lem:forest}. In the remaining graph of maximum degree two, remove one edge per cycle. For fixed $l$ the short cycles of length at most $l$ number $o(n)$ by local convergence, and the longer cycles number at most $n/l$. Restoring the leaves creates no cycle. The same argument applies with the iterated limits of Section~\ref{sec:stars}.

Given $N$ fixed vertices and $m'$ midpoints, the $2m'$ specified midpoint slots map by a uniform injection to the $dN$ fixed slots. The auxiliary graph is thus a uniform pairing of a uniform $2m'$-subset of these slots. This is independent of the pairing of the $\M$ and $\OO$ classes. If $j=o(n)$ edges may be deleted, take a union bound over the $\binom{m'}j=\exp(o(n))$ choices. Each remaining subset has the same uniform model with $m'-j$ edges. It suffices to bound the probability of a forest.

Set $k=m'/N$ and $u=2k/d$. Protect all remaining slots of vertices with at least two slots left. Success in Lemma~\ref{lem:delete} is exactly the forest event. Use $f(v)=\one_{\{v>t\}}$ for $0<t<1$. The denominator integral is $1-t^2$. The numerator is the probability that no vertex has two selected slots with values at most $t$. Select slots independently with probability $p$ and condition on the count being $2m'$. Before conditioning, the desired event has probability $[(1-pt)^D(1+Dpt)]^N$. The conditioning event has probability at least
$(dN+1)^{-1}\exp\{-dN\KL{u}{p}\}$, where the divergence is between Bernoulli laws. This follows by comparison with the mode at parameter $u$. Up to a polynomial factor the forest probability is therefore bounded by $\exp(NB)$, with
\[
 B=D\log(1-pt)+\log(1+Dpt)-k\log(1-t^2)+d\KL{u}{p}.
\]
A forest requires $k<1$. For $k\le k_c=d/(2D)$ use $B_d(k)=0$. For $k_c<k<1$ choose
\[
             t=\frac{Du-1}{1-u},\qquad
             A=1-(1-u)t^2,\qquad p=u/A .
\]
Then $0<t<1$ and $u<A<1$. The identities $A(1-pt)=(1-t)Du$ and $A(1+Dpt)=1+t$ give
\[
 B=B_d(k)=D\log(Du)-(1-k)\log(1-t)-(D-k)\log(1+t).
\]
This extends continuously to one. Differentiating gives $B_d'(k)=\log(1-t^2)\le-4(k-k_c)^2$ above $k_c$, since $t=2D(k-k_c)/(d-2k)\ge2(k-k_c)$. Hence for any $\tau\ge0$,
\begin{equation}\label{eq:cubic}
 B_d(k)\le-\tfrac43(k-k_c)_+^3
              \le4\tau^2(k_c+2\tau/3-k).
\end{equation}

Returning to the limiting law $P$ with $a>0$, set $k=P(|S|=2)/a\le1$. Independence of the two pairing choices and the first moment give
\[
            0\le\Gamma(P)+dh\,\ell_D(M/(dh))+a B_d(k).
\]
At the entropy maximizer $p$ from \eqref{eq:family} the corresponding value is $k_0=dz/2$. By tilting $p$ with $\exp(-4\tau^2\one_{\{|S|=2\}})$,
\[
 -\KL{P}{p}-4\tau^2ak
   \le \log(1+ak_0(e^{-4\tau^2}-1))
   \le -4\tau^2ak_0(1-2\tau^2).
\]
Combining with $\Gamma(P)=\Sigma-\KL{P}{p}$ yields the constraint used below,
\begin{equation}\label{eq:trim}
      0\le\mathcal U(\alpha,M)
        -4\tau^2a\big[k_0(1-2\tau^2)-k_c-2\tau/3\big].
\end{equation}

\section{Excluding one overlap in degrees 18 and 19}\label{ap:overlap}

\subsection{The range of the marginal}
We argue by contradiction at a proposed factor density $\alpha\ge\alpha_0$. First we restrict the pair density $M$. Then we vary the overlap of two runs while keeping the marginals fixed. The affine choice of overlap in Proposition~\ref{prop:lowupper} will allow us to test a convex bound at the corners of boxes. Table~\ref{tab:range} lists the exact inputs for \code{uppers.py}.

\begin{table}[htbp]
\caption{Parameters for the overlap test.}\label{tab:range}
\centering\small
\begin{tabular}{@{}clllllll@{}}
\toprule
$d$&\multicolumn{1}{c}{$\alpha_0$}&\multicolumn{1}{c}{$\bar\alpha$}&\multicolumn{1}{c}{$M_-$}&\multicolumn{1}{c}{$M_0$}&\multicolumn{1}{c}{$\tau$}&\multicolumn{1}{c}{$a_c$}&\multicolumn{1}{c}{$\Delta$}\\
\midrule
18&.2068029&.20680942&.015703&.023002&.0394&.1875&.0133\\
19&.20058705&.20059614&.014538&.022851&.0445&.182&.01523\\
\bottomrule
\end{tabular}
\end{table}

\begin{lem}\label{lem:band}
If a factor optimizer has density $\alpha\ge\alpha_0$, then
$\alpha<\bar\alpha$, $M_-<M<M_0$ and $a^2<\xi(a)=2a_ca-a_c^2+\Delta<a$.
\end{lem}
\begin{proof}
The density satisfies $\alpha=L_d\le\rho_d<A_d$. Substituting
\[
  (\lambda,u)=(25.72,0.23086)\quad\text{or}\quad(26.63,0.22298)
\]
in \eqref{eq:var}, respectively, gives $A_d<\bar\alpha$. This restricts $\alpha$ to the band in Table~\ref{tab:range}.

\lead{The two endpoints}
At either $M=M_-$ or $M=M_0$ the rate $\mathcal U$ decreases with $\alpha$ on this band. Indeed, bracketing $x$ at the two endpoint densities gives
\[
 \partial_\alpha\Sigma=D\log a+\log C-d\log x-d\log o<0 .
\]
The derivative of the correction is $-2d(\ell_D(\zeta)-\zeta\ell_D'(\zeta))\le0$, with $\zeta=M/(dh)$, by concavity of $\ell_D$ and $\ell_D(0)=0$.

\lead{Too few pairs}
At $M_-$ the bounds give $s<z<1/D$ throughout the band. For smaller $M$ at fixed $\alpha$ we have larger $x$. The function $V_1(x)$ in Proposition~\ref{prop:upper} therefore increases, so $V_1(x)>\alpha/h$ persists, equivalently $z>s$. Also $z$ decreases, so \eqref{eq:opt} stays positive. Thus $M\le M_-$ would give
$\mathcal U(\alpha,M)\le\mathcal U(\alpha_0,M_-)<-7\cdot10^{-9}$, contradicting \eqref{eq:necessary}.

\lead{Too many pairs}
At $M_0$ we have $M_0/h>u_c$. For $M\ge M_0$ the rate decreases by \eqref{eq:opt}, while the deduction in \eqref{eq:trim} increases. For the latter, $a$ decreases with $M$ and
\[
           a k_0=\frac{dD h}2\frac{x^2}{B(x)-Dx}
\]
increases, since $(B(x)-Dx)/x^2$ has nonnegative coefficients and $x$ decreases. At $M_0$ the deduction is at least
\[
 4\tau^2(\alpha_0-M_0)
       [k_0(\bar\alpha,M_0)(1-2\tau^2)-k_c-2\tau/3],
\]
since the bracket is positive and $k_0=dz/2$ decreases with $\alpha$. In units of $10^{-6}$ this exceeds $16.99$ and $24.02$, respectively, while $\mathcal U(\alpha_0,M_0)$ is below $16.7$ and $23.58$. This contradicts \eqref{eq:trim} and proves $M<M_0$.

Finally $\xi(a)-a^2=\Delta-(a-a_c)^2$. Checking the endpoints of $[\alpha_0-M_0,\bar\alpha-M_-]$ gives $a^2<\xi(a)<a$.
\end{proof}

\subsection{An entropy bound for the joint law}
\begin{lem}\label{lem:plane}
Let $\Pi$ be an exchangeable pair of legal stars with reversible joint letter distribution $Q$ that is positive semidefinite as a matrix. Suppose the common marginal satisfies the bounds in Lemma~\ref{lem:band} and the joint fixed probability is $\xi(a)$. Then $\Gamma(\Pi)<0$.
\end{lem}
\begin{proof}
Write $\xi=\xi(a)$, $Y=dQ_{\A\B}$ and $b=2M$. In the order $\A,\B,\M,\OO$ we have
\[
 dQ=\begin{pmatrix}
  d\xi&Y&\vartheta&N\\Y&d\xi&\vartheta&N\\
  \vartheta&\vartheta&\omega&\ell\\ N&N&\ell&\chi
 \end{pmatrix},\qquad
 \begin{aligned}
 v&=a-\xi,& K&=dv-Y,\\
 N&=K-\vartheta,& \ell&=b-2\vartheta-\omega,\\
 \chi&=do-2N-\ell,&H_1&=v-\vartheta .
 \end{aligned}
\]
Each entry of $dQ$ counts the expected number of slots of the indicated kind in a pair of stars. For instance, an $(\A,\M)$ slot identifies a fixed--free pair, and every such pair has exactly one such slot. By reversal, $(\B,\M)$ has the same expected count. It identifies a blocked--free pair whose free slot belongs to the blocked word. Denote by $\zeta$ the probability of a free--blocked pair whose free slot is outside the blocked word. The class masses for a specified order are therefore
\[
\begin{array}{ll@{\qquad}ll}
 \text{fixed--fixed}&\xi &\text{free--free, same slot}&\omega\\
 \text{fixed--free}&\vartheta &\text{free--free, different slots}&\eta=\ell-\zeta\\
 \text{fixed--blocked}&H_1&\text{free--blocked, inside}&\vartheta\\
 \text{blocked--blocked}&r_0=1-a-b-v-\zeta&\text{free--blocked, outside}&\zeta .
\end{array}
\]
Since a blocked word has size at least two, $Y\ge2H_1\ge2v-b$. The fixed--free pairs contribute $D\vartheta$ to $N$, so $K\ge d\vartheta$.

Choose $G,w,T>0$ and put $u=Gw$. Weight a fixed--blocked pair of blocked size $j$ by $(GT)^j$, a free--blocked pair by $u^j$, and two blocked words of sizes $i,j$ and intersection size $k$ by $G^{i+j}w^{i+j-2k}$. All other weights are one. The sums of weights, with the free slot specified in $B_1,C_1$, are
\begin{align*}
 A_1&=(1+GT)^d-1-dGT,\quad B_1=u((1+u)^D-1),\quad C_1=(1+u)^D-1-Du,\\
 D_1&=(1+2u+G^2)^d-2(1+u+d(u+G^2))(1+u)^D\\
    &\hspace{25mm}+1+2du+d(G^2+Du^2).
\end{align*}
For $D_1$ each slot has weights $1,u,u,G^2$ according to its membership in the two words. Excluding words of size zero and one on either side gives the formula by inclusion--exclusion. The mean exponents of $G,T,w$ are $2da,2Y,2K$ respectively. For $w$, use the mean intersection $d\xi$ of blocked words, counted with their joint mass, by reversal. A class of mass $p$ and total weight $Z'$ contributes at most $-\psi(p)+p\log Z'$ minus its contribution to the expected log weight. This follows by nonnegativity of relative entropy with respect to the normalized weights in the class. Summing and subtracting $dH(Q)/2$ gives
\begin{align*}
 \Gamma(\Pi)\le U={}&D\psi(\xi)+\psi(Y)+2\psi(N)+\tfrac12\psi(\chi)+\psi(\ell)\\
 &-2\psi(\vartheta)-2\psi(H_1)-\tfrac12\psi(\omega)-\psi(\eta)-2\psi(\zeta)-\psi(r_0)\\
 &-d(\tfrac12-\xi)\log d+2H_1\log A_1+2\vartheta\log(d^2B_1)+\omega\log d\\
 &+\eta\log(dD)+2\zeta\log(dC_1)+r_0\log D_1
    -2da\log G-2K\log w-2Y\log T .
\end{align*}

\lead{Eliminating three variables}
We retain $(a,b,Y)$ and eliminate $(\vartheta,\omega,\zeta)$ by a quadratic bound. The aim is to leave a convex function of the retained variables, so its maximum on a box is attained at a corner.

Write $L_1=d-2da-2b-2K$, $J_1=L_1-8M_0$, so $\chi=L_1+4\vartheta+\omega$. Subtract the convex function of $(a,b,Y)$ given by
\[
 \mathcal C=D\psi(\xi)+\psi(Y)+\frac{2d}{d-4}\psi(K)+\tfrac12\psi(J_1).
\]
Along a line in the positive domain put $D_t=(t')^2/t$ for affine $t$. When $K\ge d\vartheta$, $b\le2M_0$ and $J_1>0$, Cauchy--Schwarz gives
\begin{align*}
 D_\ell&\le D_\eta+D_\zeta,\\
 2D_N&\le 2(K')^2/(K-4\vartheta)+\tfrac23D_\vartheta
          \le\tfrac{2d}{d-4}D_K+\tfrac23D_\vartheta,\\
 \tfrac12D_\chi&\le (L_1')^2/(2(\chi-12\vartheta-2\omega))
             +\tfrac23D_\vartheta+\tfrac14D_\omega
           \le\tfrac12D_{J_1}+\tfrac23D_\vartheta+\tfrac14D_\omega .
\end{align*}
Indeed $\chi-12\vartheta-2\omega=L_1-8\vartheta-\omega\ge L_1-4b\ge J_1$. Since $\psi(t)''=D_t$ on the line, $U_0=U-\mathcal C$ satisfies
\[
 U_0''\le-\tfrac23D_\vartheta-\tfrac14D_\omega-D_\zeta-2D_{H_1}-D_{r_0}.
\]
Each inner variable $\vartheta,\omega,\zeta$ is at most $2M_0$. Integrate twice from a positive trial point, denoted by a subscript $*$, and complete the three squares. With $v=(a,b,Y)$ and $g_i$ the inner partial derivatives of $U_0$ at the trial, this yields
\begin{equation}\label{eq:plane}
 \Gamma(\Pi)\le\mathcal C(v)+(U_0)_*+\nabla_v(U_0)_*\cdot(v-v_*)
       +M_0\big(\tfrac32g_\vartheta^2+4g_\omega^2+g_\zeta^2\big).
\end{equation}
Continuity permits zero masses at the target. The right side is convex in $v$, which is affine in $(\alpha,M,Y)$.

\lead{Finite verification}
Positive semidefiniteness gives $Y\le d\xi$. With $\xi_{\max}=\xi(\bar\alpha-M_-)$ it suffices to cover
\[
 [\alpha_0,\bar\alpha]\times[M_-,M_0]\times
                  [2(\alpha_0-2M_0-\xi_{\max}),\,d\xi_{\max}].
\]
Both $K$ and $J_1$ are positive throughout. The files \code{upper18.json.xz} and \code{upper19.json.xz} specify successive midpoint cuts and one trial per resulting box. For every trial the program checks the domain conditions and evaluates \eqref{eq:plane} at all eight corners. In degree 18 the 355 boxes give an upper bound below $-8.22\cdot10^{-8}$. In degree 19 the 313 boxes give a bound below $-6.6\cdot10^{-8}$. This proves the lemma.
\end{proof}

\section{The scalar fixed points}\label{ap:scalar}

We prove Lemma~\ref{lem:scalar}. Throughout this appendix $q=q_*$, $A=\lambda-1$, $\ell=\log\lambda$, and $\nu$ solves \eqref{eq:scalar} with mean $q$. We shall use $x,y$ for the integration variable and its complement, and $M$ for a scalar coefficient. The fixed point equation lets us replace the $d$-fold product by a quadratic functional of a single probability law. Completing squares will reduce the problem to an expectation of a function of one variable. We use four moments of the equation to make that expectation strictly negative.

The estimates are needed for $\nu\notin\{\delta_q,B_q\}$, although the identities also apply at those two laws.

\subsection{Eliminating the product of \texorpdfstring{$d$}{d} variables}
Bias the input law in two ways and introduce the constants
\[
 \dd P(x)=\frac{x}{q}\dd\nu(x),\qquad \dd Q(x)=\frac{1-x}{1-q}\dd\nu(x),
 \qquad r=\frac{q}{1-q},\quad L=Dr,\quad M=(d-2)r.
\]
Write $x,x'$ for independent draws from $P$ and $y=1-x$. Bias \eqref{eq:scalar} by $x/q$. The normalizer $1+AG$ cancels and the product law is biased by $G/t$. Inverting the map $G\mapsto\lambda G/(1+AG)$ gives
\begin{equation}\label{eq:distribution}
     b(x)=\frac{x}{1+Ay}\ \overset{\cL}{=}\ \prod_{i=1}^D(1-X_i)
                 \quad\text{for independent } X_i\sim Q .
\end{equation}
Define, with endpoint values by continuity,
\[
 e(a)=1+\frac{1-a}{a}\log(1-a)=\sum_{k\ge1}\frac{a^k}{k(k+1)},\qquad
 g_0(v)=(1+1/v)\log(1+v)-1 .
\]
Write $H_i=\E_{Q^i}g_0(A\prod_{j=1}^i(1-X_j))$. Subtracting $F(B_q)$ gives
\[
 \frac{F(\nu)}{c q(1-q)/\Ze}
    =H_d-H_0+\frac{dr}{2}\big(e(c)-\E_{P^2}e(cxx')\big),
\]
since $\HH(1+v)=v(1+g_0(v))$, $\HH(1-a)=a(e(a)-1)$ and $A(1-q)^d/Z=cq(1-q)/\Ze$. For $a=v/(1+v)$ we have
\[
 g_0(v)=\log(1+v)-e(a),\qquad
 g_0(v)-g_0(v(1-u))=\frac{u}{1-u}\big(e(a)-e(au)\big).
\]
With $v=Ab(x)$ we get $a=cx$. Apply \eqref{eq:distribution} and use $u\dd Q(u)/(1-u)=r\dd P(u)$ in the last factor. At $u=0$ the difference on the left vanishes. At $u=1$ there is no $Q$ mass and the difference on the right after the change of measure is zero. Thus
\begin{align*}
 H_D-H_0&=\E_P[e(c)-e(cx)-\log(1+Ay)],\\
 H_d-H_D&=-r\,\E_{P^2}[e(cx)-e(cxx')].
\end{align*}
Define
\begin{align*}
 z_a(y)&=e(a)-e(a(1-y)),\qquad J_\lambda(y)=\log(1+(\lambda-1)y),\\
 K_c(x,x')&=e(c)-e(cx)-e(cx')+e(cxx')
     =\sum_{k\ge1}\frac{c^k(1-x^k)(1-x'^k)}{k(k+1)} .
\end{align*}
Combining the three expectations yields the identity
\begin{equation}\label{eq:fixedF}
 \boxed{\quad\frac{F(\nu)}{c q(1-q)/\Ze}
  =(1+L)\E_P z_c(y)-\E_P J_\lambda(y)-\frac M2\E_{P^2}K_c(x,x').\quad}
\end{equation}

\subsection{Four moment constraints}

For $0<s\le1$ put
\[
 w_s(y)=\frac{y(1-y^s)}{s(1-y)},\quad
 h_{s,\lambda}(y)=\frac{1-b(x)^s}{s},\quad
 \phi_s(u)=\frac{1-(1-rsu)^D}{s},\quad u_s=\E_P w_s(y).
\]
Taking $s$-th moments in \eqref{eq:distribution} gives the exact constraint
\begin{equation}\label{eq:mom}
                \E_P h_{s,\lambda}(y)=\phi_s(u_s),
             \qquad \E_Q(1-X)^s=1-rs u_s .
\end{equation}
Here $w_s$ increases concavely from zero to one, by the formula
$w_s(y)=\frac{1+s}{s}\int_0^1(y+v(1-y))^s\dd v-1/s$.
It decreases with $s$ since $(1-y^s)/s=\int_y^1v^{s-1}\dd v$. Also $\phi_s$ is concave. We use $s\in\{1/4,1/2,3/4,1\}$.

\begin{lem}\label{lem:sep}
For every mean-$q$ fixed point $\nu\notin\{\delta_q,B_q\}$,
$\displaystyle 0<u_{3/4}\le u_{1/2}<0.77$.
\end{lem}
\begin{proof}
Positivity follows from $\nu\ne B_q$. Put $u=u_{1/2}$ and $u_0=w_{1/2}(1-q)$. Since $xw_{1/2}(1-x)=2(1-x)-2(1-x)^{3/2}$ is strictly concave, $\nu\ne\delta_q$ implies $u<u_0$.

The function
\[
             x^{3/2}(1-cx)^{-1/2}-\tfrac{17}5(1-x)^{3/2}
\]
lies above its tangent at $q$. Indeed the ratio of the two second derivatives without the coefficient $17/5$ is $R_c(x)=\sqrt{(1-x)/x}(1-cx)^{-5/2}$, whose derivative has sign $6cx-5cx^2-1$. On $[0,1/2]$, $R_c\ge R_{26/27}>17/5$. The latter minimum occurs in $[0.2097,0.2098]$ and even using the right endpoint in the first factor and the left in the second gives the strict inequality. On $[1/2,1]$ the ratio first increases and then decreases, so the first derivative of the displayed function has its minimum at an endpoint. Both endpoint derivatives exceed the derivative at $q<1/4$, since the derivative at one is $\sqrt\lambda(1+\lambda/2)$ and that at $q$ is less than seven.

Integrate the tangent inequality against $\nu$ and apply \eqref{eq:mom}. This gives
\[
 2\sqrt\lambda\left[(1-ru/2)^D-\sqrt t\right]\ge\tfrac{17}5(u_0-u).
\]
The difference of the two sides is convex in $u$ and vanishes at $u_0$. Subsections~\ref{sec:finite} and~\ref{sec:tail} verify $u_0>0.77$ and
\begin{equation}\label{eq:separation}
  2\sqrt\lambda\left[(1-0.77r/2)^D-\sqrt t\right]<\tfrac{17}5(u_0-0.77).
\end{equation}
This excludes $[0.77,u_0)$.
\end{proof}

\subsection{A pointwise upper bound}

Choose finitely many $a_i\in[0,1)$ and real coefficients $\tau_i$. Write
\[
  T_k=\sum_i\tau_i(1-a_i^k),\qquad N_c=\sum_{i,j}\tau_i\tau_jK_c(a_i,a_j),
 \qquad G_c(y)=z_c(y)-\sum_i\tau_i K_c(x,a_i)+N_c/2 .
\]
The following bound allows signed coefficients. Completing squares,
\[
 \E_{P^2}K_c(x,x')-2\sum_i\tau_i\E_P K_c(x,a_i)+N_c
      =\sum_{k\ge1}\frac{c^k}{k(k+1)}
             \big(\E_P(1-x^k)-T_k\big)^2\ge0 .
\]
Since $L=r+M$, \eqref{eq:fixedF} now yields
\begin{equation}\label{eq:square}
 \frac{F(\nu)}{c q(1-q)/\Ze}\le
     \E_P\left[(1+r)z_c(y)+M G_c(y)-J_\lambda(y)\right].
\end{equation}
Both $G_c$ and $z_c$ are nonnegative and nondecreasing in $c$ up to and including $c=1$. Indeed the multiplier of $c^k/(k(k+1))$ in $G_c$, with $W=1-x^k$, equals
$(T_k-W)^2/2+W-W^2/2\ge0$.
For evaluation use
\begin{equation}\label{eq:G}
       G_c(y)=\left(1-\sum_i\tau_i\right)z_c(y)+\sum_i\tau_i z_{ca_i}(y)+N_c/2 .
\end{equation}

\subsection{Degrees 20 to 999}\label{sec:finite}

For $20\le d\le999$ use the root intervals in Appendix~\ref{ap:roots}. On each interval \code{finite.py} also checks $u_0>0.77$ and \eqref{eq:separation}.

\lead{Degree groups}
Within a group take outward bounds $\lambda_-\le\lambda\le\lambda_+$, $r\le R$, $M\le M_+$ using the individual enclosures. Let $c_+=1-1/\lambda_+$ and
\[
       U(y)=(1+R)z_{c_+}(y)+M_+G_{c_+}(y)-J_{\lambda_-}(y).
\]
Its expectation bounds \eqref{eq:square} from above. Use $a_i=0,3/5,122/125$. Set $s=3/4$, $u=u_s$ and let $\Phi$ be the pointwise minimum over the functions $\phi_s$ in this group. For $u\in[l,h]$ and $A_0\ge0$, $B_0\in\mathbb R$, the function
\begin{equation}\label{eq:test}
 U(y)+A_0h_{s,\lambda_+}(y)-B_0w_s(y)
          +\max_{v\in\{l,h\}}\big(B_0v-A_0\Phi(v)\big)
\end{equation}
has expectation at least $\E_P U(y)$, by \eqref{eq:mom}, monotonicity of $h_{s,\lambda}$ in $\lambda$ and concavity in $u$ of $A_0\phi_s(u)-B_0u$. In singleton groups $20\le d\le39$ also add terms
\begin{equation}\label{eq:tangent}
 \gamma\left[\phi_j(v)+\phi_j'(v)\big(w_j(y)-v\big)-h_{j,\lambda_-}(y)\right],
      \qquad \gamma\ge0,\quad j\in\{1/4,1\},\quad 0\le v\le1 .
\end{equation}
These have nonnegative expectation by the tangent inequality for $\phi_j$ and \eqref{eq:mom}.

In the first interval $0<u\le h$ set $\tau_i=0$, $B_0=A_0\Phi(h)/h$ (or use a certified lower bound on $\Phi(h)$ and take the constant to be zero), with auxiliary tangents at $v=0$. The constant in \eqref{eq:test} is then zero. The test sum vanishes at $y=0$ and is strictly negative for $y>0$. This suffices since $u>0$. All other intervals use a strict upper bound everywhere on $[0,1]$.

\lead{Data format}
The second list in \code{finite.json} has one row per degree group. It records both degree endpoints, the first $h$, the first $A_0$ with any auxiliary weights in order $1/4,1$, and all subsequent intervals. Each subsequent row gives the right endpoint, the triple $\tau$ followed by $A_0,B_0$, and the list of triples $(4j,v,\gamma)$. All real entries here have denominator $10^{12}$. For example, the first interval at degree 20 ends at $0.00012$ with
\[
       (A_0,\gamma_{1/4},\gamma_1)
       =(1.785962615627,\,0.018351070353,\,1.132897499212).
\]

\lead{From points to intervals}
Suppose each summand $f_i$ of a function $f$ on $[a,b]$ is convex or concave there, with coefficients included. For $m=(a+b)/2$,
\begin{equation}\label{eq:chord}
   \max_{[a,b]} f\ \le\ \max(f(a),f(b))+
                \sum_i\big(2f_i(m)-f_i(a)-f_i(b)\big)_+ .
\end{equation}
A convex term is below its chord. Subtract the chord from a concave term. The resulting nonnegative concave function vanishes at both ends, so its value at the midpoint is at least half its maximum.

The functions $z_a,w_j,J_\lambda$ are concave. We split also at each interior sign change given by
\[
 h''_{j,\lambda}(y)=
 \frac{\lambda(1-y)^{j-2}}{(1+(\lambda-1)y)^{j+2}}
       \big((1-j)\lambda-2(\lambda-1)(1-y)\big).
\]
Apply \eqref{eq:chord}, bisecting when necessary. On the first subinterval $[0,b]$ of the first test divide by $y$. For each term vanishing at zero the ratio lies between the right derivative and the value at $b$ divided by $b$. The right derivatives of $z_a,J_\lambda,h_{j,\lambda},w_j$ are respectively
\[
            -\log(1-a)/a-1,\qquad \lambda-1,\qquad \lambda,\qquad 1/j
\]
with $z_0=0$. The verifier \code{finite.py} checks strict negativity and coverage up to $0.77$. It uses 105 degree groups, 1188 moment intervals and 49\,846 intervals in $y$. This proves $F(\nu)<0$ at the required fixed points for $20\le d\le999$.

\subsection{A uniform bound for all larger degrees}\label{sec:tail}

For $d\ge1000$ it is enough to use $s=1/2$. We first confine the parameters and the moment to ranges admitting a common finite certificate.

\begin{lem}\label{lem:large}
For every $d\ge1000$,
\begin{equation}\label{eq:large}
 q<0.014,\qquad r<0.0141,\qquad
 \ell\ge\ell_0:=\log 500,\qquad 2\ell-2.03\le L\le 2\ell-1.84 .
\end{equation}
Moreover \eqref{eq:separation} holds, and $0.02<u_{1/2}<0.77$ for each fixed point other than $\delta_q,B_q$.
\end{lem}
\begin{proof}
Appendix~\ref{ap:qtail} gives $\lambda>49$ and $q<2\log(d)/d$. Thus $q<0.014$, $r<0.0141$ and $Lq<0.2$ by monotonicity of $(\log d)^2/d$. Identity \eqref{eq:fixedF} at the fixed point $\delta_q$ with $F=0$ yields
\[
 \ell=(1+dr/2)e(c)+C,\qquad
 C=g_0\!\left(\frac{cq}{1-cq}\right)-r e(cq)-\frac M2 e(cq^2).
\]
Here $g_0(z/(1-z))=\sum_{k\ge1}z^k/(k+1)$, so the first term of $C$ lies between $cq/2$ and $r/2$. As $e(z)\le z$, we have $0<cq(1/2-r-Lq/2)\le C\le r/2$. Since $e(c)=1-\ell/(\lambda-1)$,
\[
  2\ell-2-2r\le L\le 2\ell-2+\Delta(\ell),\qquad
      \Delta(a)=\frac{2a^2}{\exp(a)-1-a}.
\]
The correction decreases above $3.7$. From $\lambda=r((1+r)^D-1)$ we have $\ell<\log r+L$, hence $\ell>2-\Delta(\ell)-\log r$. If $\ell\le\ell_0$, then $\ell>3.7$ implies $\Delta(\ell)<0.8$ and $r=L/D<0.0113$. This yields $\ell>5.68$, whence $\Delta(\ell)<0.23$. Substituting once more gives $\ell>\ell_0$, a contradiction. Now $\Delta(\ell_0)<0.16$, proving \eqref{eq:large}.

As $u_0\ge1-q>0.986$, the right side of \eqref{eq:separation} exceeds $0.73$. By $t\ge\exp(-L)$ and \eqref{eq:large}, its left side is at most
\[
       2\exp(0.78155-0.27\ell)-2\exp(0.92-0.5\ell).
\]
At $\ell_0$ this is less than $0.61$ and has negative derivative. The derivative stays negative since the second exponential decays faster. Lemma~\ref{lem:sep} gives the upper bound on the moment.

For the other direction put
\[
 B=\E_P\frac{\sqrt y}{1+\sqrt y},\qquad C'=\E_P\sqrt{y/x}.
\]
The size bias gives $0<C'<\infty$ since $\nu\ne B_q$ and $x\sqrt{y/x}\le1/2$. We have $b(x)^{-1}-1=\lambda y/x$. With $Z_i=(1-X_i)^{-1}$ under $Q$, expand $\prod_{i=1}^{D} Z_i-1=\sum_{j=1}^D (Z_j-1)\prod_{i<j}Z_i$. By \eqref{eq:distribution}, subadditivity of the square root and independence,
\[
       \sqrt\lambda\, C'\le r C'\sum_{j=0}^{D-1}(1+rB)^j .
\]
Indeed $\E_Q\sqrt{Z_i-1}=r C'$ and $\E_Q\sqrt{Z_i}=1+rB$. The latter follows by writing the difference $\sqrt{Z_i}-1$, including at $X_i=0$. Hence $\sqrt\lambda B\le\exp(LB)-1$. But $1+\sqrt\lambda/10>\exp((2\ell-1.84)/10)$, since it holds at $\lambda=500$ and the ratio increases for $3\sqrt\lambda>20$. The function $(\exp(Lv)-1)/v$ increases for $v>0$. Thus $B>1/10$ and
\[
     u_{1/2}=\E_P\frac{2y}{1+\sqrt y}
       \ge2\E_P\left(\frac{\sqrt y}{1+\sqrt y}\right)^2\ge 2B^2>0.02.\qedhere
\]
\end{proof}

\subsection{Two tests independent of the degree}

The goal is a bound affine in $p=\ell-\ell_0\ge0$. If both the constant and the slope are negative uniformly, one calculation suffices for all $d\ge1000$.

Let $J_0=J_{500}(y)$, $j_0=500y/(1+499y)$, $w=w_{1/2}(y)$, $u=\E_P w$, $V_0=2\ell_0-2.03$ and $U_0=2\ell_0-1.84$. Convexity in $\ell$ gives $J_\lambda(y)\ge J_0+p j_0$. By \eqref{eq:mom} the variable
\[
        g_*=\sqrt x\exp\big((Lu-J_\lambda(y))/2\big)
\]
has expectation $\exp(Lu/2)(1-ru/2)^D\le1$. For any constant $\eta>0$ and $0\le\rho=\rho(y)\le1$ let $D_\eta(\rho)=\rho\log(\rho/\eta)-\rho+\eta$. The nonnegativity of $D_{\eta g_*}(\rho)$ gives
\[
 -\rho J_\lambda(y)\le -\rho(Lu+\log x)+2D_\eta(\rho)+2\eta(g_*-1).
\]
The last term has nonpositive expectation. We take $\rho=0$ at $x=0$ with the usual zero-product convention. The logarithm is integrable under $P$ by size bias.

In \eqref{eq:square} increase $c$ to one, use $M\le L\le U_0+2p$, $r\le0.015$ and $L\ge V_0+2p$, and take $a_i=0,17/20$. Apply the preceding inequality to $-\rho J_\lambda$ and the tangent bound to the remaining part. Since $\E_P(w-u)=0$, for any real constants $m,n$ we obtain
\begin{equation}\label{eq:T}
 \frac{F(\nu)}{c q(1-q)/\Ze}\le\ell_0\E_P T_0+p\E_P T_1 ,
\end{equation}
where
\begin{align*}
 T_0&=\frac{1.015 z_1(y)+U_0G_1(y)-(1-\rho)J_0
    -\rho(V_0u+\log x)+2D_\eta(\rho)}{\ell_0}+m(w-u),\\
 T_1&=2G_1(y)-(1-\rho)j_0-2\rho u+n(w-u).
\end{align*}

For each of 13 intervals covering $[0.02,0.77]$, the file \code{infinite.json} gives the right endpoint and the coefficients $(\tau_0,\tau_1,\eta,m,n)$ in units of $10^{-9}$, followed by a partition of $[0,1]$ in $y$. A pair $(j,b)$ means an interval of length $2^{-j}$ with $\rho=b\,10^{-7}$. Either adjacent value works at a shared endpoint. Both tests are affine in $u$, so check its two endpoints. In $y$, apply \eqref{eq:chord} with $z_1(y)=-y\log(y)/(1-y)$ by continuity. The variable part of $G_1$ is $(1-\tau_0-\tau_1)z_1(y)+\tau_1 z_{17/20}(y)$ with nonnegative coefficients. The terms $-J_0,-j_0,-\log x$ are convex. Thus only the two $z$ terms and possibly $w$ contribute to the excess above a chord.

The verifier \code{infinite.py} proves $T_0,T_1<0$ throughout the 177 subintervals and checks the numerical constants of Lemmas~\ref{lem:sep} and~\ref{lem:large}. Equation~\eqref{eq:T} now proves strict negativity at all the remaining fixed points, completing the proof of Lemma~\ref{lem:scalar}.

\section{Solutions close to the constant law}\label{ap:near}
Throughout the remaining estimates use the parameters of Table~\ref{tab:plant} and put
\[
  k=D-1,\qquad \eps=1-R=z\beta,\qquad
  A=U-Y,\quad B=X-W,\quad
  \bA=y(1/R-1),\quad\bB=q\beta .
\]
Thus $A,B$ are nonnegative with means $\bA,\bB$. Recall $\xi=X$, $\eta=1-\xi=RU$. Write $P_X$ and $Q$ for the laws of a message biased by $\xi/q$ and $\eta/y$, respectively. We use the same subscripts for independent products. Unsubscripted expectations refer to the original law $\omega$.

We evaluate one fractional moment of the recursion in two ways. If $\xi$ has positive variance, the marginal law alone forces a discrepancy of at least a certain multiple of that variance. The other coordinates can account for strictly less. To control them we first give a bound that is also used in Appendix~\ref{ap:far}.

\subsection{A bound used in both regimes}
On $D$ inputs put $N=P-G$ as in \eqref{eq:update}. For a bounded function $j$ of a message let
\[
 J_0=\sum_i j(v_i)X_i\prod_{r\ne i}Y_r,\qquad m_0=\frac{yH_\pi}{1-\gamma q},\qquad
 l=\left[\frac{q(1-\gamma)m_0}{y(1-(2\gamma-1)m_0)}-\frac{\bA}y\right]_+ .
\]
Then with $\kappa=(1-l)^k$,
\begin{equation}\label{eq:mid}
    \frac1{1-y^D}\E\frac{J_0^2}{N}\le \kappa z\E_{P_X}j^2 .
\end{equation}
All fractions with vanishing denominator and numerator in such bounds are set to zero. Indeed $N$ is the integral from zero to one of the derivative of $\prod_i(Y_i+tX_i)$. This derivative is convex by nonnegativity of the coefficients. Its midpoint value bounds the integral from below, so Cauchy--Schwarz gives
\[
 \frac{J_0^2}{N}\le\sum_i j(v_i)^2X_i
                    \prod_{r\ne i}\frac{Y_r^2}{Y_r+X_r/2}.
\]
It suffices to show $\E[Y^2/(Y+X/2)]\le y(1-l)$, since $D q y^k/(1-y^D)=z$. The map $Y\mapsto YX/(2Y+X)$ is increasing and 1-Lipschitz. Replacing $\eta$ by $Y$ thus loses at most $(\eta-Y)_+\le A$. For $u=\eta/(1-\gamma\xi)$ we have $\E_{P_X}u=m_0$ and
\[
 \E\frac{\eta X}{2\eta+X}
 =q\E_{P_X}\frac{\eta}{1+\eta}
 =q\E_{P_X}\frac{(1-\gamma)u}{1-(2\gamma-1)u}.
\]
The last fraction is convex and increasing as $\gamma>1/2$. Jensen gives $\E[YX/(2Y+X)]\ge yl$, as desired. A lower bound on $H_\pi$ can therefore be used in computing $\kappa$.

\subsection{One moment computed in two ways}
We prove Lemma~\ref{lem:near}. Under $Q$ write $e=Y/\eta-1$, setting it to zero if $\eta=0$. Then
\[
   -1\le e\le 1/R-1,\qquad \E_Q e=0,\qquad
    Y=\eta(1+e),\qquad Y+X=1+\eta e .
\]
In \eqref{eq:fp} biasing the output by $X$ biases the $D$ inputs independently by $U$. This follows by testing with $X$ times a function of the normalized message, and extends to bounded measurable tests by equality of measures. Write $G_0=\prod_i\eta_i$, $Z'=G_0+P-G$. Since $X^\dagger=\lambda R G_0$ and $U^\dagger=P-G$,
\[
 \frac{\xi}{\lambda-(\lambda-1)\xi}\quad\text{under }P_X
   \quad\overset{\cL}{=}\quad
 \frac{G_0}{Z'}\quad\text{under }Q^{\otimes D}.
\]
Here $Z'\ge G_0>0$ almost surely under the latter law. Set $p=3/8$ and in this appendix let $f(t)=t^{1+p}/(1-ct)^p$, $h(t)=(1-t)^{1+p}$. Taking powers gives
\begin{equation}\label{eq:two}
 \Err=\E f(\xi)-q\lambda^p\big(\E h(\xi)/y\big)^D
       =q\lambda^p\E_Q\left[(G_0/Z')^p-G_0^p\right].
\end{equation}
The left expression depends only on $\pi$. The right is small if the deviation $e$ is small. We compare both to $\sigma^2=\var(\xi)$.

\subsection{A lower bound using only the marginal}
Let $b_0=0.0381$ and suppose $\theta_\pi\le b_0$. By \eqref{eq:theta},
\[
 \sigma^2\le T:=\E\frac{(\xi-q)^2}{1-\gamma\xi}\le
            V_*:=\frac{b_0 qy(1-\gamma q)}{1-\gamma}.
\]
For $\sigma>0$ let $\dd\nu(t)=(t-q)^2\dd\pi(t)/((1-\gamma t)T)$. With continuous extension at $q$, put
\[
 \widehat a(t)=\frac{a(t)-a(q)-a'(q)(t-q)}{(t-q)^2},
                      \qquad a=f,h.
\]
Then $\E a(\xi)=a(q)+T\int(1-\gamma t)\widehat a(t)\dd\nu(t)$. Put $A_0=y^p$. Since $f(q)=q\lambda^p A_0^D$ and $h(q)/y=A_0$, Jensen's inequality for the $D$th power gives
\begin{align}
 \Err&\ge\E\left[(\xi-q)^2
 \big\{\widehat f(\xi)-\Phi\big(V_*(1-\gamma\xi),\widehat h(\xi)\big)\big\}\right],
                                                        \label{eq:pointwise}\\
 \Phi(w,u)&=q\lambda^p\frac{(A_0+wu/y)^D-A_0^D}{w} .\notag
\end{align}
Indeed, take the power inside the $\nu$ integral to bound the subtracted term, then use $T\le V_*$. The polynomial $\Phi$ increases in each nonnegative argument and is convex in $u$.

Both remainders are convex by the representation
$\widehat a(t)=\int_0^1(1-r)a''(q+r(t-q))\dd r$. Indeed the second derivatives
\[
 f''(t)=p(1+p)t^{p-1}(1-ct)^{-p-2},\qquad
 h''(t)=p(1+p)(1-t)^{p-1}
\]
are log-convex in the interior, and the remainders are continuous at the endpoints. Also $\widehat h$ increases to $p y^{p-1}$. On an interval $[a,b]$ of midpoint $m$, the expression in braces in \eqref{eq:pointwise} is at least
\[
     \widehat f(m)+\widehat f'(m)(t-m)
              -\Phi\big(V_*(1-\gamma a),\widehat h(t)\big).
\]
This is concave in $t$, so it suffices to check both endpoints. With partition points $0,8,12,16,18,19,20,24,32,48,64$ divided by $64$, the twenty tests in \code{moment.py} give
\begin{equation}\label{eq:momentlo}
   \Err/\sigma^2>0.01506\quad(d=18),\qquad
   \Err/\sigma^2>0.029315\quad(d=19).
\end{equation}

\subsection{Controlling the discarded coordinates}
Put $\tau^2=\E_Q e^2\le(1-R)/R$ by the range and mean of $e$. We need a bound proportional to $\sigma^2$. We obtain it in two steps, first controlling $B$ by $e$ and then using the recursion in the other direction. Under $P_X$ put $j=B/X-\beta$. The update gives $W^\dagger/X^\dagger=R^D\prod_i(1+e_i)$, so
\[
       \E_{P_X}j^2=R^{2D}\big[(1+\tau^2)^D-1\big]\le D\tau^2
\]
since $1+\tau^2\le1/R$. Set $j=0$ at $X=0$. Now bias the output by $U$. The input density is $N/(1-y^D)$, and $1-Y^\dagger/U^\dagger=B_1/N$ in \eqref{eq:update}. With $S=\sum_i X_i\prod_{r\ne i}Y_r$, we obtain
\begin{equation}\label{eq:twoparts}
 R^2\tau^2=\frac1{1-y^D}\E\frac{(B_1-z\beta N)^2}{N},
       \qquad B_1-z\beta N=J_0+\beta(S-zN).
\end{equation}
Use \eqref{eq:mid} at $H_\pi=1-b_0$ for the first term.

For the other term bias the law by $Y+X=1+\eta e$ and take $t=X/(Y+X)$. Its mean is $q$ and its variance satisfies
\begin{align*}
 v_t&=\sigma^2-\E[(\xi^2-q^2)\eta e]
               +\E\frac{\xi^2\eta^2e^2}{1+\eta e}\\
    &\le(\sigma+\sqrt y\,\tau/2)^2
      \le W_*:=\left(\sqrt{V_*}+\tfrac12\sqrt{y(1-R)/R}\right)^2<qy .
\end{align*}
Here $\E\eta e=0$, $(\xi+q)\sqrt\eta\le2/(3\sqrt3)+1/4<1$, $1+\eta e\ge\xi$ and $\xi\eta\le1/4$.

Given independent $t_i$, let $S_t,N_t$ be the probabilities of exactly one and at least one success in independent Bernoulli trials of parameters $t_i$. Factoring out the $Y_i+X_i$ gives
\[
  \E\frac{(S-zN)^2}{N}=\E_t\frac{S_t^2}{N_t}-z^2(1-y^D).
\]
The difference vanishes if all $t_i=q$. Introduce the random variables one at a time. At the current slot let $g,h$ be the probabilities of zero and one success among the other $k$ trials. As a function of the current $t$ the ratio is
$J(t)=(gt+h(1-t))^2/(1-g+gt)$. For $g=1$ it is linear. Otherwise
\[
 \frac{J(t)-J(q)-J'(q)(t-q)}{(t-q)^2}
   =\frac{(h-g(1-g))^2}{(1-yg)^2(1-g+gt)}
       \le \frac{h^2}{4qy}.
\]
Indeed $g(1-g)\le g\sum_{i\ne *}t_i\le h\le1-g$, whence $0\le h-g(1-g)\le h(1-g)$. Use $(1-g)/(1-yg)^2\le1/(4qy)$.

The probability $h$ is separately affine, so $\E h^2$ increases when each independent input variance is increased to $W_*$ at the same mean. This is feasible by mixing $\delta_q$ and $B_q$. With $w=y^2+W_*$, expansion gives
\[
 \E h^2\le J_*=k(q^2+W_*)w^{k-1}+k(k-1)(qy-W_*)^2w^{k-2}.
\]
Summing the $D$ replacements gives $(1-y^D)^{-1}\E[(S-zN)^2/N]\le a_*^2v_t$ with $a_*^2=DJ_*/(4qy(1-y^D))$. The triangle inequality in \eqref{eq:twoparts} now yields
\[
 R\tau\le\sqrt{\kappa zD}\,\tau+\beta a_*(\sigma+\tau/2),\qquad
 \tau\le T_0\sigma,\qquad T_0=\frac{\beta a_*}{R-\sqrt{\kappa zD}-\beta a_*/2}.
\]
The denominator is positive and $T_0<0.007168,0.000999$ in the two degrees, respectively (\code{moment.py}).

\subsection{Upper bound for the same moment}
Work under $Q$ and put $a_1=\E_Q\eta^p$, $a_2=\E_Q\eta^{1+p}$ and $u=\E_Q e\eta^{1+p}$. By independence,
\[
 \E_Q G_0^p(Z'-1)=(a_1+u)^D-a_1^D-\big((a_2+u)^D-a_2^D\big).
\]
Since $a_1\ge a_2$ and both shifted arguments are nonnegative, the expression increases with $u$, and for $u\le0$ its derivative is at most $Da_1^k$. Moreover
\[
 |u|\le\tau\,\frac{1-y^{1+p}}q\,\frac{\sigma}{\sqrt y},\qquad
 a_1\le A_*:=y^p(1+pV_*/y^2).
\]
Use $\E_Q e=0$, the largest secant slope of $t^{1+p}$ through $y$, and $\E_Q(\eta-y)^2\le\sigma^2/y$ for the first estimate, and $\widehat h\le p y^{p-1}$ for the second. Hence
\[
       -p\E_Q G_0^p(Z'-1)\le C_1\sigma^2,\qquad
       C_1=DpT_0 A_*^k\frac{1-y^{1+p}}{q\sqrt y}.
\]

To control the remainder uniformly even for small $Z'$, use $G_0\le\min(1,Z')$ to obtain
\[
 0\le G_0^p\big[(Z')^{-p}-1+p(Z'-1)\big]\le (Z'-1)^2 .
\]
For $Z'\ge1$ use concavity of $t^p$ at $t=1$ with $t=1/Z'$. For $Z'\le1$ use $(Z')^{p-1}(1+p(1-Z'))\ge(1+(1-p)(1-Z'))(1+p(1-Z'))\ge2-Z'$.

In $L^2(Q^{\otimes D})$ write $Z'-1=(P-1)-(G-G_0)$. Telescoping the second difference and using $\norm{\eta e}_2\le\tau$ gives
\[
 \norm{G-G_0}_2\le C_G\tau,\qquad
 C_G=D\left(\frac{\sqrt{y^2+(1+2y)V_*/y}}R\right)^k .
\]
Indeed $Y\le\eta/R$ and $\E_Q\eta^2=\E\eta^3/y$ is bounded by expanding the cube about $y$ with $(\eta-y)^3\le q(\eta-y)^2$.

For $P$ put $r=\eta e$, $P(t)=\prod_i(1+t r_i)$, $B_t=\E_Q(1+tr)^2$ for $0\le t\le1$. Then
\[
 \E_Q P'(t)^2
    =D(\E_Q r^2) B_t^k
     +Dk\left(\E_Q r(1+t r)\right)^2 B_t^{k-1}.
\]
Here $|\E_Q r(1+t r)|\le \sigma\tau/\sqrt y+\tau^2\le(\sigma\tau/\sqrt y)(1+T_0\sqrt y)$.
Since $k(1+T_0\sqrt y)^2<D$ and $B_t\le R^{-2}$, integration gives
$\norm{P-1}_2\le C_P\tau$ with $C_P=\sqrt{D(1+DV_*/y)}/R^k$. Altogether \eqref{eq:two} implies
\[
       \Err\le q\lambda^p\big[C_1+(C_P+C_G)^2 T_0^2\big]\sigma^2.
\]
The coefficient is below $0.01442$ for $d=18$ and $0.001865$ for $d=19$ by \code{moment.py}. This contradicts \eqref{eq:momentlo} if $\sigma>0$. Hence $\xi=q$ and $\tau=0$, giving $Y=RU=y$. The second moment of $j$ also vanishes, so $W=(1-\beta)q$. This proves Lemma~\ref{lem:near}.

\section{Reduction to a scalar law in degrees 18 and 19}\label{ap:far}
We now prove the comparison needed in Lemma~\ref{lem:far}. Retain $A,B,\bA,\bB,\eps,k,P_X,Q$ from Appendix~\ref{ap:near}. Replace a message by
\[
             v_0=(RU,X,U,(1-\beta)X).
\]
This keeps $X$ and $U$ unchanged and replaces the ratios $Y/U$ and $W/X$ by constants chosen to preserve the means. Thus the law $\omega_0$ of $v_0$ has the same mean as $\omega$ and is determined by the law $\pi$ of $X$. We do not require $\omega_0$ to satisfy the recursion. Write $F_0(\pi)=\F(\omega_0)$ and $H=H_\pi$. In this appendix $L=\Lambda$.

\begin{prop}\label{prop:projection}
For the two parameter choices of Table~\ref{tab:plant}, every solution satisfies
\begin{equation}\label{eq:loss}
 \F(\omega)\le F_0(\pi)+\frac{d\se}2\bA^2 \mathcal B(H),\qquad
 \mathcal B(H)=4.4+8.7H+2.01\min\{1,0.0152/H\},
\end{equation}
with the minimum set to one at zero.
\end{prop}
The key is the square of $\bA$. Lemma~\ref{lem:station} cancels the first variation, so every error involves deviations at two places. We first bound the size of one deviation. We then write the second variation as a sum over two distinguished slots. A common logarithmic term in the edge and star contributions cancels up to a sum of squares. The last subsection collects the remaining bounds. Numerical constants are checked in \code{roughcert.py}.

\subsection{Two second moments}
Define
\[
 v_A=\bA^{-1}\E(A^2/U),\qquad v_B=\bB^{-1}\E(B^2/X),\qquad
 v_*=\min\{1,\,0.011+0.0076/H\}.
\]
Set $v_*=1$ when $H=0$ and use $0/0=0$ in the two moments. We claim
\begin{equation}\label{eq:smallv}
            0\le v_A\le v_B\le v_*,\qquad v_*\sqrt H<0.088 .
\end{equation}
Use \eqref{eq:mid} with $j=B/X$. Since $A^\dagger=J_0$, $U^\dagger=N$ and $\bA=(\sv/\se)D\bB y^k$, this gives $v_A\le\kappa v_B$. Conversely $W^\dagger/X^\dagger=\prod_i(Y_i/U_i)$ with inputs of law $Q$ after biasing by $X$. Thus
\[
     \beta v_B=2\beta-1+(1-2\eps+\eps v_A)^D .
\]
The chord in $v_A$ from zero to one gives
\[
 v_B\le b_*+(1-b_*)v_A,\qquad
 b_*=1-\frac{R^D-(1-2\eps)^D}{\beta}.
\]
In \eqref{eq:mid}, $\kappa^{-1}\ge1+kl$ with
$kl\ge a_*H-c_*$, $a_*=kq(1-\gamma)/(1-\gamma q)>1.43$ and $c_*=k\bA/y$. Here $0<b_*<0.011$, $c_*-b_*<0.00006$ and $b_*(1-b_*)<1.422\cdot0.0076$. For $H\ge0.0076$ this implies
\[
        v_B\le b_*+\frac{b_*(1-b_*)}{b_*+a_*H-c_*}
             \le0.011+0.0076/H .
\]
For smaller $H$ use $v_B\le1$. Convexity of $0.011x+0.0076/x$ in $x=\sqrt H$ reduces the second assertion of \eqref{eq:smallv} to the crossing point and $H=1$.

\subsection{Signed measures for the two varying slots}
On the segment $\omega_\theta=(1-\theta)\omega_0+\theta\omega$, Lemma~\ref{lem:station} gives
\[
         \F(\omega)-\F(\omega_0)
            =-\int_0^1 \theta\,\frac{\dd^2}{\dd \theta^2}\F(\omega_\theta)\dd\theta .
\]
The second derivative inserts $\omega-\omega_0$ at two distinct slots. At each of these slots interpolate independently over $0\le\tau\le1$ by
\[
 Y_\tau=RU+\tau d_Y,\quad W_\tau=(1-\beta)X+\tau d_W,\qquad
 d_Y=\eps U-A,\quad d_W=\beta X-B.
\]
Below $Y,W$ denote the interpolated values, whereas $A,B$ refer to the original endpoint. Integrating the mixed partial derivatives in these two parameters introduces
\[
      \dd\mu_A=\frac{d_Y}{\bA}\dd\omega\,\dd\tau,\qquad
      \dd\mu_B=\frac{d_W}{\bB}\dd\omega\,\dd\tau .
\]
The letters $A$ and $B$ on a slot will indicate which of these measures is used there. Each signed measure has mass zero. Their positive parts are dominated by $Q,P_X$ times $\dd\tau$, respectively. Their negative parts have densities at most $A/\bA,B/\bB$ relative to $\dd\omega\,\dd\tau$. Each part has mass at most one. Terms depending on only one of the two slots therefore integrate to zero.

Write $r=\sqrt L$, $\nu=\bB/(r\bA)$ and use $Y$-derivatives at $A$ slots and $r$ times $W$-derivatives at $B$ slots. In units of $d\se\bA^2/2$, the three mixed derivatives $AA,AB,BB$ of $\psi(E)$ have coefficients $1,2\nu,\nu^2$. The corresponding derivatives of $\psi(V)$ have the additional multiplier $-D\sv/\se$. The averaging measure in $\theta$ is $2\theta\dd\theta$, and all bounds are uniform in $\theta$. Thus, for two positive parts or two negative parts we need an upper bound on the edge derivative and a lower bound on the star derivative. For opposite signs the inequalities are reversed.

To justify the interpolation at zero, observe that $E,V$ are separately affine in the two interpolation parameters and nonnegative at the corners. In the open square each is either positive or identically zero. Integrate first on $[\delta,1-\delta]^2$, taking the contribution of an identically zero polynomial to be zero. The masses of the signed measures are still zero on every such square, since $d_Y,d_W$ do not depend on $\tau$. The following observations justify passage to the endpoints. Put $b_i=1-\tau_i$. On the two varying slots $Y_i\ge Rb_iU_i$ and $W_i\ge(1-\beta)b_i X_i$. In particular $E$ is bounded below by a positive constant times $b_1b_2$, by expanding $(X_1+RU_1)(X_2+RU_2)=1$. For the star, the logarithm in a mixed derivative occurs only with coefficient $\partial_{12}V$. For $YY,YW,WW$ these coefficients are $H_\theta,G,0$, respectively, as computed below. We have
\[
 V\ge H_\theta(Y_1+X_1)(Y_2+X_2),\qquad
 V\ge G Y_1(LU_2+W_2).
\]
Here $G,K,H_\theta$ depend only on the other slots, as defined in the mixed star estimate below. For the $YW$ logarithm one also needs a lower bound when $Y_1$ is small. If $G>0$ the terms $G(W_1Y_2+Y_1W_2+X_1X_2)+K U_1U_2$, with $K\ge LG$, give $V\ge c_0G b_1b_2$ for a constant $c_0>0$. Hence all logarithmic terms are bounded in absolute value by a constant times $1+|\log b_1|+|\log b_2|$, using boundedness of $x\log x$ on bounded intervals. The fractions of first derivatives are bounded by the estimates below. Continuity of $\psi$ now permits passage to the endpoints. Ratios involving vanishing factors are read after restoring the original products.

At an $A$ slot set $t=X/(Y+X)$ and at a $B$ slot $u=LU/(LU+W)$. The positive parts satisfy
\begin{equation}\label{eq:posparts}
 \int t\dd\mu_A^+\le TH,\qquad
 \int\frac{u}{1-7u/8}\dd\mu_B^+\le8H,\qquad T=0.275 .
\end{equation}
Indeed on the first positive part $Y\ge RU$, so $t\le\xi$ and $\E_Q[\xi/(1-\gamma\xi)]=qH/(1-\gamma q)\le TH$. On the second $W\ge(1-\beta)X$. Put $k_0=(1-\beta)R/(L(1-\gamma))<1/8$. Then
\[
 \frac{u}{1-7u/8}\le\frac{u}{1-(1-k_0)u}
 \le\frac{1-\xi}{k_0(1-\gamma\xi)},\qquad
 \E_{P_X}\frac{1-\xi}{k_0(1-\gamma\xi)}
      =\frac{yH}{k_0(1-\gamma q)}\le8H.
\]

\subsection{A cancellation shared by the edge and the star}
Let $c_L=1-1/L$, $N_c(x)=-\log(1-cx)-cx$, $Z_*=1-c_Ltu$ and
\[
 P_{t,u}(Z)=\log Z+(1-t)(1-u)/Z-1+t+u.
\]
Then
\begin{equation}\label{eq:PQ}
 P_{t,u}(Z_*)=Q_L(t,u)-N_{c_L}(tu),\qquad
 Q_L(t,u)=\frac{tu(1-c_Lt)(1-c_Lu)}{1-c_Ltu}.
\end{equation}
The derivative of $P_{t,u}$ in $\log Z$ lies in $[0,1]$ if $Z\ge(1-t)(1-u)$. Write $A_j=\int t^j\dd\mu_A$, $B_j=\int u^j\dd\mu_B$ and $\delta_*=\sqrt{Ds}<1$, with $s$ as in \eqref{eq:branch}. Add to the upper bound in our units the nonnegative quantity
\[
 \sum_{j\ge2}\frac{c_L^j}{j}
 \big[(1-\delta_*)(A_j^2+\nu^2B_j^2)+\delta_*(A_j-\nu B_j)^2\big].
\]
The series converges absolutely. It adds $N_{c_L}$ to each pure edge kernel and also to the mixed star kernel inside its multiplier $-2\nu\delta_*$. Thus at the reference argument $Z_*$ only $Q_L$ remains in \eqref{eq:PQ}.

For $25<L<27$ we shall use
\begin{equation}\label{eq:QL}
 0\le Q_L(t,u)\le1/8,\qquad
 N_{c_L}(t)\le\min\left(\tfrac73t,\frac{2t}{5(1-7t/8)}\right).
\end{equation}
At fixed $tu$ the first function is largest at $t=u$ and decreases in $c_L$, so take $c_L=19/20$. The linear bound on $N_{c_L}$ is the endpoint chord since $N_{26/27}(1)<7/3$. For the last bound compare derivatives at $c_L=26/27$. Putting $t=z/(1+z)$ and clearing positive denominators, the two nontrivial checks reduce to nonnegativity of
\[
 3z^4+130z^3-295z^2+400z+100,\qquad
 19z^3+11536z^2-6560z+23328 .
\]
This follows from the quadratic discriminants of the middle three terms after removing $z$ in the first case, and the last three terms in the second.

\subsection{Decreases of the logarithm}
Let $\rho=Y/U$ and $\sigma=W/X$ at interpolated slots, taking a ratio to be one at a zero denominator. In the two pure edge kernels and the mixed star kernel, a term $tu/L$ may be reduced. Some of the decrease is offset by other terms. The deficits are
\[
 D_A=(1-\sigma-L(U-Y)/X)_+,\qquad
 D_B=(1-\rho-(X-W)/U)_+ ,
\]
set to zero if $X=0$ or $U=0$, respectively. The offsets can be used at both slots since
\[
 (1-b_1)(1-b_2)+(b_1-D_1)+(b_2-D_2)\ge(1-D_1)(1-D_2)
\]
for $0\le D_i\le b_i\le1$. If $tu/L$ is replaced by at least $(tu/L)(1-D_1)(1-D_2)$, concavity of the logarithm bounds the decrease from $\log Z_*$ by the sum of the two costs
\[
                 \frac{tu/L}{Z_*}[-\log(1-D_i)] .
\]
The fraction is at most one.

At an $A$ slot $D_A\le(1-\tau)\beta+\tau w$ where $w=(B-LA)_+/X$. Thus $1-D_A\ge(1-\beta)(1-\tau w)$ and $-\log(1-\tau w)\le-w\log(1-\tau)$. Integration over $\tau$ costs at most $l_b+w$, where $l_a=-\log R$, $l_b=-\log(1-\beta)$. On the negative part use $A(B-LA)_+\le B^2/(4L)$. On the positive part the fraction is at most $t/(L(1-t))\le X/(LRU)$. At a $B$ slot use $D_B\le(1-\tau)\eps+\tau(A-B)_+/U$ and $B(A-B)_+\le A^2/4$ and $u/(L(1-u))\le U/((1-\beta)X)$. Hence the integrated costs on the negative and positive parts are bounded by
\begin{align*}
 n_A&=l_b+\bB/(4L\bA),& n_B&=l_a+\bA/(4\bB),\\
 p_A&=l_b+\bB/(Ly),& p_B&=l_a+\bA/((1-\beta)q).
\end{align*}
Here we used $v_A,v_B\le1$. The sum $n_A+n_B+p_A+p_B$ is below $C_{\rm loss}=0.13$.

\subsection{The edge terms}
Up to one-slot terms the $AA$ derivative of $\psi(E)$ is $P_{t_1,t_2}(Z)$ with
\[
 Z=\frac{E}{(Y_1+X_1)(Y_2+X_2)}
   =1-t_1t_2+\frac{t_1t_2}{L}
    \left(\sigma_1\sigma_2+L\sum_i(U_i-Y_i)/X_i\right).
\]
A term in the bracket multiplied by $t_i=0$ is first combined with $t_i$ and then evaluated by continuity. For the scaled $BB$ derivative divide by $rU_i+W_i/r$ on each side, replace $t_i$ by $u_i$ and use the bracket $\rho_1\rho_2+\sum_i(X_i-W_i)/U_i$. These arguments lie in the monotonicity range of $P$. On opposite signs the nonnegative $Q_L$ can be dropped, and the total cost of decreases is at most $2\nu^2 C_{\rm loss}$ since $\nu>1$. On equal signs the $Q_L$ terms contribute at most $(1+\nu^2)/4$.

For increases in the $AA$ case put $x_1=U_1X_2$, $x_2=X_1U_2$. The numerator of $Z$ is at most $C'+x_1+x_2$ with $C'=Y_1Y_2+X_1X_2/L$. That of $Z_*$ is $C'+\rho_1x_1+\rho_2x_2$. When $x_1+x_2>0$, set $\lambda_i=x_i/(x_1+x_2)$. Then
\[
   \log(Z/Z_*)\le-\log(\lambda_1\rho_1+\lambda_2\rho_2)
            \le\sum_i\lambda_i(-\log\rho_i).
\]
There is no increase when $x_1+x_2=0$. On a positive pair this costs at most $l_a$. On a negative pair use $\rho_i\ge R(1-\tau_i w_i)$ with $w_i=A_i/U_i$. After integration over $\tau_i$ the extra cost is at most $\sum_i\lambda_i w_i\le\min(1,w_1+w_2)$, of integral at most $\min(1,2v_*)$. For $BB$ exchange $x_1,x_2$, use $\sigma_i$ and $C'=U_1U_2+W_1W_2/L$, and replace $l_a$ by $l_b$.

The scaled mixed edge derivative is $Y_2W_1/(rE)\le1/r$. On two positive parts $E\ge Y_2(Y_1+X_1)$ also gives $t_1/r$. The edge contribution is therefore at most
\begin{equation}\label{eq:edgecost}
 (1+\nu^2)\left(\tfrac14+\min(1,2v_*)\right)
       +2\nu^2(C_{\rm loss}+l_a+l_b)+2\nu(1+TH)/r .
\end{equation}

\subsection{The mixed star term}
Fix the law $\omega_\theta$ at the $k=d-2$ undistinguished slots. On these slots put
\begin{align*}
 P&=\prod_i(Y_i+X_i),&G&=\prod_iY_i,&K&=L\prod_i U_i,\\
 C_*&=\sum_i(X_i-W_i)\prod_{j\ne i}Y_j,&H_\theta&=P-G-C_*,&g&=y^k .
\end{align*}
Then $H_\theta\ge0$. The means of $P,G,K,C_*,H_\theta$ are respectively $1,g,Lg W_0,g F_*,1-g(1+F_*)$, where
\[
  F_*=k\bB/y,\qquad W_0=R^{-k},\qquad \eta_*=\frac{D\sv g}{\se}.
\]
Thus $\delta_*=\eta_*r=\sqrt{Ds}$ for the branch parameter $s$, since $\eta_*=DC/o$ with $C$ as in \eqref{eq:params}. Also $\nu\delta_*=\eta_*\bB/\bA=1$ by $\bA=yz\beta/R$, $\bB=q\beta$ and $aR=xo$. With $T_i=Y_i+X_i$ at the two distinguished slots,
\begin{align*}
 V={}&K U_1U_2+H_\theta T_1T_2+C_*(T_1T_2-Y_1Y_2)\\
     &+G(W_1Y_2+Y_1W_2+X_1X_2).
\end{align*}
The $WW$ derivative is $G^2Y_1Y_2/V\le Gu_1/L$ since $V\ge G(LU_1+W_1)Y_2$. With the negative sign of the star term we only need the two opposite-sign contributions. After scaling, their sum is at most $2\eta_*\nu^2$.

For the $YW$ derivative the contribution at $G=0$ vanishes, since $\partial_{W_2} V=GY_1$. This also explains the zero contribution of $WW$ when $G=0$. Else divide by $G$ and omit the constant one to get
\[
  \log V+\frac{Y_1}{V}(H_\theta T_2+C_* X_2+G W_2).
\]
Write $t=X_1/T_1$, $u=LU_2/T'_2$ and $T'_2=LU_2+W_2$. Define
\[
 k'=K/(LG)\ge1,\quad h_0=H_\theta/G,\quad b_0=C_*/G,\quad
 d_1=(U_1-Y_1)/T_1,\quad d_2=(X_2-W_2)/T'_2 .
\]
Under the probability law biased by $G/g$, the means of $k',b_0$ are at most $W_0,F_*$. Set
\[
 p_0=1-u+(h_0+b_0)(1-u+d_2)+h_0\rho_2u/L+k'u,\qquad
 \ell=k'u/p_0\le\frac{k'u}{1+(k'-1)u}.
\]
Subtracting the separable term $\log(GT_1T'_2p_0)+1-t-\ell$ leaves $P_{t,\ell}(Z)$ with
\[
 Z=\frac{V}{GT_1T'_2p_0}=1-t\ell+d_1\ell+
       \frac{t}{p_0}\left(d_2+\frac{(\sigma_1+b_0)\rho_2 u}{L}\right).
\]
Indeed the normalized coefficient multiplying $Y_1$ is $p_0-k'u$. The logarithms are integrable under the $G$ weight, since $GT'_2p_0$ is bounded above and at least $G(1-\beta)(1-\tau_2)$, and $T_1\ge R(1-\tau_1)$.

\lead{Equal signs}
We need a lower bound. Relative to $1-t\ell+t\ell/(k'L)$ the multiplier of the last term is at least
\[
   \sigma_1\rho_2+Lk'(U_1-Y_1)/X_1+(X_2-W_2)/U_2.
\]
Thus the preceding deficit estimates apply. The weights are bounded by $t/(L(1-t))$ and $\ell/(k'L(1-\ell))\le u/(L(1-u))$. With $c'=1-1/(k'L)$, the nonnegative part in \eqref{eq:PQ} can be dropped, and the added squares supply $N_{c_L}(tu)$. The remaining cost satisfies
\[
        N_{c'}(t\ell)-N_{c_L}(tu)\le\log k'.
\]
Indeed replace $\ell$ by its upper bound. The new argument $c't\ell$ is then at least $c_Ltu$, so the linear term helps, and
\[
 1-\frac{c't k'u}{1+(k'-1)u}
   =\frac{1-c_Ltu+(k'-1)u(1-t)}{1+(k'-1)u}
   \ge\frac{1-c_Ltu}{k'} .
\]
Since $\log k'\le k'-1$, both equal-sign costs from this change add to at most $2(W_0-1)$.

\lead{Opposite signs}
For $Z_*=1-t\ell+t\ell/L$, the increase of the logarithm is at most
\begin{equation}\label{eq:logstar}
 b_0+\log\!\left(1+\ell\frac{1-\rho_1}{\rho_1}\right)
       +\log\!\left(1+t\frac{1-\sigma_2}{\sigma_2}\right).
\end{equation}
Use $d_1=(1-t)(1-\rho_1)/\rho_1$, $d_2=(1-u)(1-\sigma_2)/\sigma_2$, $Z_*\ge1-t$, $p_0Z_*\ge1-u$ and $p_0Z_*\ge tu/L$, then $1+\sum z_i\le\prod(1+z_i)$ for nonnegative increments.

On a positive $A$ slot the middle logarithm is at most $l_a$. On a negative slot use $\rho_1\ge R(1-\tau w)$ with $w=A/U$. The excess over $l_a$ is bounded by $\log(1+\ell\tau w/(1-\tau w))$, convex in $w$ and zero at zero. Its average in $\tau$ is at most
\[
 w\int_0^1\log(1+\ell\tau/(1-\tau))\dd\tau
     =w\frac{-\ell\log\ell}{1-\ell}\le w\sqrt\ell .
\]
The last inequality is $x\le\sinh x$ for $\ell=e^{-2x}$. The variables $w,\ell$ depend on separate slots. Using $\int w\dd\mu_A^-\le v_A$, $\ell\le k'u$, Cauchy--Schwarz and \eqref{eq:posparts}, the extra cost is at most $v_*\sqrt{8W_0H}$. The last logarithm similarly costs $l_b$ with extra cost $v_*\sqrt{TH}$.

At the reference argument,
\[
 P_{t,\ell}(Z_*)+N_{c_L}(tu)=Q_L(t,\ell)-N_{c_L}(t\ell)+N_{c_L}(tu)
                  \le1/8+N_{c_L}(tu).
\]
Use the two bounds of \eqref{eq:QL} on the positive $A$ and $B$ slots respectively, and apply \eqref{eq:posparts}. The two orders cost at most $1/4+(7T/3+16/5)H$ here. Adding \eqref{eq:logstar} and the equal-sign costs gives, since $\nu\delta_*=1$, the mixed star bound
\begin{equation}\label{eq:mixed}
\begin{aligned}
 2\big[ &2(W_0-1)+2(F_*+l_a+l_b)+C_{\rm loss}+\tfrac14\\
        &+\left(\tfrac{7T}3+\tfrac{16}5\right)H
        +0.088\left(\sqrt{8W_0}+\sqrt{T}\right)\big].
\end{aligned}
\end{equation}

\subsection{The pure \texorpdfstring{$YY$}{YY} star term}
Set $t_i=X_i/T_i$, $s_i=U_i/T_i$, $a_i=C_*+G\sigma_i$, $F'=G+C_*$. Then
\[
 Z=\frac{V}{T_1T_2}=H_\theta+Ks_1s_2+a_1t_1(1-t_2)+a_2t_2(1-t_1)+F't_1t_2.
\]
In particular $H_\theta+Ks_1s_2\le Z\le H_\theta+Ks_1s_2+F'(t_1+t_2)$ and $Z\ge H_\theta+a_i t_i$. After dropping $H_\theta(2+\log(H_\theta T_1T_2))$ the mixed derivative is
\[
   D_{12}=H_\theta\left(\log(Z/H_\theta)-1\right)
              +(H_\theta+a_1t_1)(H_\theta+a_2t_2)/Z .
\]
Each factor in the numerator is at most $Z$, so the fraction extends by zero at $Z=0$. Define
\[
 f(z)=H_\theta\left(\log(1+Kz/H_\theta)-1+\frac{H_\theta}{H_\theta+Kz}\right),
\]
with $f=0$ for $H_\theta=0$. We have
\begin{equation}\label{eq:onevar}
      f(s_1s_2)\le D_{12}\le f(s_1s_2)+F'(t_1+t_2).
\end{equation}
For the lower bound reduce both factors to $H_\theta$. The result increases in $Z$. For the upper bound multiply $F',a_1,a_2$ by a common $b\in[0,1]$ and write $p_i=H_\theta+ba_i t_i$. Then $H_\theta\le p_i\le Z$, $0\le Z'\le F'(t_1+t_2)$ and differentiation in $b$ gives
\[
 D_{12}'=\frac{a_1t_1p_2+a_2t_2p_1}{Z}
       +Z'\left(\frac{H_\theta}Z-\frac{p_1p_2}{Z^2}\right)\le F'(t_1+t_2).
\]
When the bracket is positive use $p_2/Z+H_\theta/Z-p_1p_2/Z^2\le1$ and its symmetric version. Integrate over $b$.

The derivative $\dd f/\dd\log z=H_\theta(Kz/(H_\theta+Kz))^2$ is increasing. For $c_i=\min(s_i,1)$ this gives
\[
 0\le f(c_1c_2)-f(c_1)-f(c_2)+f(1)\le K\min(t_1,t_2)/4 ,
\]
where the lower bound follows from convexity of $x\mapsto f(e^x)$. For the upper bound drop $f(c_1c_2)-f(c_1)\le0$ and use $f'(z)\le K/4$ and $c_2\ge1-t_2$, then exchange the indices. The one-slot terms cancel. On equal signs we need only the lower bound $f(c_1c_2)$ in \eqref{eq:onevar}. On opposite signs the two orders cost at most $2F'(1+TH)$ plus $KTH/2$ from the last display, and the excess from $s_i>1$.

At the positive slot $s_i\le1/R$ and at the negative slot $s_i\le[R(1-\tau A/U)]^{-1}$. Removing both factors $1/R$ costs at most $2H_\theta l_a$ per order by the logarithmic derivative. The remaining excess at the negative slot is largest starting at product one by monotonicity of that derivative. Since $w\mapsto f(1/(1-\tau w))$ is convex, its integrated excess is bounded by
\[
 v_A\int_0^1\big[f(1/(1-\tau))-f(1)\big]\dd\tau
                       =v_A\,\frac{H_\theta K}{H_\theta+K}.
\]
Integration by parts gives the integrand $H_\theta K^2/(H_\theta(1-\tau)+K)^2$ after the boundary terms vanish.

As $K\ge LG$ and $H_\theta\le P-G$,
\[
 \frac{H_\theta K}{H_\theta+K}\le K-LG+LG(1-G/P).
\]
For each undistinguished slot $\int YX/(Y+X)\dd\omega_\theta\le yTH+\bA$, by replacing $Y$ with $RU$ and using $\E(Y-RU)_+\le\bA$ and \eqref{eq:theta}. Thus $\int G^2/P\ge g(1-TH-\bA/y)^k$. Integrating and using $\int H_\theta\le1$ gives the $YY$ bound
\begin{equation}\label{eq:purecost}
 \eta_*\left[2(1+TH)(1+F_*)+\frac{LW_0TH}{2}
  +2v_*L\left(W_0-(1-TH-\bA/y)^k\right)+\frac{4l_a}g\right].
\end{equation}

\subsection{Summing the estimates}
The bounds used simultaneously in both degrees are
\[
\begin{gathered}
  25<L<27,\quad 1<\nu<1.003,\quad\eta_*<0.197,\quad
 g>0.0136,\quad W_0<1.011,\\
 F_*<0.055,\quad l_a<0.0007,\quad l_b<0.0116,\quad\bA/y<0.00069 .
\end{gathered}
\]
Since $k\le17$, Bernoulli's inequality yields
\[
 v_*\left(W_0-(1-TH-\bA/y)^k\right)
   \le v_*\left(0.023+\min(1,4.675H)\right)<0.06 .
\]
The right product increases up to $0.0076/0.989$ and decreases from $1/4.675$. In between it is convex as the sum of an affine function and a positive multiple of $1/H$. Checking the two breakpoints suffices. Rounding each contribution upwards now gives
\begin{center}\small
\begin{tabular}{@{}llrr@{}}
\toprule
Term&Constant&$H$&$\min(1,2v_*)$\\\midrule
Edge, \eqref{eq:edgecost}&1.19&0.111&2.01\\
Star, $WW$&0.397&0&0\\
Star, $YW$, \eqref{eq:mixed}&1.667&7.684&0\\
Star, $YY$, \eqref{eq:purecost}&1.095&0.854&0\\
\bottomrule
\end{tabular}
\end{center}
Finally $\min(1,2v_*)\le0.022+\min(1,0.0152/H)$. The first term contributes less than $0.045$. Summing and restoring the factor $d\se\bA^2/2$ proves Proposition~\ref{prop:projection}.

\section{Bounding the projected functional}\label{ap:projection}
Let $\pi$ be any probability law on $[0,1]$ of mean $q$. We shall bound $F_0(\pi)$ on each slice $H_\pi=H$. This enlarges the class of possible laws, since we no longer impose the recursion.

\lead{Why finitely many trials suffice}
The two constraints on $\pi$ are linear, so mixing two trial laws interpolates their $H$ values exactly. For each $H$ we use such a mixture as a reference law. We bound the change from that law to \emph{any} law in the same slice by a first derivative and a uniform bound on the second derivative, as in \eqref{eq:scalarplane} below. The trials need only give good upper bounds. They need not be maximizers.

\subsection{The projected weights}
Write $\eta_i=1-\xi_i$ for independent $\xi_i\sim\pi$. Substitution of $v_0$ in \eqref{eq:V} and \eqref{eq:E} gives vertex and edge weights $V_\beta,R^{-1}E_\beta$, where
\begin{align*}
 V_\beta&=1+(\lambda-1)\prod_i\eta_i-\beta\sum_i\xi_i\prod_{j\ne i}\eta_j,\\
 E_\beta&=1-c\xi_1\xi_2-\beta(z\eta_1\eta_2+\xi_1\xi_2/\lambda).
\end{align*}
We used $R=1-z\beta$ and $\Lambda=R(1-\beta)\lambda$. Both weights are separately affine and strictly positive at every corner. At $B_q$ the vertex weights are $\lambda,1-\beta,1$ according to whether the number of ones is zero, one or greater. The edge weights are $1,1/R,(1-\beta)^2/\Lambda$ according to whether the number is zero, one or two. Substitution gives $F_0(B_q)=0$. Write $\Delta_\pi$ for expectation under independent inputs of law $\pi$ minus that with law $B_q$. Since $\E E_\beta$ depends only on the mean, the $\log R$ term cancels, giving
\begin{equation}\label{eq:projected}
 F_0(\pi)=\sv\left(\Delta_\pi\psi(V_\beta)
                   -\tfrac d2 Z_D\,\Delta_\pi\psi(E_\beta)\right),
 \qquad Z_D=1+(\lambda-1)y^D=\se/(R\sv).
\end{equation}

Let $h$ be a difference of two probability laws of mean $q$ in the same slice. Distinguish inputs $\xi,\xi'$ and put
\[
 G=\prod_i(1-\xi_i),\qquad F_1=\sum_i \xi_i\prod_{j\ne i}(1-\xi_j)
\]
on the other $D-1$ inputs. Then $G,F_1\ge0$, $G+F_1\le1$, and
\begin{equation}\label{eq:q2}
 \frac{F_0''(\pi)[h,h]}{d\sv Z_D}
   =\frac{D}{Z_D}\E\iint\psi(V_\beta)\dd h(\xi)\dd h(\xi')-\norm h^2 ,
 \qquad \norm h^2=\iint\psi(E_\beta)\dd h\dd h .
\end{equation}

\subsection{The edge quadratic form}
We choose coordinates in which the edge term is a sum of squares. There is a free parameter $b$ in this choice. We will use it to put the vertex term in the same coordinates, separately for each pair $(G,F_1)$.

Set $c_*=1-R(1-\beta)/\lambda$ and define
\begin{align*}
 l(\xi)&=\sqrt R(1-\xi)+\xi/\sqrt R,&
 u(\xi)&=\sqrt{c_*}\,\xi/(\sqrt R\,l(\xi)),\\
 L_b(u)&=(1-bu)/\sqrt{1-b^2},&
 A_b(u)&=(u-b)/(1-bu)\qquad(|b|<1).
\end{align*}
For fixed $b$ let $B_b=l L_b(u)$ and $w_b=A_b(u)$. Both $B_b$ and $B_bw_b$ are affine in $\xi$, and, with primes denoting the second argument,
\[
                 E_\beta=ll'(1-uu')=B_b B_b'(1-w_b w_b').
\]
Separate logarithms of $B_b,B_b'$ vanish upon integration because the other argument enters affinely. The absolutely convergent series for $\psi(1-z)$ gives
\begin{equation}\label{eq:coordinates}
      \norm h^2=\sum_{j\ge2}m_j^2,\qquad
      m_j=m_j(b,h)=\frac{\int B_b w_b^j\dd h}{\sqrt{j(j-1)}}.
\end{equation}
Put
\[
 b_*=\frac{1-R(1-\gamma)}{\sqrt{c_*}},\qquad
 a_*=A_b(b_*),\qquad T=a_*^2,\quad W=1-T .
\]
Then $B_{b_*}$ is proportional to $1-\gamma\xi$, and $B_{b_*}w_{b_*}^2$ is a nonzero multiple of $\xi(1-\xi)/(1-\gamma\xi)$ up to an affine term. Hence the slice condition is $m_2(b_*,h)=0$. In the coordinates at $b$ this reads
\[
 \sum_{j\ge2}e_jm_j=0,\qquad
 e_j=W^{3/2}\sqrt{\binom j2}\,a_*^{j-2} .
\]
Indeed expand $B_b(w_b-a_*)^2/(\sqrt W(1-a_*w_b))$ and omit the first two terms. Thus $e_2^2=W^3$, $e_3^2=3TW^3$, $\sum_{j\ge4}e_j^2=T^2(1+2W+3W^2)$. In particular, for $m,a_3,a_4>0$ the inequality $m m_2^2\le a_3m_3^2+a_4\sum_{j\ge4}m_j^2$ follows by weighted Cauchy--Schwarz whenever
\begin{equation}\label{eq:schur}
 m\left(\frac{3T}{a_3}+
        \frac{T^2(1+2W+3W^2)}{W^3a_4}\right)\le1 .
\end{equation}

\subsection{Diagonalizing the two-slot vertex weight}
Depending on $G,F_1$ put
\begin{align*}
 A&=(1+(\lambda-1)G-\beta F_1)/R,& B&=1-\beta G,\\
 M'&=(B-A)/\sqrt{c_*},& C'&=(A-2B+R)/c_*,\\
 b&=\frac{-2M'}{A+C'+\sqrt{(A+C')^2-4(M')^2}},&
 \ell&=A+bM',\\
 \tau&=\frac{(\lambda-1+2\beta-\beta^2G)G-\beta F_1}{c_*\ell^2},&
 v&=\frac{D y^{D-1}}{Z_D}\ell\tau^2 .
\end{align*}
Evaluation at four corners followed by substitution of $b$ gives
\[
 V_\beta=ll'\big[A+M'(u+u')+C'uu'\big]
        =B_b B_b'\ell\,(1+\tau w_bw_b').
\]
Here $M'(1+b^2)+b(A+C')=0$ and $\tau=(AC'-(M')^2)/\ell^2$. The checks described below ensure real roots, $\ell>0$, $|b|<1$ and $|\tau w_bw_b'|<1$. The series for $\psi(1+z)$ gives
\begin{equation}\label{eq:starseries}
 \frac{D y^{D-1}}{Z_D}\iint\psi(V_\beta)\dd h\dd h
   =v\sum_{j\ge2}(-\tau)^{j-2}m_j^2 .
\end{equation}

Set $p_0=3.8$, $U_*(G)=(1-G)/(1-G+p_0G)$, $f=0.39$, $\eps_0=0.00005$, $a_0=1.00665$, $a_1=1.00235$. On the whole triangle $G,F_1\ge0$, $G+F_1\le1$, the right side of \eqref{eq:starseries} is at most
\begin{equation}\label{eq:cap}
 \big[G(1-fU_*)+\eps_0 F_1\big]\norm h^2+
 \one_{\{G>0.84\}}G\sum_{\substack{j\ge2\\j\ {\rm even}}}
                  (a_0a_1^{j-2}-1)m_j^2 .
\end{equation}

\lead{Verification of the bound}
For $G\le0.84$ we have $|\tau|<1$. Write $L_0=G(1-fU_*)+\eps_0 F_1$. If $v\le L_0$ this suffices. For $G\le10^{-4}$ use
\[
 v\le\frac{D y^{D-1}}{Z_Dc_*^2\ell^3}
 \max\big((\lambda-1+2\beta)^2G^2,\ \beta^2 F_1^2\big)
\]
and bound the two expressions, including the prefactor, by $G(1-fU_*)$ and $\eps_0 F_1$, respectively. Else, when needed, check $\tau>0$ and \eqref{eq:schur} with
\[
           m=v-L_0,\qquad a_3=L_0+v\tau,\qquad a_4=L_0-v\tau^2>0 .
\]
For $G\ge0.84$ we have $0<\tau\le a_1$, $v/G>1$. Divide by $G$, omit the $\eps_0F_1$ term and use
\[
 m=v/G+fU_*-a_0,\quad a_3=1-fU_*+v\tau/G,\quad
 a_4=a_0a_1^2-v\tau^2/G-fU_* .
\]
The remaining coefficient for even $j\ge4$ is at least $a_4$ since $a_0a_1^2-v\tau^2/G>0$ and $a_1\ge\max(1,\tau)$. For odd $j\ge5$ use $a_4\le1-fU_*$. We check these inequalities, $a_4>0$ and \eqref{eq:schur} whenever $m>0$. At the common endpoint use the first bound.

For stable interval evaluation put $r=\sqrt{c_*}$,
\[
 P_\pm=(1\mp r)^2 A-2(1\mp r)B+R,\qquad
 p=\frac{2B-R-(1-c_*)A}{c_*},\qquad x=\sqrt{P_+/P_-}.
\]
As $P_\pm=c_*(A+C'\pm2M')$ and $p=A-C'$, we have
\[
 b=\frac{1-x}{1+x},\qquad
 \ell=\tfrac12\left(p+\sqrt{P_+P_-}/c_*\right),\qquad \tau=1-p/\ell .
\]
Also $A_b(t)=(x-x_t)/(x+x_t)$ with $x_t=(1-t)/(1+t)$, and
$B_b(0)=(1+x)\sqrt{R/x}/2$, $B_b(1)=(1-r+(1+r)x)/(2\sqrt{Rx})$.
For each $G\in[a,b']$ the script \code{curvature.py} tests the entire interval $0\le F_1\le1-a$, bisecting the $G$ interval if needed. It verifies all sign conditions including $P_\pm>0$. The numbers of accepted intervals below and above $0.84$ are $(195,80)$ for degree 18 and $(158,46)$ for degree 19.

\subsection{Averaging and controlling high indices}
Let $\dd Q=(1-\xi)\dd\pi/y$. Multiplication by $G$ gives $y^{D-1}$ times the product law of $Q$. The function $1-U_*(G)$ is submultiplicative on $[0,1]$ since $p_0\ge1$. Also $1-1/p_0>\gamma$, whence
\[
 \E_Q U_*(1-\xi)\ge\frac1{p_0y}\int\frac{\xi(1-\xi)}{1-\gamma\xi}\dd\pi
 =\frac{qH}{p_0(1-\gamma q)} .
\]
Thus the first term of \eqref{eq:cap} after averaging in \eqref{eq:q2} and subtracting the edge term contributes at most $-r_*\norm h^2$, where
\begin{equation}\label{eq:debit}
 r_*=f\left[1-\left(1-\frac{qH}{p_0(1-\gamma q)}\right)^{D-1}\right]
      -\eps_0(D-1)q/y .
\end{equation}

For $G\ge0.84$ the same interval tests give, with $u_*=0.836$,
\[
 -u_*\le w_0=w_b(0)<0<w_1=w_b(1)\le u_*,\quad
 B_b(0)\ge1,\quad B_b(1)\ge1-\gamma,\quad a_1u_*^2<1.
\]
At $w=w_b(\xi)$ the chord of $B_bw_b^j$ between its endpoints exceeds the function by the signed amount
\begin{equation}\label{eq:chdef}
 \frac{\sqrt{c_*}\,\xi(1-\xi)}{B_b}
 \left(\frac{w_1^j-w^j}{w_1-w}-\frac{w^j-w_0^j}{w-w_0}\right),
\end{equation}
using affinity of $B_b,B_bw_b$ and $B_b^2w_b'(\xi)=\sqrt{c_*}$. The bracket has absolute value at most $2j u_*^{j-1}$. For even $j$ it lies between zero and $j u_*^{j-1}$. To see this, divide by $w_1-w_0$. The result is a second divided difference of $z^j$, convex in $w$ because it integrates the convex second derivative over convex combinations of the three arguments on the unit simplex. It suffices to check $w=w_1,w_0$. At $w=w_1$ the bound is immediate if $w_1\ge|w_0|$. Otherwise divide by $|w_0|^{j-1}$ and put $x=w_1/|w_0|$ to get
\[
         jx^{j-1}+\frac{1-x^j}{1+x}\le jx^{j-1}+j(1-x)\le j.
\]
Reflection handles the other endpoint.

The chord integrates to zero against $h$, since $h$ has zero mass and first moment. For even $j$ the two integrals of the difference have the same sign, so it suffices to bound the larger. Since $B_b\ge1-\gamma\xi$, \eqref{eq:theta} yields
\[
   m_j^2\le c_* C_0^2 H^2\,\frac{j}{j-1}u_*^{2j-2}.
\]
For all $j$ the same bound holds with an additional factor of 16. Evaluating \eqref{eq:coordinates} at $G=1,F_1=0$ consequently gives
$\norm h^2\le c_*C_0^2H^2\,32u_*^2/(1-u_*^2)$.

When $r_*\ge0$ use the subtraction $-r_*\norm h^2$ on the even terms for large $G$ in the $G$-biased average, discarding the other negative terms. For $r_*<0$ use the entire norm bound and allow an additional increase on even indices. Both cases are covered by
\begin{align*}
 C(H)={}&\sum_{j=2,4,\ldots,64}
       (a_0a_1^{j-2}-1-r_*)_+\,\frac j{j-1}u_*^{2j-2}\\
    &+\frac{2u_*^{130} a_0a_1^{64}}{1-a_1^2u_*^4}
     +(-r_*)_+\frac{32u_*^2}{1-u_*^2},\\
 \cE(H)={}&\tfrac12 d\sv Z_D\,c_* C_0^2 H^2 C(H).
\end{align*}
The geometric tail uses $1+r_*>0$ and $j/(j-1)\le2$. Thus $F_0''(\pi)[h,h]\le2\cE(H)$ throughout the segment between any two laws $\pi_0,\pi$ of the same mean and slice. Taylor's formula with $h=\pi-\pi_0$ gives
\begin{equation}\label{eq:scalarplane}
      F_0(\pi)\le F_0(\pi_0)+F_0'(\pi_0)[h]+\cE(H).
\end{equation}

\subsection{Trial laws and the first variation}
Each of \code{trials18.json} and \code{trials19.json} describes 40 trial laws on the grid
$\xi_i=1-y^{i/2}$ for $0\le i\le48$, with $\xi_\infty=1$. The interior masses have denominator $10^{14}$. Determine the mass at $\infty$ by the mean, then that at zero by normalization. The verifier checks nonnegativity and strictly decreasing $H$ values from above $0.9619$ to zero. Mixtures of consecutive trials therefore meet all the required slices.

Fix a trial or mixture $\pi_0$. With one input $\xi$ distinguished, both weights in \eqref{eq:projected} have the form $A(1-\xi)+B\xi$. For the vertex, form $G,F_1$ on the $D$ other inputs. Then $A=1+(\lambda-1)G-\beta F_1$, $B=1-\beta G$. For the edge, $A=E_\beta(0,\xi')$, $B=E_\beta(1,\xi')$. Put
\[
 p=\sqrt\lambda,\quad w=1-\xi+\xi/p,\quad T=2\xi/(pw)-1,\quad
 s=(A+pB)/2,\quad k=(pB-A)/(2s).
\]
Thus $A(1-\xi)+B\xi=ws(1+kT)$, $|T|\le1$. Checking the extreme values of $A,B$ gives $s\le16$, $|k|\le0.7$. In the derivative the terms containing $\log w$ cancel, since the expected vertex weight at fixed $\xi$ equals $Z_D$ times the expected edge weight there. This follows by averaging the other inputs using their common mean. Affine terms integrate to zero against $h$. The remaining integrand per weight is
\[
                      w\sum_{j\ge2}\frac{s(-k)^jT^j}{j(j-1)} .
\]
Subtract the endpoint chord and divide by $h_0(\xi)=\xi(1-\xi)/(C_0(1-\gamma\xi))$. For $wT^j$ this yields
\[
 -\frac{4C_0}p\left(1+[p(1-\gamma)-1]\frac{1+T}{2}\right)
                 \sum_{i=0}^{\lfloor j/2\rfloor-1}T^{j-2-2i},
\]
since the chord is $w$ for even $j$ and $wT$ for odd $j$. The quotient extends continuously to both endpoints.

Let $P(T)$ be the expectation of the divided series at the vertex minus $Z_D$ times the edge expectation, all multiplied by $d\sv$. If $|P-P_*|\le e_g$ and $P_*\le B_*$ on $[-1,1]$, then
\begin{equation}\label{eq:maxpol}
 F_0'(\pi_0)[\pi-\pi_0]\le
 (B_*+2 e_g)H_{\pi_0}-\int h_0(\xi)P_*(T(\xi))\dd\pi_0 .
\end{equation}
Indeed the two nonnegative measures weighted by $h_0$ have the same total mass.

\lead{Two series truncations}
Take $K=68$, $M_0=0.7$ and $t_*=4d\sv C_0(1-\gamma)$. As $p(1-\gamma)>1$ and the inner sum has at most $j/2$ terms, the tail beyond $K$ costs at most
\[
        t_*\,16(1+Z_D)\,\frac{M_0^{K+1}}{2K(1-M_0)}.
\]
At the vertex let $s_0,k_0$ be the values at $F_1=0$ and put $\zeta=\beta F_1/(2s_0)$. Then
\[
                  s k^j=s_0\frac{(k_0+\zeta)^j}{(1-\zeta)^{j-1}} .
\]
Keep powers through degree six in $\zeta$. On $|\zeta|=\varrho=0.12$, the ratio $|(k_0+\zeta)/(1-\zeta)|$ is at most $m_*=(M_0+\varrho)/(1-\varrho)<1$. At real inputs $|\zeta|/\varrho\le z_*=\beta/((1+p(1-\beta))\varrho)<1$. Cauchy's estimate bounds the additional error by
\[
    t_*\,16(1+\varrho)\frac{z_*^7}{1-z_*}
             \sum_{j=2}^K\frac{m_*^j}{2(j-1)} .
\]
The sum of both errors is $e_g<10^{-10}$. For the value $\psi(1+(\lambda-1)G-\beta F_1)$ the remainder beyond degree six in $F_1$ is nonnegative and at most
$e_v=\beta^7/((1-\beta)7\cdot6)$, by the series for $\psi(1-u)$.

\subsection{Uniform bounds between consecutive trials}
For $\pi_s=(1-s)P_0+sP_1$ the mean of a symmetric function of $n$ inputs is
\[
             \sum_{j=0}^n\binom nj(1-s)^{n-j}s^j I_j,
\]
where $I_j$ uses $j$ inputs from $P_1$ and the rest from $P_0$. Express the edge contribution in the same Bernstein basis as the vertex contribution. At degree $d$ the coefficients for input pairs $00,01,11$ are
\[
 \frac{(d-j)(D-j)}{dD},\qquad \frac{2j(d-j)}{dD},\qquad
 \frac{j(j-1)}{dD}.
\]
In the degree-$D$ derivative the remaining edge input has law $\big((D-j)P_0+jP_1\big)/D$. Each input has mean $q$, so the affine and $\log w$ cancellations also hold coefficient by coefficient.

Each degree-$D$ coefficient has a polynomial $P_*$ in $T$ of degree at most $K-1$. On each half of $[-1,1]$ write $P_*(\pm t)=\sum_i b_i t^i$ for $0\le t\le1$. A common upper bound for
\[
        \sum_{i=0}^k b_i\binom ki\big/\binom{K-1}{i}
               \qquad(0\le k\le K-1)
\]
bounds $P_*$, since these are its Bernstein coefficients. For each $j$ use such a bound in \eqref{eq:maxpol}. The resulting expression is linear in the trial used for the last integral and its mass $H$. Denote its values for $P_0,P_1$ by $b_{0,j},b_{1,j}$. Combining the bounds with nonnegative Bernstein weights gives the degree-$d$ coefficient
$\big[(d-j)b_{0,j}+jb_{1,j-1}\big]/d$, omitting terms with zero multiplier. Add it to the corresponding upper coefficient of $F_0(\pi_s)$. Apply three successive midpoint subdivisions by the de Casteljau algorithm. On each eighth, increase the largest coefficient by an upper bound on $\cE(H)$ for its $H$ interval. Recall that $H$ decreases as $s$ increases. Equation~\eqref{eq:scalarplane} now bounds the whole slice through each $\pi_s$.

\subsection{Computing the moments}
Given the inputs, $G$ is the probability of zero successes and $F_1$ that of one success in independent Bernoulli trials. Thus two disjoint groups with probabilities $(G',F')$ and $(G'',F'')$ combine to give
\[
               G=G'G'',\qquad F_1=F'G''+G'F''.
\]
Write $G_i=y^{i/2}$ and $G_\infty=0$. The indices add, with $\infty$ absorbing. For $0\le r\le6$ store $M_r(i)=\E[F_1^r\one_{\{G=G_i\}}]$. In particular $M_0(i)$ is a probability. Independence and the binomial theorem give
\[
 M_r(i)=\sum_{a+b=i}\sum_{j=0}^r\binom rj
          (G_a^{r-j}M'_j(a))(G_b^j M''_{r-j}(b)).
\]
We take $0^0=1$ here. All terms are nonnegative, so \code{planes.py} convolves lower endpoints for a lower bound and upper endpoints for an upper bound. For speed, the program multiplies the finite parts of two nonnegative integer arrays as polynomials evaluated at a power of $256$ larger than the product of their coefficient sums. No carries are possible, so the digits are the exact convolution. The index $\infty$ is handled separately. Round outwards after summation and use interval multiplication for signed coefficients in the final sums.

\subsection{Conclusion of the comparison}
The following table gives strict upper bounds for the 39 mixing segments in each degree. The displayed intervals enclose the $H$ values in each group for evaluation of $\mathcal B$ only. The bounds on $F_0$ apply to the actual segments in that group. By \eqref{eq:loss} the coefficient of $\mathcal B$ in $10^6\F$ is below $2.555$ and $0.053$ respectively.
\begin{center}\small
\begin{tabular}{@{}rrlrrl@{}}
\toprule
$d$&Segments&Range of $H$&$10^6F_0<$&$\mathcal B<$&\multicolumn{1}{c}{$10^6\F<$}\\
\midrule
18&8 &$[0,0.04001]$&3.55\hphantom{1}&6.55&20.28525\\
18&6 &$[0.03999,0.10501]$&5.4\hphantom{11}&5.61&19.73355\\
18&4 &$[0.10499,0.17501]$&3.29\hphantom{1}&6.1\hphantom{1}&18.8755\\
18&21&$[0.17499,1]$&$-16.7$\hphantom{11}&13.14&16.8727\\
\midrule
19&39&$[0,1]$&1.202&13.14&\hphantom{1}1.89842\\
\bottomrule
\end{tabular}
\end{center}
The function $\mathcal B$ is convex on either side of $0.0152$, so endpoints and the breakpoint suffice. In degree 18 all four bounds are below $20.77$ and in degree 19 the bound is below $3.03$. Comparing with Table~\ref{tab:plant} proves Lemma~\ref{lem:far}.

\section{Conditional laws under the switch}\label{ap:switch}

This appendix supplies the two finite-size arguments used in Section~\ref{sec:entropy}. Throughout, $\kappa>0$ is fixed. We use the notation of that section.

\subsection{The boundary of the type window}
A change of boundedly many words and pairs stays in the window with probability $1-o(1)$. Indeed, all but one of the word counts and the six off-diagonal counts above the diagonal are free coordinates, numbering $l=2^d-1+6$. The last word count and the diagonal cells follow by summation. The required parities can be obtained by adjusting the three off-diagonal counts incident to one fixed letter, since $dn$ is even. All target frequencies are positive, and these parity conditions suffice by the pairing construction in \eqref{eq:noisycount}. Restricting the free counts to intervals of radius $c_d\sqrt n$ about their targets for sufficiently small $c_d>0$ therefore gives $\Omega(n^{l/2})$ feasible types. A boundary layer of fixed width contains only $O(n^{(l-1)/2})$ types, since it restricts a nonconstant affine coordinate.

For the ratio \eqref{eq:tiltratio}, apply the elementary estimate $(m+a)!/m!=m^a(1+O(1/m))$ for each bounded integer change $a$ in \eqref{eq:noisycount}. Each added word count contributes $np(S)$ asymptotically. Increasing an off-diagonal count by one contributes a factor asymptotic to $dnP^\kappa(e,f)$ from its factorial in $1/Z_n$. Increasing a diagonal count by two gives the same factor with $e=f$, including the power of two. The row factorials supply one inverse factor $dn r_e$ per added slot. The powers of $n$ and $dn$ cancel because the vertex and edge totals are unchanged. The error is uniform at fixed $\kappa$.

\subsection{Invariance of the conditional tables}
Invariance of the sampled states identifies the average table. We need the distribution of their conditional probabilities. We first compare the data before and after the switch, then use an additional untouched location to retain the conditioning on the empirical laws.

\begin{lem}\label{lem:permute}
At fixed $\kappa$, condition on the limiting pair $\cM=(\cM_{\rm v},\cM_{\rm e})$. From the reweighted laws of Section~\ref{sec:switch} sample independently one vertex table $\widehat U_{\rm v}$ and $d$ edge tables $\widehat U_{{\rm e},i}$. Let $U_\circ$ denote the uniform law on subsets of $[d]$. Then
\[
  \Pi=\widehat U_{\rm v}\otimes\bigotimes_{i=1}^d\widehat U_{{\rm e},i}
                    \otimes U_\circ
      \qquad\text{satisfies}\qquad
  \tau_\#\Pi\ \overset{\cL}{=}\ \Pi ,
\]
where $\tau_\#$ permutes entries by \eqref{eq:permute}.
\end{lem}
\begin{proof}
Use the experiment and the switch in the proof of Lemma~\ref{lem:switch}.
\lead{Invariance after reweighting}
Multiply the joint law of the whole experiment by
\[
                 \frac{2^{-d}}{W_{\rm v}(S,\mathbf f)\prod_i W_{\rm e}(e_i,g_i)}
\]
and normalize. By \eqref{eq:tiltratio} the ratio of the two new masses related by the switch is $1+o(1)$ uniformly whenever both types are in the window. Indeed all affected factors cancel and the auxiliary choices have equal probability in either direction. A change of boundedly many counts leaves the window only in a boundary layer of probability $o(1)$, also under this bounded bias. Thus the reweighted experiment and its image under the switch differ by $o(1)$ in total variation.

Let $A$ consist of $\mathcal A$ and the root and oriented edge locations, excluding $S^\circ$. The switch induces an involution $A\mapsto A'$ on these data. Under the original law, conditionally on $A$, the table of the states on the left of \eqref{eq:permute} is within $o(1)$ in mean total variation of the product of the selected tables and the uniform word law. This follows from the estimate for fresh locations, since sampling finitely many edges without replacement costs $O_d(1/n)$ in total variation. The bounded positive change of weights preserves the approximation. After reweighting the conditional table is therefore within $o(1)$ of
\[
           \Pi_A=\widehat U_{\rm v}\otimes
              \bigotimes_{i=1}^d\widehat U_{{\rm e},i}
              \otimes U_\circ.
\]
The bias on the data is, up to $o(1)$ in $L^1$, the product of the $j$ factors. In fact, before reweighting, uniform sampling with replacement draws the selected tables independently from the empirical laws given $\mathcal A$. Sampling without replacement changes this by $O_d(1/n)$. The product bias then has limiting mean one conditionally on $\cM$, so the limiting reweighted tables are independent draws from their respective reweighted laws given $\cM$.

\lead{Comparing the conditional tables}
Let $m$ denote the reweighted mass function of $A$. Total variation invariance gives
\[
   \sum_A\big\|m(A)\tau_\#\Pi_A-m(A')\Pi_{A'}\big\|_1=o(1),
\]
where excluded choices may be dropped at a cost of $o(1)$. Summing over the states first gives $\sum_A|m(A)-m(A')|=o(1)$. The triangle inequality now yields
\[
                 \sum_A m(A)\|\tau_\#\Pi_A-\Pi_{A'}\|_1=o(1).
\]
Tables on data of zero mass may be chosen arbitrarily.

The same comparison holds with one additional uniform vertex or directed edge, independent of the choices and coupled by the same slot number on both graphs. Its local state is unchanged except with probability $o(1)$. Its original conditional table factors off on both sides by the fresh-location estimate, since the bias does not involve it. Taking this marginal shows that the two tables at the extra location differ by $o(1)$ in mean total variation. Averaging over that location couples the two empirical laws at expected distance $o(1)$ in the Wasserstein metric with total variation as the distance between tables. Consequently the limiting random product table and its permutation have the same law \emph{conditionally on} $\cM$. Indeed one may test their joint convergence with any continuous function of the empirical laws.
\end{proof}

\section{What happens between the two explicit solutions?}\label{ap:further}

The condition on $\F$ in Theorem~\ref{th:plant} has real content.
In degrees $3$ through $19$, the other hypotheses hold even at densities
slightly \emph{above} $A_d$. A solution with $\F>\Sigma$ must then exist.
In degrees at least $20$ there is also a third solution at the parameters
of the prediction, but its value is strictly negative. We prove both
assertions here. They are consequences of the preceding results and are
not used in proving the main theorems.

\subsection{The solutions of finite support}\label{ap:finite}
Throughout this subsection assume the parametrization in
Section~\ref{sec:lower}, with $0<R\le1$, $D\ge2$ and $0<q<1$.
Write $\omega_{\rm fr}$ for the law given by the following table.
\[
\begin{array}{c|cccc}
 v=(Y,X,U,W)&(1/R,0,1/R,0)&(0,0,1/R,0)&(0,1,0,1)&(0,1,0,0)\\ \hline
 \omega_{\rm fr}(v)&Ry&(1-R)y&qR^D&q(1-R^D)
\end{array}
\]

\begin{lem}\label{lem:finite}
The only finitely supported solutions of \eqref{eq:mean} and
\eqref{eq:fp} are $\delta_{\bV}$ and $\omega_{\rm fr}$.
Their values of $\F$ are $\Sigma$ and $0$, respectively.
Every other solution has infinitely many support points with $0<X<1$.
\end{lem}
\begin{proof}
The constant solution was evaluated in Section~\ref{sec:entropy}.
Consider first a law with $X\in\{0,1\}$. Conditional on $X=0$ write
$H=Y/U$, and conditional on $X=1$ write $K=W/X$. Both lie in $[0,1]$.
The mean constraints give $\E H=R$ and $\E K=R^D$.
Under the biased update~\eqref{eq:fp}, the conditional laws transform as
\begin{equation}\label{eq:frozen}
 K_{\rm new}\ \stackrel{\rm law}=\ \prod_{i=1}^D H_i,\qquad
 \cL(H_{\rm new})=(1-z)\delta_1+z\cL(K),
\end{equation}
where the $H_i$ are independent copies. Indeed the new $X$ is one
precisely when all input $X_i$ vanish, among outputs of positive weight.
Otherwise at least one $X_i$ is one, and the bias is proportional to the
product of the $Y_j$ on the zero inputs. The conditional probability
of exactly one nonzero input bit is $Dqy^{D-1}/(1-y^D)=z$.
Only then does its ratio $K$ enter the new $H$.
In all these updates the output mean is $\bV$ by multilinearity.

At a fixed point $b=\E H^2$ satisfies $b=1-z+zb^D$.
If $R<1$, strict convexity gives just two roots in $[0,1]$, namely
$R$ and $1$, since $1-R=z(1-R^D)$. As $b\le R$, we have $b=R$.
For $R=1$ this follows from $\E H=1$. Thus $H$ and $K$ are binary.
Conversely their binary laws with the prescribed means satisfy
\eqref{eq:frozen}, proving existence and uniqueness in this class.
Whenever all input bits are binary, at most one monomial of each of
$V$ and $E$ is positive. Both entropy differences in the cancellation
argument of Section~\ref{sec:entropy} vanish, so $\F(\omega_{\rm fr})=0$.

Now suppose the set $I$ of support points with $0<X<1$ is finite and
nonempty. A tuple of support points with positive output weight gives a
support point after normalization, by continuity. For $v\in I$ use ratios
\[
             r=X/U,\qquad h_0=Y/U,\qquad k=W/X .
\]
They determine $v$. With all inputs in $I$, the output is again in $I$,
and its ratios are
\begin{equation}\label{eq:interior}
 \begin{aligned}
 P_0&=\prod_i(h_{0,i}+r_i)-\prod_i h_{0,i},\\
 r'&=\Lambda/P_0,\qquad k'=\prod_i h_{0,i},\qquad
 h'_0=1-\frac{\sum_i r_i(1-k_i)\prod_{j\ne i}h_{0,j}}{P_0}.
 \end{aligned}
\end{equation}
In particular $h'_0>0$ because the term $\prod_i r_i$ survives in the
numerator of $h'_0$.

Choose $w\in I$ with $h_0(w)>0$. Fix all but one input at $w$.
The map on $I$ is injective. The output $k'$ determines $h_0$ of the
remaining input, then $r'$ determines $r$ and $h'_0$ determines $k$.
It is therefore a permutation. In particular every $h_0$ in $I$ is
positive, and for every choice of $w$,
\[
           \sum_{v\in I}k(v)=h_0(w)^{D-1}\sum_{v\in I}h_0(v).
\]
Thus $h_0$ is constant on $I$, and so is $k$ by \eqref{eq:interior}.
The sum of $1/r'$ over the variable input is independent of $w$, yet
strictly increasing in $r(w)$ with the other ratios fixed.
Consequently $I$ consists of just one point $v$.

There can be no support point with $X=0$ and $Y>0$. Indeed, mix one
such input with $D-1$ copies of $v$. The output is interior, so comparing
$k'$ with the all-$v$ update forces $Y/U=h_0(v)$. Replacing one $r(v)$
by zero now changes $r'$. An input with $X=1$ mixed with $D-1$ copies of
$v$ produces $X'=0$ and $Y'>0$, also impossible. Finally an input with
$X=Y=0$ mixed with $D-1$ copies of $v$ produces $X'=1$.
This leaves the constant law alone.
\end{proof}

\subsection{A positive excess in degrees 3 through 19}

\begin{prop}\label{prop:excess}
For every $3\le d\le19$ there is a number $\widehat\alpha_d>A_d$
such that at every $\alpha\in[A_d,\widehat\alpha_d]$ the branch
$s<1/D<z$ satisfies \eqref{eq:branch} with a strictly positive star law.
Here $\Sigma>0$ except at the right endpoint, where $\Sigma=0$.
There exists an infinitely supported solution of \eqref{eq:mean}
and \eqref{eq:fp} with
\begin{equation}\label{eq:excess}
             \F(\omega)\ \ge\ \Sigma+\frac{(\alpha-\rho_d)^2}{4d}
                       \ >\ \Sigma .
\end{equation}
\end{prop}

\begin{proof}
To locate the branch without subtracting nearly equal values of $J$,
put $S_R=\sum_{i=0}^{D-1}R^i$ for $0<R\le1$ and set
\begin{equation}\label{eq:other}
 z=\frac1{S_R},\qquad s=\frac{R^{D-1}}{S_R},\qquad
 \frac{B(x)}{Dx}=S_R,\qquad
 \frac{\alpha}{1-2\alpha}=\frac{x}{1-z}+\frac{ds}{2D(1-s)} .
\end{equation}
The first two expressions follow from $1-R=z(1-R^D)$
and $s=zR^{D-1}$, with the values at $R=1$ taken by continuity.
Conversely these formulas give $J(s)=J(z)$ and, for $R<1$,
$Ds<1<Dz$. There is a unique $x>0$, increasing in $R$.
Both $s$ and $x/(1-z)$ increase strictly, the latter by
Section~\ref{sec:rate}. Thus $\alpha$ increases strictly.
The masses in \eqref{eq:family} are positive.

Write $\Sigma_{\rm b}(\alpha)$ for the rate on this branch.
The derivative in $M$ at fixed $\alpha$ vanishes by stationarity.
Differentiating \eqref{eq:Sigma} at fixed $M$ therefore gives
\[
 \Sigma_{\rm b}'(\alpha)=D\log a+\log C-d\log x-d\log o
                         =-\log\Lambda ,
 \qquad \Lambda=x B(x)R^d .
\]
For the differentiation use $C=(h+a)/((1+x)^d-1-dx)$, so the terms containing the derivative of $x$ cancel. Here $R=ox/a$ and $xB(x)=a/C$. In particular $\Lambda$ is increasing.
At $R=1$ we have $\Sigma=f(\qc)<0$. For $3\le d\le19$ the interval
checks in Appendix~\ref{ap:check} place the unique $R_A$ giving
$\alpha=A_d$ in $(9/10,1)$, with $\Lambda(R_A)>1$ and
$\Sigma_{\rm b}(A_d)>0$. Hence the rate decreases strictly from there
to its unique subsequent zero, defining $\widehat\alpha_d$.
Table~\ref{tab:excess} records four of the enclosures.

\begin{table}[htbp]
\caption{Excess rate and length of the interval in Proposition~\ref{prop:excess}.
Each entry $n$ denotes the open interval $(n,n+1)\cdot10^{-18}$.}
\label{tab:excess}
\centering
\begin{tabular}{rrr}
\toprule
$d$ & $\Sigma_{\rm b}(A_d)$ & $\widehat\alpha_d-A_d$\\
\midrule
3  & $24\,398\,147\,053\,389$ & $10\,002\,985\,085\,405$\\
17 & $56\,964\,960\,307$ & $17\,741\,060\,887$\\
18 & $8\,366\,529\,865$ & $2\,576\,495\,398$\\
19 & $24\,918\,757$ & $7\,592\,066$\\
\bottomrule
\end{tabular}
\end{table}

By Appendix~\ref{ap:strict}, $\rho_d<A_d\le\alpha$.
The strict excess now follows by contraposition of Theorem~\ref{th:plant}.
For the quantitative bound, fix $0<\eta<\alpha-\rho_d$. Under uniform
pairing, the probability of $I/n\ge\alpha-\eta$ is at most
\[
       \exp\{-n(\alpha-\eta-\rho_d+o(1))^2/(4d)\}.
\]
Indeed the exposure martingale has at most $nd/2$ steps and differences
bounded by two, as in the proof of that theorem.
Under planting the event has probability tending to one in the
iterated limit. Data processing and then $\eta\downarrow0$ give
$h_*\ge(\alpha-\rho_d)^2/(4d)$ in Lemma~\ref{lem:cost}.
Some realization of the law in that lemma must satisfy \eqref{eq:excess}.
Lemma~\ref{lem:finite} excludes finite support.
\end{proof}

The rates in Table~\ref{tab:excess} refer to the branch \eqref{eq:other}.
On the branch $s=z$ the rate at $q_*$ is zero by definition.
In degrees 18 and 19, Lemmas~\ref{lem:near} and~\ref{lem:far} apply at
the smaller densities in Table~\ref{tab:plant}. The excess just proved
prevents extending their conclusion to $A_d$.

\subsection{An intermediate solution in every degree at least 20}

\begin{prop}\label{prop:third}
For every $d\ge20$ at $q=q_*$ there is an infinitely supported
mean-$q$ solution of \eqref{eq:scalar}. Every such solution has $F<0$.
\end{prop}
\begin{proof}
Let $\mathcal K$ be the compact convex set of probability measures on
$[0,1]$ with mean $q$, with the weak topology. Write $T$ for the biased
update on the right of \eqref{eq:scalar}. This is a continuous self-map
of $\mathcal K$, since $\E G=t$ and $\lambda t/Z_D=q$.
The two explicit fixed points attract nearby laws, in two different
measures of distance. We first prove the estimates and then use them
to locate another fixed point between the two.

\lead{Near the Bernoulli law}
Write $S(\nu)=\int\sqrt{x(1-x)}\dd\nu(x)$. This vanishes only at $B_q$.
Using $\sqrt{1-G}\le\sum_i\sqrt{X_i}$ gives
\[
 S(T\nu)=\frac{\sqrt\lambda}{Z_D}\E\sqrt{G(1-G)}
 \ \le\ \frac{D\sqrt\lambda}{Z_D}
        \left(\int\sqrt{1-x}\dd\nu(x)\right)^{D-1} S(\nu).
\]
As $\nu\to B_q$, the multiplier tends to
$D\sqrt\lambda\, y^{D-1}/Z_D=\sqrt{Dz}<1$
by \eqref{eq:stable}. Thus $S(T\nu)<S(\nu)$ in a punctured neighbourhood.

\lead{Near the constant law}
With just one varying input $x$ and all other inputs equal to $q$,
the bias and output are
\[
 w(x)=\frac{1+A y^{D-1}(1-x)}{Z_D}=1-b(x-q),\qquad
 M(x)=\frac{\lambda y^{D-1}(1-x)}{Z_D w(x)},
 \qquad b=\frac{A y^{D-1}}{Z_D}.
\]
Then $w(x)(M(x)-q)=-j(x-q)$ where $j=q/(1-t)$.
The affine function $l(x)=1-b(x-q)/(1+j)$ is strictly positive,
since $by<1$. It satisfies $w(x)l(M(x))=l(x)$.
Consequently, for $u(x)=(x-q)^2/l(x)$,
\[
                 w(x)u(M(x))=j^2u(x).
\]
This choice makes the contraction uniform even for a small mass of
inputs far from $q$. Put $L(\nu)=\int u\dd\nu$. We claim that
\[
             L(T\nu)=Dj^2 L(\nu)+O_d\big(\var_\nu(X)^2\big).
\]
In the integral defining $L(T\nu)$, expand each input law as
$\delta_q+\eta$ with $\eta=\nu-\delta_q$. The constant term is zero
and the terms with one $\eta$ give the displayed linear term.
The integrand is smooth on the closed cube. In each remaining term
choose two occurrences of $\eta$. For a smooth function $g$,
$|\int g\dd\eta|\le \|g''\|_\infty\var_\nu(X)/2$ by Taylor's formula.
Use this twice in the chosen coordinates, bounding the other signed
measures by two in total variation norm. The resulting mixed fourth
derivatives are bounded. This proves the claim. Since $L$ is comparable
to the variance and $Dj^2<1$ by \eqref{eq:stable}, we have
$L(T\nu)<L(\nu)$ in a punctured neighbourhood of $\delta_q$.

\lead{Keeping the variance away from the endpoints}
Write $v(\nu)=\var_\nu(X)/(qy)$. This continuous affine functional on
$\mathcal K$ ranges from zero to one, with unique extremizers $\delta_q$
and $B_q$. By compactness, choose $0<\eps<1/2$ so that the two strict
contractions just proved hold on $v=\eps$ and $v=1-\eps$, respectively
for $L$ and $S$.

For $\nu\in\mathcal K$ and $r\in[\eps,1-\eps]$ put $a_0=v(T\nu)$.
Adjust $T\nu$ to have normalized variance $r$ by setting
\[
 U_r(\nu)=
 \begin{cases}
 (r/a_0)T\nu+(1-r/a_0)\delta_q,& a_0>r,\\
 T\nu,& a_0=r,\\
 \dfrac{1-r}{1-a_0}T\nu+\dfrac{r-a_0}{1-a_0}B_q,& a_0<r .
 \end{cases}
\]
This map is continuous. Apply the Schauder--Tychonoff fixed point
theorem on $\mathcal K\times[\eps,1-\eps]$ to
\[
     (\nu,r)\ \longmapsto\
     \big(U_r(\nu),\,\max\{\eps,\min\{1-\eps,\,2r-a_0\}\}\big).
\]
The ambient space of signed measures with the weak topology induced
by continuous functions is locally convex. At a fixed point $v(\nu)=r$.
If $a_0>r$, the second coordinate forces $r=\eps$ and the first gives
$L(\nu)\le L(T\nu)$, a contradiction. If $a_0<r$ then $r=1-\eps$ and
$S(\nu)\le S(T\nu)$, again impossible. Thus $a_0=r$ and $\nu=T\nu$.
It differs from both explicit laws. Lemmas~\ref{lem:finite}
and~\ref{lem:scalar} give infinite support and strict negativity.
\end{proof}

This argument gives existence without asserting uniqueness or convergence
of a particular iteration. In fact, starting sufficiently close to the
Bernoulli law keeps the iteration near that law and makes $S$ tend to
zero. This follows by compactness, since the multiplier in the bound for
$S(T\nu)$ is uniformly less than one for sufficiently small $S(\nu)$.

\subsection{The scalar optimum and a second proof of strictness}\label{ap:variational}
For every $d\ge3$ use $q=q_*$ and take the scalar equation
\eqref{eq:scalar} and functional \eqref{eq:scalarF}. Denote its update
by $T$. We consider the whole space $\mathcal K$ of laws with mean
$q$, without initially imposing the equation. For $d\le19$ this is
the branch $s=z$, distinct from the branch of
Proposition~\ref{prop:excess}.

\begin{prop}\label{prop:scalaropt}
Every local maximum of $F$ on $\mathcal K$ for the weak topology
satisfies $T\nu=\nu$. In particular,
\[
 \begin{array}{ll}
 d\ge20: & \max_{\mathcal K} F=0,\quad
      \text{with maximizers exactly }\delta_q,\ B_q,\\
 3\le d\le19: & \max_{\mathcal K} F>0,\quad
      \text{with every maximizer of infinite support}.
 \end{array}
\]
\end{prop}
\begin{proof}
Set $K(x,t)=\psi(1-cxt)$.
For a signed measure $\eta$ of mass and first moment zero,
\[
  \langle\eta,\eta\rangle_K
  :=\iint K(x,t)\dd\eta(x)\dd\eta(t)
   =\sum_{j\ge2}\frac{c^j}{j(j-1)}
                  \left(\int x^j\dd\eta(x)\right)^2 .
\]
This follows by the absolutely convergent series for $\psi(1-u)$.
The form is strictly positive unless $\eta=0$, since polynomials
are dense in the continuous functions. In the first variation of $F$,
write $G=\prod_{i=1}^D(1-X_i)$ and use
\[
 1+(\lambda-1)G(1-x)=(1+(\lambda-1)G)
                   \left(1-cx\,\frac{\lambda G}{1+(\lambda-1)G}\right).
\]
The term from the logarithm of the first factor is affine in $x$ and
integrates to zero against $\eta$. The remaining term gives
\begin{equation}\label{eq:ascent}
             DF(\nu)[\eta]=\frac d{\Ze}\langle\eta,T\nu-\nu\rangle_K.
\end{equation}
Since $T\nu\in\mathcal K$, the direction $\eta=T\nu-\nu$ is feasible.
It gives strictly positive derivative unless $\nu=T\nu$. The maximum
exists by continuity and compactness. For $d\ge20$, the assertion now
follows from Lemma~\ref{lem:scalar}.

For the other degrees put $r=\sqrt\lambda$, $x_0=r/(1+r)$ and
$\eta=\delta_{x_0}-(1-x_0)\delta_0-x_0\delta_1$. This direction is
feasible at $B_q$ for small positive steps. In the derivative of
$T$ at $B_q$, all the other $D-1$ bits must be zero, since an input
one makes the weighted output independent of the varying input.
When they are all zero the update $x\mapsto
\lambda(1-x)/(1+(\lambda-1)(1-x))$ interchanges zero and one and
fixes $x_0$, where its unnormalized bias is $r$. Thus
\[
       DT(B_q)[\eta]=\frac{D y^{D-1}r}{Z_D}\eta=\sqrt{Dz}\,\eta.
\]
Indeed the derivative has mass and first moment zero, so its
coefficient at $x_0$ determines both endpoint coefficients. By
\eqref{eq:ascent}, $F(B_q)=0$ has zero first derivative and
\[
        D^2F(B_q)[\eta,\eta]
           =\frac d{\Ze}(\sqrt{Dz}-1)\langle\eta,\eta\rangle_K>0 .
\]
Consequently the maximum is positive. Both explicit laws have value
zero, and Lemma~\ref{lem:finite} at $R=1$ excludes all other finite
supports.
\end{proof}

There is an interpretation in terms of the two-step interpolation
bound \cite[eq.~(3)]{H}. For iid $X_i\sim\nu$ set
$V_0=1+(\lambda-1)\prod_{i=1}^d(1-X_i)$ and $E_0=1-cX_1X_2$.
For $0<m<1$ that bound reads
\[
 \rho_d\le U_\nu(m):=
 \frac{\log\E V_0^m-\frac d2\log\E E_0^m}{m\log\lambda}.
\]
It extends from finite supports by weak approximation, since both
weights are bounded above and bounded away from zero. For every
$\nu\in\mathcal K$,
\[
      U_\nu(1)=A_d,\qquad
      U_\nu'(1)=F(\nu)/\log\lambda .
\]
Thus a positive $F$ gives an upper bound strictly below $A_d$ by
taking $m<1$ sufficiently close to one. The three-point perturbation
in the proof suffices. This gives another derivation of the strict
inequality for $3\le d\le19$ and identifies the same factor
$\sqrt{Dz}$ in the variation of the update and the curvature in
Appendix~\ref{ap:strict}.

For $d\ge20$, \eqref{eq:ascent} restricts the search for the scalar
maximum to solutions. This reasoning uses the positive form on the
scalar line. It supplies no justification for imposing an inequality
on all four-coordinate trial laws in Theorem~\ref{th:plant}.

\subsection{The interpolation bound at every exponent}\label{ap:twostep}
The calculation above has an analogue throughout the two-step
interpolation formula. Allow an arbitrary law $\nu$ on $[0,1]$.
For activity $b>1$ and exponent $0<m<1$ put
\[
  U_{b,m}(\nu)=
  \frac{\log\E(1+(b-1)\prod_{i=1}^d(1-X_i))^m
  -\tfrac d2\log\E(1-(1-b^{-1})X_1X_2)^m}{m\log b}.
\]
Again $\rho_d\le U_{b,m}(\nu)$. Let $\lambda=\lambda(q_*)$.

\begin{prop}\label{prop:allm}
For every $0<m<1$ and $b=\lambda^{1/m}$,
\[
 \begin{array}{ll}
 d\ge20:&\displaystyle\min_\nu U_{b,m}(\nu)=A_d,\\[2pt]
 3\le d\le19:&\displaystyle\min_\nu U_{b,m}(\nu)<A_d .
 \end{array}
\]
In the first case $B_{q_*}$ is the only minimizer of finite support. Appendix~\ref{ap:rigidity} removes the support restriction.
In the second case every minimizer has infinite support.
\end{prop}
\begin{proof}
For general $b,m$, define $\mu=T_{b,m}\nu$ by drawing $D$ inputs,
setting $G=\prod_{i=1}^D(1-X_i)$, $W=1+(b-1)G$, and taking the law
of $bG/W$ biased by $W^m/\E W^m$. Write $K(\xi,\zeta)$ for the bilinear
form with kernel $(1-(1-b^{-1})xt)^m$ on finite signed measures.
For any nonzero signed measure $\eta$ of mass zero,
$K(\eta,\eta)<0$. Indeed all the nonconstant Taylor coefficients
of $(1-u)^m$ are negative, and the moments determine a finite measure
on $[0,1]$.

Write $B=m\log b\,U_{b,m}$. Factoring the weight at the last input
as $W(1-(1-b^{-1})x\,bG/W)$ gives
\[
 \frac1d DB(\nu)[\eta]
  =\frac{K(\eta,\mu)}{K(\nu,\mu)}
    -\frac{K(\eta,\nu)}{K(\nu,\nu)} .
\]
Taking $\eta=\mu-\nu$, the numerator over the common positive
denominator is
$K(\nu,\nu)K(\eta,\eta)-K(\nu,\eta)^2$.
It is strictly negative unless $\mu=\nu$. Thus any local minimum
solves the tilted recursion. A global minimum exists by compactness.

Suppose a solution has finite support $S$ containing an interior point.
Freeze $D-1$ inputs at that point. The map of the remaining input is
strictly decreasing on $S$, so it must reverse the order of $S$.
Its image excludes one. We can now freeze $D-1$ inputs at any point
of $S$ and obtain the same permutation. Evaluating at the original
interior point shows that all the frozen choices coincide. Thus $S$
is a singleton. Its value in the bound is at least $A_d$ by
\eqref{eq:var}, with equality possible only at $b=\lambda$.
A law on $\{0,1\}$ gives the one-step expression at $b^m$.
Consequently $B_{q_*}$ gives $A_d$ at $b=\lambda^{1/m}$, and for
$d\ge20$ equality follows from Theorem~\ref{th:exact}.

Now let $b=\lambda^{1/m}$, $q=q_*$, $r=\sqrt\lambda$ and
$x_0=\sqrt b/(1+\sqrt b)$. At $B_q$ the tilted recursion has a fixed
point. Consider
\[
 \eta=\delta_{x_0}-\frac{\delta_0+r\delta_1}{1+r}.
\]
As in Proposition~\ref{prop:scalaropt}, all the other bits must be zero
to contribute to the derivative. On this event the three output weights
at inputs $x_0,0,1$ are $r,r^2,1$, respectively. The signed output is
$r\eta$ and its total mass is zero. Hence
\[
 DT_{b,m}(B_q)[\eta]=\frac{D y^{D-1}r}{1+(\lambda-1)y^D}\eta
                     =\sqrt{Dz}\,\eta .
\]
Since $K(B_q,\eta)=0$, differentiating the displayed first variation
gives
\[
   \frac1d D^2B(B_q)[\eta,\eta]
     =(\sqrt{Dz}-1)\frac{K(\eta,\eta)}{K(B_q,B_q)} .
\]
For $3\le d\le19$ this is strictly negative. The direction is feasible
for small positive steps. This proves strictness and excludes every
finite support at the minimum.
\end{proof}

For numerical bounds we may vary $b$ and $m$ independently.
Table~\ref{tab:multi} compares finite trials with different numbers of
levels. No optimality of the trials is asserted.

\section{A descent principle for every number of levels}\label{ap:principle}
The distinction between two atoms and infinite support persists at
arbitrary depth. We work directly with the interpolation bound of
Harangi \cite[Corollary~2.3]{H}. The direction of descent will be given
by a distributional recursion.

\subsection{The trial space and the recursion}
Fix $b>1$, an integer $k\ge1$ and $0<m_1,\dots,m_k<1$.
Write $\mathcal X_0=[0,1]$ and $\mathcal X_j=\mathcal P(\mathcal X_{j-1})$
for the space of Borel probability measures with the weak topology.
All these spaces are compact and metrizable. A trial is a point
$p\in\mathcal X_k$. This gives the $(k+1)$-step bound. A trial is
\emph{finite} if only finitely many children occur at every node of
the corresponding tree of measures. A point mass at a measure with infinite
support, for instance, has finite support at the top but is not a finite
trial.

For arguments in $\mathcal X_0$ the two weights are
\[
 V_0(x_1,\ldots,x_d)=1+(b-1)\prod_{i=1}^d(1-x_i),\qquad
 E_0(x,t)=1-(1-b^{-1})xt.
\]
If $F$ is either $V$ or $E$, with $a$ arguments, set
\begin{equation}\label{eq:lift}
 F_j(p_1,\ldots,p_a)=
 \int F_{j-1}(x_1,\ldots,x_a)^{m_j}\prod_{i=1}^a \dd p_i(x_i).
\end{equation}
All weights are positive and continuous. With $M_j=\prod_{i=1}^j m_i$
and $M_0=1$, the bound reads
\begin{equation}\label{eq:recursive}
 \rho_d\le U_k(p):=
 \frac{\log V_k(p,\ldots,p)-\tfrac d2\log E_k(p,p)}
      {M_k\log b}.
\end{equation}
The formula for $k=0$ gives the one-step expression at $b$.

Set $D=d-1$, $G=\prod_{i=1}^D(1-x_i)$ and define
$W_0=1+(b-1)G$, $\Phi_0=bG/W_0$. Form $W_j$ by
\eqref{eq:lift} with $D$ arguments. Define $\Phi_j(p_1,\ldots,p_D)$
to be the law of $\Phi_{j-1}(x_1,\ldots,x_D)$ under the product of
the $p_i$ reweighted by $W_{j-1}^{m_j}/W_j$.
These are continuous maps, as follows by integrating a continuous
test function. The point of the bias is the factorization
\begin{equation}\label{eq:factor}
 V_j(p_1,\ldots,p_D,t)=W_j(p_1,\ldots,p_D)
 E_j\big(\Phi_j(p_1,\ldots,p_D),t\big).
\end{equation}
It holds at level zero by multiplication and then by induction under
the integral. Write $T_jp=\Phi_j(p,\ldots,p)$.

\begin{thm}\label{th:descent}
At fixed $b,m_1,\ldots,m_k$, every local minimum of $U_k$ solves
$T_kp=p$. If $T_kp\ne p$ the segment from $p$ towards $T_kp$ has
strictly negative initial derivative. A finite trial of value below
$A_d$ always admits this strict improvement by a finite trial, with
all parameters and the depth unchanged.
\end{thm}

\subsection{Why the edge term gives strict descent}
\begin{lem}\label{lem:hilbert}
For $j\ge0$ the kernel $E_j$ has the form
$1-\langle h_j(x),h_j(y)\rangle$ with $h_j$ a continuous injection
into a real Hilbert space, of norm uniformly less than one.
For $0<m<1$, the kernel $E_j^m$ has strictly negative integral
against $\eta\otimes\eta$ for every nonzero finite signed Borel
measure $\eta$ on $\mathcal X_j$ of mass zero.
\end{lem}
\begin{proof}
Start with $h_0(x)=\sqrt{1-1/b}\,x$. For $0<m<1$ write
$(1-u)^m=1-\sum_{n\ge1}c_n u^n$. All $c_n$ are positive.
Given $h_j$, let
\[
       B_m(x)=\bigoplus_{n\ge1}\sqrt{c_n}\, h_j(x)^{\otimes n}.
\]
The series converges uniformly in the Hilbert direct sum of tensor
powers, since $\|h_j\|$ is uniformly less than one. Its squared norm
is $1-(1-\|h_j(x)\|^2)^m<1$. Thus
$E_j(x,y)^m=1-\langle B_m(x),B_m(y)\rangle$.
For a signed measure of mass zero the stated integral is
$-\|\int B_m\dd\eta\|^2$. If this vanishes, $\eta$ annihilates all
polynomials in the linear coordinates of $h_j$, including the
constants. These polynomials separate points, so Stone--Weierstrass
gives $\eta=0$. Now
$h_{j+1}(p)=\int B_{m_{j+1}}(x)\dd p(x)$ is injective by the same
argument. It is continuous in norm, since the squared distance between
two integrals is a sum of double integrals of a continuous kernel.
Equation~\eqref{eq:lift} finishes the induction.
\end{proof}

\begin{proof}[Proof of the first two assertions of Theorem~\ref{th:descent}]
Extend the integral $E_k$ bilinearly to signed measures and write
$K=E_k$. Put $\mu=T_kp$. For a feasible direction $\eta$ of mass
zero, multilinearity and \eqref{eq:factor} give
\[
 \frac{M_k\log b}{d}\,DU_k(p)[\eta]
       = \frac{K(\eta,\mu)}{K(p,\mu)}
          -\frac{K(\eta,p)}{K(p,p)} .
\]
At $\eta=\mu-p$ the numerator over the common positive denominator is
\[
             K(p,p)K(\eta,\eta)-K(p,\eta)^2.
\]
It is strictly negative unless $\eta=0$, by Lemma~\ref{lem:hilbert}
at level $k-1$ with exponent $m_k$.
\end{proof}

\subsection{Finite supports and products of independent variables}
Write $0_j,1_j$ for the repeated point masses at zero and one,
starting with $0_0=0$ and $1_0=1$.
\begin{lem}\label{lem:finiteouter}
Suppose $p=T_kp$ and the support of $p$ in $\mathcal X_{k-1}$ is finite.
It is a singleton or it is exactly $\{0_{k-1},1_{k-1}\}$.
\end{lem}
\begin{proof}
We first record the product structure hidden in $\Phi_j$.
On $\mathcal X_0$ use ordinary multiplication $x\odot y=xy$ and
the complement $C_0(x)=1-x$. Recursively, $p\odot q$ is the law of
$x\odot y$ for independent $x\sim p$, $y\sim q$, and $C_j$ is
push-forward under $C_{j-1}$. These products are associative and
commutative, with absorbing element $0_j$. Each $C_j$ is an involution.

There are continuous functions $w_j>0$ and continuous injections
$F_j:\mathcal X_j\to\mathcal X_j$ such that
\[
 W_j=w_j(P),\qquad \Phi_j=F_j(P),\qquad
 P=C_j(p_1)\odot\cdots\odot C_j(p_D).
\]
Indeed $w_0(t)=1+(b-1)t$, $F_0(t)=bt/w_0(t)$. Recursively,
$w_j(P)=\int w_{j-1}^{m_j}\dd P$, and $F_j(P)$ is the push-forward
of $w_{j-1}^{m_j}\dd P/w_j(P)$ under $F_{j-1}$. The change of measure
is invertible by reweighting with the reciprocal density and
normalizing. The push-forward is injective since $F_{j-1}$ is a
homeomorphism onto its compact image. In particular $F_j(0_j)=0_j$.

To count distinct products, start with the positive integer powers
on $[0,1]$. At each new level take all nonempty finite products of
expectations of functions from the preceding level. Each resulting
function $\chi$ is continuous, multiplicative for $\odot$, and positive
except at $0_j$ where it vanishes. The family separates points by
induction, since its linear span with constants is a separating algebra
and hence uniformly dense by Stone--Weierstrass.

Put $j=k-1$ and $S=\operatorname{supp}p$. The bias in the definition
of $\Phi_k$ is strictly positive, so
\[
 S=\{F_j(u_1\odot\cdots\odot u_D): u_i\in C_j(S)\}.
\]
Suppose $C_j(S)$ contains $n$ nonzero elements. Choose finitely many
$\chi$ separating these elements. A generic real linear combination
of their logarithms has distinct values on them and turns products
into sums. For $n\ge1$ the sums of $D$ terms from an $n$-element
subset of $\mathbb R$ have at least $D(n-1)+1$ distinct values.
To see this, increase the summands one at a time through all the
ordered values. A zero element, if present, yields one additional
product. Since $F_j$ is injective and $D\ge2$, the equality of sets
forces $n\le1$. If $S$ has two points then $1_j\in S$, and its
complement gives the output $0_j\in S$.
\end{proof}

\begin{proof}[Completion of Theorem~\ref{th:descent}]
For a singleton $p=\delta_u$ the fixed point equation gives
$u=T_{k-1}u$, and $U_k(\delta_u)=U_{k-1}(u)$ by cancellation of
the final exponent. For a law on the two repeated point masses,
of mass $q$ at $1_{k-1}$, the bound is exactly the one-step
expression at activity $b^{M_k}$ and parameter $q$. Indeed all the
inner operations just raise deterministic weights to powers.
Iterating the singleton reduction shows that any finite fixed
trial gives the one-step expression at some $b^{M_j}$ with
$0\le j\le k$. This is at least $A_d$. Consequently every finite
trial of value below $A_d$ has a strict descent direction, and
$T_kp$ is finite whenever $p$ is finite.
\end{proof}

\begin{cor}\label{cor:depth}
Fix $k\ge1$ and the exponents, let $\lambda=\lambda(q_*)$,
and suppose $b^{M_j}=\lambda$ for some $1\le j\le k$.
For $d\ge20$ the minimum in \eqref{eq:recursive} is $A_d$.
There is exactly one finite minimizer, obtained by giving mass $q_*$
to $1_{j-1}$ and $1-q_*$ to $0_{j-1}$ at level $j$ and then taking
$k-j$ point masses. For $3\le d\le19$ the minimum is strictly smaller
than $A_d$ and no finite trial attains it.
\end{cor}
\begin{proof}
A minimum exists by compactness. The specified finite trial attains
$A_d$. For $d\ge20$ apply Theorem~\ref{th:exact}. Every finite
minimizer is fixed by Theorem~\ref{th:descent}. The reduction just
proved, the uniqueness in \eqref{eq:var} and strict decrease of
$b^{M_i}$ in $i$ imply the stated uniqueness.

For $d\le19$, replace the law at level $j$ by the law of the
$(j-1)$-fold point mass at a scalar $X\sim\nu$. This realizes
the two-step formula with activity $b$ and exponent $M_j$.
Proposition~\ref{prop:allm} gives strict improvement, and
Theorem~\ref{th:descent} rules out a finite minimizer.
\end{proof}

The conclusion concerns the whole tree of measures. A singleton
at the outermost level still allows infinite support at a lower level.

\section{Uniqueness for arbitrary interpolations of finite depth}\label{ap:rigidity}
Fix a degree $d\ge20$. In this appendix we remove the finite-support
restriction from the uniqueness assertion of Corollary~\ref{cor:depth}.
We also determine which sequences of activities can give the exact value.
Use the notation of Appendix~\ref{ap:principle}, and put
\[
 \lambda_*=\lambda(q_*),\qquad
 \lambda_i=b^{M_i},\quad \ell_i=\log\lambda_i\quad(0\le i\le k).
\]
If $\lambda_j=\lambda_*$, define $p_0^*=q_*$ when $j=0$.
When $j>0$, set
$p_j^*=(1-q_*)\delta_{0_{j-1}}+q_*\delta_{1_{j-1}}$.
In either case set $p_i^*=\delta_{p_{i-1}^*}$ for $j<i\le k$.

\begin{thm}\label{th:rigid}
For any $k\ge0$, $b>1$ and exponents in $(0,1)$, a trial
$p\in\mathcal X_k$ gives $U_k(p)=A_d$ if and only if
$\lambda_j=\lambda_*$ for some $0\le j\le k$ and $p=p_k^*$.
\end{thm}

\lead{Idea of the proof}
Suppose $\lambda_j=\lambda_*$. Break a small random proportion of
the edges and place independent fields of trial $p$ on the two newly
exposed slots. Write
\[
          e(x,y)=\frac{\log E_k(x,y)}{\ell_k}.
\]
The usual interpolation towards a graph consisting entirely of fields
gives an upper bound with first-order term $e(p,p)$ per broken edge
if $U_k(p)=A_d$. We will give a lower bound with first-order term
$2e(p,p_k^*)-e(p_k^*,p_k^*)$. By the strict kernel inequality of
Appendix~\ref{ap:principle}, the lower term is strictly larger unless
the trials coincide.

The lower bound uses slightly suboptimal frozen configurations. These
have positive entropy per vertex, which we can spend on breaking
edges preferentially according to their letters. We first prove
that this preference has a negligible entropy cost in the marginal
law of the observed cuts. The graph and the cuts are treated separately
because their concentration scales differ.

\subsection{Sparse observations of a planted marking}\label{ap:sparse}
Let $q<q_*$ be sufficiently close to $q_*$ and use $p_q$ in
\eqref{eq:pq}. Its score is $\alpha(q)$ and its rate is $f(q)>0$.
Let $r_q$ be the letter law and put $r_*=r_{q_*}$.
Use the noisy planting of Section~\ref{sec:lower} with parameter
$\kappa>0$. Denote the pairing by $\mathsf G$ and the marking by
$\mathsf X$. Below we take limits in the order
$n\to\infty$, $\kappa\downarrow0$, $\eps\downarrow0$.
In particular $q=q(\eps)$ is fixed during the first two limits.

\begin{lem}\label{lem:subplant}
For $q<q_*$ sufficiently close to $q_*$, the relative entropy of the
pairing marginal with respect to the uniform pairing is $o(n)$ in
the first two limits.
\end{lem}
\begin{proof}
For these parameters $Ds<1$ and $R=1$. The argument in
Section~\ref{sec:finish} again gives a scalar equation of mean $q$
and \eqref{eq:scalarF} with the current parameters.
All its solutions other than $\delta_q,B_q$ are separated from these
two laws, uniformly for $q$ near $q_*$. Indeed the two contractions
in Proposition~\ref{prop:third} are strict at $q_*$, with multipliers
and derivative bounds continuous in the parameters.
If solutions other than the two explicit ones had nonnegative value
at parameters tending to $q_*$, compactness would give a third
solution of nonnegative value there, contradicting
Lemma~\ref{lem:scalar}. The two explicit values are $f(q)$ and zero.
Lemma~\ref{lem:cost} now gives the assertion.
\end{proof}

Independently on each unoriented edge, report either a blank or a
symbol $c$ from a fixed finite set $\mathcal C$. A symbol may include
data at the two ends of the edge. For a chosen orientation let
$(e,f)$ denote the two actual letters. The probabilities for a
nonblank report are $\eps w_c g_c(e,f)$, where $w$ is a strictly
positive probability vector, each $g_c$ is strictly positive and
\begin{equation}\label{eq:calibrate}
          \sum_e r_*(e)g_c(e,\bar e)=1.
\end{equation}
Reversing the orientation relabels the reports by an involution
preserving $w$ and all the probabilities. The observation rule does
not depend on the choice of orientation. Let $Y$ be the list of
reports, and let $Q_\eps$ be the independent reference law on those
edges, with $g_c$ replaced by one. Put
\[
 C=\sum_c w_c\sum_e r_*(e)g_c(e,\bar e)\log g_c(e,\bar e)\ge0 .
\]

\begin{lem}\label{lem:sparse}
Fix $\gamma>0$ and choose $q=q(\eps)<q_*$ near $q_*$ by
\[
               f(q)=\eps\,\frac d2(C+\gamma).
\]
Then in the three successive limits,
\begin{equation}\label{eq:sparse}
        \E\KL{\cL(Y\mid\mathsf G)}{Q_\eps}=o(\eps n).
\end{equation}
\end{lem}
\begin{proof}
The choice is possible by \eqref{eq:envelope} and
Lemma~\ref{lem:params}. Fix $0<\theta<1$ and reveal each report
independently with probability $\theta$, using a separate erasure
symbol otherwise. Write $Y_\theta$ for these data. Let $L_c(e,f)$
denote the new probabilities including blank and erasure. In the rest
of the proof of this lemma $c$ may denote any of these symbols.

\lead{The conditional law retains positive entropy}
The normalized log likelihood of the reports given the marking,
relative to the erased reference law, concentrates at the mean
one-edge relative entropy times $d/2$. This follows by conditional
independence and the type window, at fixed parameters. After
$\kappa\downarrow0$ this mean per vertex is
$\theta\eps(d/2)(C+o(1))$ as $\eps\downarrow0$.
Indeed the blank contributes the linear correction
$\eps(1-\sum_c w_c g_c)$, averaged over compatible letters, which
is $o(\eps)$ by \eqref{eq:calibrate}. Here the sum is over nonblank
reports. All other terms are bounded and continuous after division
by $\eps$.

More explicitly, relative to the product of uniform pairing and
reference reports, with counting measure on the marking, the joint
density is $b_n$ from Section~\ref{sec:entropy} times this likelihood
ratio. We have $\log b_n=-n\Sigma_\kappa+o(n)$ uniformly in the
window. The marginal density on pairing and reports is at least
$e^{-\delta n}$ with probability at least $1-e^{-\delta n}$ under
its own law, for every $\delta>0$. We may include the pinning
observations of Section~\ref{sec:entropy} by conditioning on their
sampled locations and using uniform reference answers, at an additional
logarithmic cost $o(n)$. Denote all these data by $\mathcal A_\theta$.
Choosing $\delta$ small compared with $\eps\gamma$, we obtain
\[
   -\log\PP(\mathsf X\mid\mathcal A_\theta)
                 \ge n\eps d\gamma/4
\]
with probability tending to one for sufficiently small $\eps$,
then sufficiently small $\kappa$, as $n\to\infty$.
Here the probability is evaluated at the sampled marking.
Conditionally on the data the same event has probability $1-o(1)$
in probability, by Markov's inequality. Subadditivity therefore gives,
with probability tending to one, an average entropy of the individual
conditional word tables at least $\eps d\gamma/8$.
This conclusion is needed for each fixed small $\eps$.

\lead{The equation with edge observations}
We spell out the change to the switch of Section~\ref{sec:entropy}.
Use tables including the report at each edge, and at a vertex include
the $d$ incident reports. Each table is supported on its observed
reports. In the edge weight replace $K(e,f)$ by
$K(e,f)L_c(e,f)$, and make this replacement at each vertex slot.
The averaged tables \eqref{eq:centres} acquire the same extra factors
$L_c$. All factors are positive for the current fixed parameters.
In the reweighting multiply by a reference report probability at
every selected edge, say the uniform probability on all symbols,
including the edges at the selected vertex. Pass the old reports
to the new edges by keeping the report on each root slot and on each
listed edge in its new orientation. The same product of reference
probabilities occurs in the two directions of the switch.

The proof of Lemma~\ref{lem:permute} now applies without a change to
the type window. The extra likelihood ratios cancel and the change
of observed data is again an involution. Fresh-location independence
uses the pinning argument conditionally on all reports. In the
permutation \eqref{eq:permute} the new vertex gets its letters from
the independently sampled edges, independently of the reports kept
at the vertex. Thus its reweighted table, without the report entries,
is independent of its reports and has the vertex form of
\eqref{eq:switch}. A new edge in turn gets two independent letters,
one from this vertex and one from a separate edge. For clarity,
the letter taken from the old edge is its second marginal, which at
this stage might depend on that edge's report. The first marginal of
the new edge is independent of the retained report. Invariance and
reversal imply the same independence for the second marginal.
Consequently both reweighted tables have exactly \eqref{eq:switch},
with independent reference reports. The mean is $r_q$ by the
averaged tables.

Undoing the bias gives a particularly simple description. In
\eqref{eq:arrays}, sum over the observed symbols using the weights
$K(e,f)L_c(e,f)$, keeping each symbol in the table selected by its
mass. When deriving the recursion from the last slot, divide by
$K(e,f)L_c(e,f)$ and multiply by the reference probability for this
slot. More explicitly, with a choice $\mathbf c$ of reports on
the other $D$ edges, put
\[
 u^\dagger_{\mathbf c}(e)=
 \sum_{S:E_d(S)=e}p_q(S)
    \prod_{i=1}^D\sum_f K(E_i(S),f)L_{c_i}(E_i(S),f)u_i(f).
\]
The two edge arrays for last report $c$ have common factor
$K(e,f)L_c(e,f)$. The remaining factors are respectively
$u_1(e)u_2(f)$ and $u^\dagger_{\mathbf c}(e)u_d(f)$,
with the latter experiment summed over $\mathbf c$.
Division followed by marginalization and a one-homogeneous test
gives $\E\varphi(u)=\E\sum_{\mathbf c}\varphi(u^\dagger_{\mathbf c})$.
This equation and the table representations pass to $\kappa=0$
by continuity, as in Section~\ref{sec:entropy}.

In the coordinates of \eqref{eq:mean} at $R=1$,
use first the normalization inherited from the probability vector
$u$ in \eqref{eq:arrays}, so $v_e=u_e\bV_e/r_q(e)$.
Let $L_c v$ denote coordinatewise multiplication by $L_c(e,\bar e)$,
orienting the edge from the input branch. If $B$ denotes the
multilinear update \eqref{eq:update} at $\Lambda=\lambda(q)$, the
law of $v$ satisfies
\begin{equation}\label{eq:obsupdate}
 \E\varphi(v)=\frac1{Z_D}
   \E\sum_{c_1,\ldots,c_D}
      \varphi\big(B(L_{c_1}v_1,\ldots,L_{c_D}v_D)\big)
\end{equation}
for every continuous one-homogeneous $\varphi$, with independent
inputs of that law. Here $Z_D=1+(\lambda(q)-1)(1-q)^D$.
The equation holds conditionally on the limiting empirical laws.
We do not assume the order restrictions in \eqref{eq:mean} in
the presence of reports.

\lead{Uniform exclusion of a completely determined marking}
Put
\[
  S_0=\max_{A\in\{Y,U\},\,B'\in\{X,W\}}\E\sqrt{A B'} .
\]
In each mixed product of two coordinates at one input, summing over
the report can only decrease this quantity, by
$\sum_c\sqrt{L_c(e,\bar e)L_c(f,\bar f)}\le1$.
For products of two coordinates in $\{Y,U\}$ the corresponding
expectation is at most $y=1-q$ by Cauchy--Schwarz.
In \eqref{eq:update} each of the outputs $X,W$ is $\lambda(q)$
times a product of $D$ factors from $\{Y,U\}$. Each of $Y,U$
is a sum of monomials with at least one factor from $\{X,W\}$.
For a specified nonempty set of such positions there is one
monomial in each output. Using subadditivity of the square root
in \eqref{eq:obsupdate} gives
\[
  S_0\le \frac{\sqrt{\lambda(q)}}{Z_D}
                 \big((y+S_0)^D-y^D\big).
\]
The linear coefficient tends to $\sqrt{Dz}<1$ at $q_*$.
Hence $S_0$ is either zero or at least a constant independent of
$\theta,\eps$. If it is zero, every input determines its outgoing
bit. In a vertex table each incoming bit is then specified wherever
the table has positive mass. Every word table has zero entropy,
contradicting the conditional entropy bound. The lower bound on
$S_0$ thus holds almost surely.

\lead{The zero-observation limit}
Take any limit as $\eps\downarrow0$. Nonblank reports disappear in
\eqref{eq:obsupdate}, since their weights are $O(\eps)$ and the
tests are one-homogeneous. Erasure and blank have limiting weights
$1-\theta,\theta$ independent of the letters. Thus the usual order
argument in Section~\ref{sec:entropy} gives the scalar equation at
$q_*$. The lower bound on $S_0$ excludes $B_{q_*}$.
Also the expected difference of conditional table entropies in
\eqref{eq:post} is nonnegative in this limit. To see this, draw
the copies conditionally on $\mathcal A_\theta$.
Their joint entropy with the graph is at least $H(\mathsf G)$,
which is $\log\NN-o(n)$ in the successive limits by
Lemma~\ref{lem:subplant}. The same counting upper bound and passage
to arbitrarily many copies as in Section~\ref{sec:entropy} apply,
with the reports omitted from the counted words and edge letters.
In fact, for $l$ copies, subtract $\log\NN$, divide by $nl$ and
take the three limits. The upper bound is the expected difference of
the mean vertex entropy and $d/2$ times the mean edge entropy,
plus at most $2^d\log(l+1)/l$. After the reports disappear the difference is exactly
$\E F$ by the cancellation in that section.
Lemma~\ref{lem:scalar} therefore forces the constant solution
$\delta_{q_*}$ almost surely. In particular at a uniform edge
the conditional law of its letters converges in mean total variation
to $r_*(e)\one_{\{f=\bar e\}}$. This holds also on conditioning the
edge to be erased, an event of probability $1-\theta$, and still
holds if one omits the pins, by conditional expectation.

\lead{Revealing the reports in random order}
Give the edges independent uniform $[0,1]$ times. The chain rule
for relative entropy computes the left side of \eqref{eq:sparse}
by summing the expected divergences of the successive predictive
laws from the reference law. At a uniform edge of time $\theta$,
the preceding observations have exactly the erased experiment above
with that edge erased. Given the earlier observations and graph, its
nonblank probabilities are $\eps w_c$ times the posterior averages
of $g_c$. These averages tend to one by \eqref{eq:calibrate}.
The divergence divided by $\eps$ is uniformly bounded and tends to
zero in mean, by the finite alphabet and the blank probability
$1-O(\eps)$. Integrating over $\theta$ proves \eqref{eq:sparse}
by bounded convergence, or by applying reverse Fatou successively
to the upper limits.
\end{proof}

\subsection{The gain from cutting an edge}\label{ap:gain}
Consider the following auxiliary optimization on a pairing.
Independently cut each edge with probability $\eps$.
For a cut, put penalties $h(x),h(y)$ at its two ends, with
$x,y$ iid of a fixed finite law $\mu$, independently over cuts,
and $0\le h\le1$. An independent set of the remaining graph earns
one per selected vertex, less the penalties on all selected slots
at the cuts. Write $J$ for the maximum score. Put $\ell_*=\log\lambda_*$
and $Z_{{\rm e},*}=1-(1-\lambda_*^{-1})q_*^2$.

\begin{lem}\label{lem:gain}
Under uniform pairing and independent cuts and penalties,
\[
 \liminf_n\frac{\E J}n\ \ge\
 A_d+\frac{\eps d}{2\ell_*}
 \left[2\int\log(1-q_*+q_*e^{-\ell_* h(x)})\dd\mu(x)
                         -\log Z_{{\rm e},*}\right]+o(\eps).
\]
\end{lem}
\begin{proof}
For a compatible edge with first letter $e=(s,t)$ define
\[
 R_{xy}(s,t)=st-sh(x)-th(y),\qquad
 Z_{xy}=\sum_e r_*(e)\exp(\ell_* R_{xy}(e)).
\]
Under $r_*$ the weight of $11$ is divided by $\lambda_*$ as in
\eqref{eq:pq}. The term $st$ cancels this factor, giving
\begin{equation}\label{eq:cutidentity}
 Z_{xy}=\frac{(1-q_*+q_*e^{-\ell_*h(x)})
                 (1-q_*+q_*e^{-\ell_*h(y)})}{Z_{{\rm e},*}} .
\end{equation}
Apply Lemma~\ref{lem:sparse} to symbols $c=(x,y)$ in the support
of $\mu\otimes\mu$, taking
\[
   w_c=\mu(x)\mu(y),\qquad
   g_c(e,\bar e)=\exp(\ell_* R_{xy}(e))/Z_{xy}.
\]
Take $g_c=1$ on incompatible pairs. Interpret the nonblank reports as
cuts and penalties.

\lead{Orienting the pairs}
An isolated cut in a tree neighbourhood permits the following
changes, with gain at least $R_{xy}$ if all the resulting requests
can be fulfilled.
For a fixed--blocked edge the penalty is paid at its fixed end.
A cut of a pair edge allows both ends to be chosen, giving
$1-h(x)-h(y)$. On a cut with letter $\OO$ we must avoid selecting
a free endpoint if one occurs there. We justify these simultaneous
choices up to an error $o(\eps)n$ in expectation in the successive
limits.

First discard the negligible exceptional vertices and their pairs
as in the proof of Theorem~\ref{th:plant}, keeping only peelable
pairs. In this step the expected loss per vertex tends to zero
already in the first two limits. On these pairs impose requests
to select both ends of a cut pair, and to select the partner of
each free endpoint of an $\OO$ cut. The latter request is dropped
if the partner has already been discarded.
Whenever a requested endpoint has a neighbour in a different
remaining pair on an uncut edge, request that neighbour's partner.
Keep the whole set of requests from a cut only if the exploration
ends within $l$ steps, its radius-$(2l+4)$ edge neighbourhood is a
tree and no other cut lies within distance $4l+10$. On a tree the
two explorations from a cut proceed in disjoint branches and never
meet again. In particular they never request opposite choices on an
uncut pair. Kept requests from different cuts do not interact.
After taking the requested choices, all untouched pairs can still
be peeled, as no chosen endpoint has a neighbour in such a pair
along an uncut edge.

For fixed $l$ the losses due to nearby cuts are $O_{d,l}(\eps^2)n$
by conditional independence and bounded likelihood ratios.
The tree condition fails on a negligible fraction. In the limiting
planted tree, after the initial requests the expected number of
continuations of length $l$ is bounded by $2(Ds)^l$, by the same
branching estimate as for peeling. The cut probability is bounded
by a constant times $\eps$ even given the letters, and $Ds$ stays
bounded away from one. The normalized expected loss from this
condition is therefore $O(\eps)(Ds)^l$. An ignored cut costs at
most a constant in the claimed score, since even an ignored cut
pair may use its old matching constraint. Taking $l\to\infty$ after
the small-$\eps$ limit proves the error estimate.

The mean gain per vertex is thus at least
\[
 \alpha(q)-A_d+
 \frac{\eps d}{2}\sum_{x,y}w_{xy}\sum_e r_*(e)g_{xy}(e,\bar e) R_{xy}(e)
     +o(\eps)
\]
above $A_d$. By \eqref{eq:envelope} the first term is
$-\eps d(C+\gamma)/(2\ell_*)+o(\eps)$.
The identity $\ell_* R_{xy}=\log g_{xy}+\log Z_{xy}$ cancels $C$.

\lead{Transferring at the scale of the cuts}
At fixed pairing, changing one report changes $J$ by at most three,
and a report is nonblank with reference probability $\eps$.
The exposure martingale thus has increments bounded by three with
conditional variances at most $9\eps$. For $0<u\le1$, Taylor's
formula for the conditional exponential gives
\[
   \log\E_{Q_\eps}\exp\big(u(J-\E_{Q_\eps}J)\big)
                                      \le O_d(u^2\eps n).
\]
The entropy inequality and \eqref{eq:sparse} bound the excess of
the planted expectation over the expectation with reference reports
on the same graph by $o(\eps n)/u+O_d(u\eps n)$.
Let $u\downarrow0$ after taking limits.
The reference expectation as a function of the pairing changes
by a bounded amount under a switch, by coupling unchanged reports.
Its expected value per vertex changes by $o(1)$ in the first two
limits when passing to the uniform pairing, by
Lemma~\ref{lem:subplant} and the exposure martingale bound.
This last transfer is at fixed $\eps$.
Letting $\gamma\downarrow0$ and using \eqref{eq:cutidentity}
proves the lemma.
\end{proof}

\subsection{Interpolation from a partially cut graph}
Here we use the same cuts as in Lemma~\ref{lem:gain}, but attach trial
fields to the exposed slots. We give the interpolation argument to
specify exactly which weights are averaged at each level.
Initially take a finite trial $p$.
Put $\beta>\log b$, $m_0=\log b/\beta$.
Each field is an independent draw down the hierarchy from $p$ to
a scalar $x$, followed by a Bernoulli$(x)$ bit.
For bits $\sigma_v$ at the vertices use
\[
 Z=\sum_\sigma
   \exp\left(\beta\sum_v \sigma_v-\beta\sum_{ab} h_a h_b\right).
\]
The second sum runs over the connections, either between two slots
or between a slot and a field. Here $h_a$ is the spin of the vertex
of a slot, or the bit of a field. Set $Z_{-1}=Z$ and successively
$Z_i=\E_i Z_{i-1}^{m_i}$ for $0\le i\le k$. Integrate the final bits
at $i=0$, then all independent child choices at the corresponding
level, from the bottom up. Keep the pairing and the locations of
the cuts fixed. Write $B=\log Z_k/\ell_k$.

\begin{lem}\label{lem:partial}
For the uniform pairing with independent cuts,
\[
           \limsup_{\beta\to\infty}\limsup_n \E B/n
                   \le U_k(p)+\eps\,\tfrac d2 e(p,p).
\]
\end{lem}
\begin{proof}
We use the interpolation of \cite{LO,H}, starting with some fields
already present.
\lead{One new connection}
The change in $\ell_k B$ on connecting two unused slots $u,v$ is of
the form $\log(1-\langle g_u,g_v\rangle)$. The same representation
holds if one or both slots are replaced by fresh fields, using the
same vector $g_{\rm f}$ for every fresh field.
Indeed the partition function ratio before any averaging is
$1-(1-e^{-\beta})\langle h_u,h_v\rangle$ in the spin $L^2$ space
of the original Gibbs measure. Conditional on the field choices,
the vectors are the spins or the constant field bits multiplied by
$\sqrt{1-e^{-\beta}}$. At step $i$ the new ratio is the average
of the previous ratio raised to $m_i$, with the old choices
reweighted by $Z_{i-1}^{m_i}/Z_i$. By the tensor construction in
Lemma~\ref{lem:hilbert}, the power preserves the form one minus an
inner product. For each old choice, average each fresh vector over
its own new choice. This works since fresh choices are independent
and absent from the bias. Take the Hilbert direct sum over old choices
with the square roots of their biased probabilities as multipliers.
This proves the representation inductively, with norms bounded by
$\sqrt{1-\lambda_k^{-1}}$ at the end. The change with two fresh
fields is exactly $\log E_k(p,p)$, since their factor separates.

For $r$ unused slots denote mean changes in $B$ by
$\Delta_{\rm ss}$ and $\Delta_{\rm sf}$ for a uniform pair of distinct
slots and a uniform slot joined to a fresh field, respectively. Then
\[
   \Delta_{\rm ss}+e(p,p)-2\Delta_{\rm sf}\le O(1/r).
\]
Indeed, with replacement the left side multiplied by $\ell_k$ is
$-\sum_{j\ge1}\|r^{-1}\sum_u g_u^{\otimes j}
                  -g_{\rm f}^{\otimes j}\|^2/j$.
The replacement error in $B$ is at most $1/r$.

\lead{Interpolating the counts}
Put $h=nd-n^{2/3}$. For $\eps\le t\le1$ take independent Poisson
numbers $N,L$ of pairs and fields with means $(1-t)h/2,th$.
Assign their $2N+L$ slots uniformly without replacement, using
$B=0$ on overflow. Differentiating the Poisson probabilities gives
\[
   \frac{\dd}{\dd t}\E B
      \ge \tfrac h2 e(p,p)-o(n).
\]
In fact the derivative is $h/2$ times the expected difference of
twice the field increment and the pair increment. Both additions can
use the uniform unused slots by exchangeability. The event that fewer
than $n^{2/3}/2$ slots remain has probability $e^{-\Omega(n^{1/3})}$
uniformly by the exponential moment bound for $2N+L$, and $|B|=O(n)$.
At $t=\eps$ the numbers of pairs and fields differ from those of
the cut graph by $o(n)$ in mean. Conditional on the counts the
assignments are uniform in both experiments. Couple by retaining
the smaller count of each kind with a common uniform assignment,
then completing each assignment uniformly. Each addition or removal
changes $B$ by at most one. At $t=1$ the same comparison applies to
the graph consisting entirely of fields.

With all slots carrying fields the partition function separates over
vertices. As $\beta\to\infty$ the power
$(1+\exp(\beta(1-|S|)))^{m_0}$ tends to
$b^{\one_{\{S=\emp\}}}$ for the set $S$ of incident field ones.
The limiting contribution of a vertex is therefore
$\log V_k(p,\ldots,p)/\ell_k$. Integrating the derivative bound
proves the lemma.
\end{proof}

\begin{lem}\label{lem:cross}
Suppose $\lambda_j=\lambda_*$. Then
\[
 \liminf_{\beta\to\infty}\liminf_n\E B/n
 \ \ge A_d+\frac{\eps d}2\big(2e(p,p_k^*)-e(p_k^*,p_k^*)\big)
              +o(\eps).
\]
The error term can be taken uniformly over finite trials at fixed
parameters.
\end{lem}
\begin{proof}
At level $j$ condition on the realized field inputs $x\in\mathcal X_j$.
For any independent set on the remaining graph retain just its term
in $Z$. Since this term is a product over fields times the vertex
reward, the resulting bound on $\log Z_j/\ell_j$ is its score
with slot penalties
\[
                h(x)=-\log E_j(x,1_j)/\ell_* \in[0,1].
\]
Indeed a selected vertex pays the interaction with a field bit,
whose first average after the power $m_0$ is
$1-(1-1/b)x_0$ for scalar input $x_0$. The subsequent averages
give exactly $E_j(x,1_j)$. The set can be chosen after the level-$j$
inputs are known. Thus the bound holds with the maximum score $J$.

For $i>j$, replace each conditional child law $x\in\mathcal X_i$
by
\[
     \frac{E_{i-1}(z,p_{i-1}^*)^{m_i}}{E_i(x,p_i^*)}\dd x(z).
\]
This is a probability law because $p_i^*=\delta_{p_{i-1}^*}$.
Keep choices independent across fields.
By the log-sum inequality an average
$\ell_i^{-1}\log\E\exp(\ell_i U)$ bounds from below the new
expectation of $U$ less the relative entropy divided by $\ell_i$.
The logarithm of the displayed density divided by $\ell_i$ is
\[
   \ell_{i-1}^{-1}\log E_{i-1}(z,p_{i-1}^*)
      -\ell_i^{-1}\log E_i(x,p_i^*).
\]
The costs telescope. If $\mu$ is the resulting law at level $j$,
the total mean cost per field is
\[
        \int \ell_*^{-1}\log E_j(x,p_j^*)\dd\mu(x)-e(p,p_k^*).
\]
By definition $E_j(x,p_j^*)=1-q_*+q_*E_j(x,1_j)$, also for
$j=0$. Apply Lemma~\ref{lem:gain} to $J$.
There are two fields per cut, so both integrals cancel.
The remaining constant uses
$e(p_k^*,p_k^*)=\log Z_{{\rm e},*}/\ell_*$, proving the bound.

For uniformity, first round $h$ to a finite mesh of width $\delta$.
This changes each cut score and its predicted gain by at most
$2\delta$. Approximate the probabilities on the mesh from a finite
net in total variation within $\delta$. Coupling the draws changes
both expectations by $O_d(\eps\delta)n$ for total scores, with an
absolute constant per cut. On the finite net the error is uniform.
Let $\delta\downarrow0$ after taking limits.
\end{proof}

\begin{proof}[Proof of Theorem~\ref{th:rigid}]
When $\lambda_j=\lambda_*$ the two preceding lemmas yield for all
$p$ by approximation and continuity
\[
 U_k(p)-A_d\ge\frac{\eps d}2
       \big(2e(p,p_k^*)-e(p,p)-e(p_k^*,p_k^*)\big)+o(\eps).
\]
The bracket is strictly positive unless $p=p_k^*$.
Indeed the expansion of $-\log(1-\langle h_k(p),h_k(t)\rangle)$
from Lemma~\ref{lem:hilbert} expresses the bracket times $\ell_k$ as
\[
       \sum_{a\ge1}\frac1a
         \big\|h_k(p)^{\otimes a}-h_k(p_k^*)^{\otimes a}\big\|^2 .
\]
Already the first term separates the trials. The specified trial gives
$A_d$ by cancellation of the redundant powers.

It remains to consider a list of activities omitting $\lambda_*$.
One can insert it without changing the trial value. If it lies
between $\lambda_{i-1}$ and $\lambda_i$, split $m_i$ into the product
of the two corresponding exponents and replace every child at level
$i-1$ by a point mass at that child. All operations above this level
are transported by push-forward. The two powers then recombine.
The resulting law at the inserted level is always a singleton,
whereas the prescribed optimum at that level has two atoms.
If $\lambda_*<\lambda_k$, append a point mass with exponent
$\log\lambda_*/\ell_k$ and use the same argument.
If $\lambda_*>\lambda_0$, start instead at activity $\lambda_*$,
insert exponent $\ell_0/\log\lambda_*$, and replace every scalar
$x$ by $(1-x)\delta_0+x\delta_1$. Averaging binary inputs gives
exactly the old scalar weights at activity $\lambda_0$. The required
optimum at the new level one would be $\delta_{q_*}$, impossible
for a law supported on the endpoints. In all three cases the
extended trial differs from the unique optimum just proved.
\end{proof}

\clearpage
\section{Comparison of the bounds by method}\label{ap:bounds}
Bold type marks the strongest bound shown in each row, including ties. A dash means that no separate estimate is given. We round lower bounds down and upper bounds up when necessary.

\subsection{Lower bounds on the independence ratio}
Table~\ref{tab:lower} compares three ways of finding independent sets. A local rule starts from independent labels. The second moment method counts pairs of independent sets with a prescribed overlap. Planting starts from a prescribed law of local configurations and estimates the change it induces in the distribution of the graph.

\begin{table}[!ht]
\centering
\caption{Lower bounds on $\rho_d$. The two local rules also bound $L_d$ from below. Superscripts indicate the companion notes.}\label{tab:lower}
\small
\setlength{\tabcolsep}{3.05pt}
\begin{tabular}{@{}rlllllll@{}}
\toprule
&\multicolumn{2}{c}{Local rules}&\multicolumn{2}{c}{Second moment}&\multicolumn{3}{c}{Planting}\\
\cmidrule(lr){2-3}\cmidrule(lr){4-5}\cmidrule(l){6-8}
$d$&\multicolumn{1}{c}{Greedy}&\multicolumn{1}{c}{Folding}&\multicolumn{1}{c}{Basic}&\multicolumn{1}{c}{Augmented}&\multicolumn{1}{c}{Projection}&\multicolumn{1}{c}{Main proof}&\multicolumn{1}{c}{Special}\\
\midrule
3&0.375&0.445464&0.41418914&0.42718084&\multicolumn{1}{c}{--}&\multicolumn{1}{c}{--}&\textbf{0.449862}\textsuperscript{C}\\
4&0.33333333&\textbf{0.40088}&0.36580356&0.38339588&\multicolumn{1}{c}{--}&\multicolumn{1}{c}{--}&\multicolumn{1}{c}{--}\\
5&0.30157486&\textbf{0.365276}&0.33268655&0.35089746&\multicolumn{1}{c}{--}&\multicolumn{1}{c}{--}&\multicolumn{1}{c}{--}\\
6&0.2763932&\textbf{0.336039}&0.30776503&0.32525945&\multicolumn{1}{c}{--}&\multicolumn{1}{c}{--}&\multicolumn{1}{c}{--}\\
\midrule
7&0.25582032&\multicolumn{1}{c}{--}&0.28791921&\textbf{0.30427278}&\multicolumn{1}{c}{--}&\multicolumn{1}{c}{--}&\multicolumn{1}{c}{--}\\
8&0.23862102&\multicolumn{1}{c}{--}&0.27151201&\textbf{0.28663882}&\multicolumn{1}{c}{--}&\multicolumn{1}{c}{--}&\multicolumn{1}{c}{--}\\
9&0.22397762&\multicolumn{1}{c}{--}&0.25758266&\textbf{0.27152619}&\multicolumn{1}{c}{--}&\multicolumn{1}{c}{--}&\multicolumn{1}{c}{--}\\
10&0.21132486&\multicolumn{1}{c}{--}&0.24552111&\textbf{0.25837139}&\multicolumn{1}{c}{--}&\multicolumn{1}{c}{--}&\multicolumn{1}{c}{--}\\
11&0.20025787&\multicolumn{1}{c}{--}&0.23491652&\textbf{0.24677578}&\multicolumn{1}{c}{--}&\multicolumn{1}{c}{--}&\multicolumn{1}{c}{--}\\
12&0.19047803&\multicolumn{1}{c}{--}&0.22547934&\textbf{0.23644768}&\multicolumn{1}{c}{--}&\multicolumn{1}{c}{--}&\multicolumn{1}{c}{--}\\
13&0.18175965&\multicolumn{1}{c}{--}&0.21699794&\textbf{0.22716777}&\multicolumn{1}{c}{--}&\multicolumn{1}{c}{--}&\multicolumn{1}{c}{--}\\
14&0.17392854&\multicolumn{1}{c}{--}&0.20931298&\textbf{0.21876727}&\multicolumn{1}{c}{--}&\multicolumn{1}{c}{--}&\multicolumn{1}{c}{--}\\
15&0.16684785&\multicolumn{1}{c}{--}&0.20230153&\textbf{0.21111377}&\multicolumn{1}{c}{--}&\multicolumn{1}{c}{--}&\multicolumn{1}{c}{--}\\
\midrule
16&0.16040837&\multicolumn{1}{c}{--}&0.19586675&0.20410162&\textbf{0.220635}&\multicolumn{1}{c}{--}&\multicolumn{1}{c}{--}\\
17&0.15452178&\multicolumn{1}{c}{--}&0.189931&0.19764531&0.213474&\multicolumn{1}{c}{--}&\textbf{0.213485}\textsuperscript{S}\\
\midrule
18&0.14911573&\multicolumn{1}{c}{--}&0.18443108&0.1916747&\textbf{0.2068049}&0.206803&\multicolumn{1}{c}{--}\\
19&0.1441304&\multicolumn{1}{c}{--}&0.17931486&0.18613165&\textbf{0.2005952}&\textbf{0.2005952}&0.20059265\textsuperscript{N}\\
\midrule
20&0.13951576&\multicolumn{1}{c}{--}&0.17453883&0.18096743&\multicolumn{1}{c}{--}&\textbf{0.19480887}&\multicolumn{1}{c}{--}\\
\bottomrule
\end{tabular}
\end{table}

\lead{Local rules}
The random greedy algorithm gives $(1-D^{-2/(d-2)})/2$ \cite{LW}. The folding bounds are from Correia \cite[Theorem~1]{Co}. For comparison, Cs\'oka's numerical integration \cite{Cs} gives about $0.445327$ and $0.404073$ in degrees $3$ and $4$. We keep these estimates separate because the integration error is not certified here.

\lead{Second moment}
The basic column uses Gerencs\'er and Harangi's criterion \cite[Theorem~4.3]{GH}. For each displayed density the resulting independent set has a spatial Markov property. Adding vertices from the components left uncovered by the set and its neighbours gives the augmented column \cite[Theorem~5.2]{GH}. We verify both columns below.

\lead{Planting}
The projection method in \cite{Archive} reduces four weights to one and uses two conditional samples close to the constant solution. Section~\ref{sec:finish} uses a shorter moment estimate in degrees $18,19$, and the scalar equation in degree $20$. The special estimates use three separate arguments. In degree $3$, two conditional samples suffice throughout \cite{Cubic}. In degree $17$, cancellations in the derivatives reduce the error of the projection \cite{Seventeen}. In degree $19$, fixing $Dz=1-10^{-7}$ requires an additional weight for a change in the number of free pairs \cite{Nineteen}.

\clearpage
\subsection{Upper bounds on the independence ratio}
The first column of Table~\ref{tab:multi} gives the factorized prediction, rounded up. The three-atom column uses the same perturbation $v=1/25000$ in all degrees. It proves strictness without optimizing $v$. The next two columns show how much the bound improves with additional steps.

\begin{table}[!ht]
\centering
\caption{Strict upper bounds on $\rho_d$ by interpolation. The last three columns specify the number of steps and widths of the deeper trial. In degree $19$ the deepest trial used has two steps.}\label{tab:multi}
\footnotesize
\setlength{\tabcolsep}{3.5pt}
\begin{tabular}{@{}rllllrrr@{}}
\toprule
$d$&\multicolumn{1}{c}{One step ($A_d$)}&\multicolumn{1}{c}{Three atoms}&\multicolumn{1}{c}{Two steps}&\multicolumn{1}{c}{More steps}&$r$&$n_0$&$n$\\
\midrule
3&0.45085965357031&0.450859653390203&0.4507899358248&\textbf{0.450785018618841}&15&10&8\\
4&0.411194563412576&0.411194563106714&0.411100754872858&\textbf{0.411093648452382}&9&8&6\\
5&0.379268169579928&0.379268169175479&0.379176248921213&\textbf{0.379168768363252}&8&8&5\\
6&0.352984548241652&0.352984547759999&0.352905512758306&\textbf{0.352898640833657}&7&7&5\\
7&0.330884353711637&0.330884353171953&0.330821476694819&\textbf{0.330815734815234}&7&7&4\\
8&0.311972566872163&0.311972566292403&0.311925386165441&\textbf{0.311921063821208}&5&9&4\\
9&0.295553901510694&0.295553900907966&0.295520272566899&\textbf{0.295517322536213}&5&9&4\\
10&0.281128002577787&0.281128001968528&0.281105184539205&\textbf{0.281103509071888}&5&9&4\\
11&0.268324855203209&0.268324854603278&0.26831012338511&\textbf{0.268309549819015}&3&9&4\\
12&0.256864220043391&0.256864219468136&0.256855204419969&\textbf{0.256854976965983}&3&9&5\\
13&0.246529414341303&0.246529413805608&0.24652423307435&\textbf{0.246524151002883}&3&9&5\\
14&0.23714986406189&0.237149863580211&0.237147117840295&\textbf{0.237147091202896}&3&9&5\\
15&0.228589174932527&0.228589174518922&0.228587875751221&\textbf{0.228587868300063}&3&9&5\\
16&0.220736775712186&0.220736775380345&0.220736260208934&\textbf{0.220736258556514}&3&9&5\\
17&0.213501935207982&0.21350193497125&0.213501785450162&\textbf{0.213501785206389}&3&9&5\\
\midrule
18&0.206809394781092&0.206809394652489&0.206809373431434&\textbf{0.206809373428735}&3&9&5\\
19&0.200596124269686&0.200596124261926&\textbf{0.20059612420788}&\multicolumn{1}{c}{--}&--&--&--\\
\bottomrule
\end{tabular}
\end{table}

\subsection{Upper bounds on the factor density}
The graph bound is always available because $L_d\le\rho_d$. Table~\ref{tab:factors} compares it with direct tests on two coupled runs of the same rule. Below degree $14$ we use only the graph bound.

\begin{table}[!ht]
\centering
\caption{Strict upper bounds on $L_d$. The first column rounds the best entry in Table~\ref{tab:multi} up to twelve places. The last two columns impose peeling constraints on one or both markings.}\label{tab:factors}
\small
\setlength{\tabcolsep}{4.2pt}
\begin{tabular}{@{}rlllll@{}}
\toprule
$d$&\multicolumn{1}{c}{Via $\rho_d$}&\multicolumn{1}{c}{Overlap}&\multicolumn{1}{c}{Forest}&\multicolumn{1}{c}{One peeling}&\multicolumn{1}{c}{Joint peeling}\\
\midrule
14&\textbf{0.237147091203}&0.23715005&\multicolumn{1}{c}{--}&\multicolumn{1}{c}{--}&\multicolumn{1}{c}{--}\\
15&\textbf{0.228587868301}&\multicolumn{1}{c}{--}&0.22858842&\multicolumn{1}{c}{--}&\multicolumn{1}{c}{--}\\
\midrule
16&0.220736258557&0.220735645713&0.22073434&\multicolumn{1}{c}{--}&\textbf{0.22073425}\\
17&0.213501785207&0.213500165208&0.21349766&\multicolumn{1}{c}{--}&\textbf{0.2134966}\\
\midrule
18&0.206809373429&0.206806994782&0.2068029&0.20680486&\textbf{0.2068008}\\
19&0.200596124208&0.20059262427&\textbf{0.20058705}&\multicolumn{1}{c}{--}&\multicolumn{1}{c}{--}\\
\bottomrule
\end{tabular}
\end{table}

The overlap column uses the marginal pair count and the joint star law \cite{Archive,Overlap}. The forest constraint of Appendix~\ref{ap:delete} further restricts the pair count \cite{Archive}. The last two tests use one marking to colour the edges in the peeling of the other, in one or both directions \cite{Archive}.

For $d=17$ the factor upper bound still exceeds the graph lower bound by $0.0000116$. For $d=18$, Section~\ref{sec:finish} and the forest bound alone give a gap greater than $10^{-7}$. Using the projection and joint peeling columns gives a gap greater than $4.1\cdot10^{-6}$. For $d=19$ the shorter proof already gives a gap greater than $8.15\cdot10^{-6}$.

\clearpage
\subsection{Verification of the general lower bounds}\label{ap:second}
\lead{Greedy selection}
Give each vertex an independent uniform arrival time in $[0,1]$ and accept it if no neighbour has been accepted earlier. This is a factor, since the probability of a decreasing path of length $k$ from the root is at most $dD^{k-1}/(k+1)!$. In a branch let $u(t)$ be the chance that its first vertex has not been accepted by time $t$ when the parent is absent. Conditioning on its arrival time gives $u'(t)=-u(t)^D$ and $u(0)=1$. The density is $\int_0^1u(t)^d\,\dd t=(1-D^{-2/(d-2)})/2$.

\lead{Second moment}
The same calculation works in the degrees absent from \cite[Table~1]{GH}. Fix a basic entry $a$ in Table~\ref{tab:lower}. Put $h=1-2a$, $p=h/(1-a)$ and $\ell(x)=-x\log x$ with $\ell(0)=0$. Write $z$ for the overlap, $x=a-z$ and $g=\sqrt{h^2/4+x^2}-h/2$. By \cite[Theorems~4.3 and~5.2]{GH}, it suffices to check $Dp^D\le1$ and that
\[
 \Phi(z)=\tfrac d2\big[2\ell(z)+2\ell(g)+4\ell(x-g)+\ell(h-2x+2g)\big]
        -D\big[\ell(z)+2\ell(x)+\ell(h+z)\big]
\]
attains its maximum on $[0,a]$ at $z=a^2$. The augmented bound is then
\[
            \rho_d\ge a+(1-a)p^d\frac{1+(1-p^D)^d}{2}.
\]
Indeed $(1-a)p^d$ is the probability that a vertex and all its neighbours are unoccupied. All isolated vertices of this induced forest and at least half the vertices in its other components can be added.

\lead{A polynomial test}
Set $t=x/(h+g)$, so $x=ht/(1-t^2)$ and $g=tx$. As $t$ increases from zero to the positive solution of $ht=a(1-t^2)$, the overlap decreases from $a$ to zero. On the interior, differentiation as in \cite[Eq.~(35)]{GH} gives
\[
 \Phi'(z)=\log\frac{x^2(h+z)^D}{z(h+g)^d}.
\]
Thus $\Phi'(z)$ has the sign of
\[
 P(t)=t^2\big((1-a)(1-t^2)-ht\big)^D
          -h^{d-2}\big(a(1-t^2)-ht\big).
\]
The product overlap corresponds to the root $t_0=a/(1-a)$. Let $c$ be the smallest multiple of $1/100$ strictly above the right endpoint of the $t$-interval. In each row the coefficients of $(1+w)^{2d}P(cw/(1+w))$ have three sign changes. Descartes' rule gives at most three roots in $(0,c)$. The signs at $0$, some $it_0/4096$ with $0<i<4095$, and $4095t_0/4096$ are $-,+,-$. These exhibit the two other roots before $t_0$. Since $t$ decreases with $z$, only the first root and $t_0$ can give maxima. The program \code{comparison.py} uses exact rational signs and $110$ bisections at the first root. At that root $\Phi(z)$ is strictly smaller than $\Phi(a^2)$ in every row. It also checks the branching inequality and the downward rounding of the augmented bound.

\subsection{Verification of the interpolation bounds}\label{ap:rows}

We use the recursion \eqref{eq:lift} and the interpolation inequality \eqref{eq:recursive}.
A finite trial can be represented by a sequence of stochastic matrices.
At the bottom choose $n_0$ numbers $q_i\in[0,1]$. At level $j$ choose
an $n_j$ by $n_{j-1}$ matrix $P_j$ of nonnegative entries with each
row summing to one. Each row represents a distribution on the
preceding list. We take $n_k=1$. The same child law may appear in many
rows. This leaves the independent sampling in \eqref{eq:lift} unchanged
and allows one evaluation to serve all its uses.

For the last interpolation column $r=k+1$ and $n=n_1=\cdots=n_{k-1}$. In the two-step column $n_0=105$ and $n_1=1$.

\begin{prop}\label{prop:values}
For each $3\le d\le19$, every numerical entry in the four columns of bounds in Table~\ref{tab:multi} is strictly greater than $\rho_d$.
\end{prop}
\begin{proof}
Appendix~\ref{ap:roots} gives the first two bounds, using $v=1/25000$ for the three-atom trial. For the two-step trial take atoms
$1-\theta^j$, $0\le j\le 103$, of masses $p_j$, and an extra atom at $1$
of mass $p_\infty$. Here $0<\theta<1$. Set $P(t)=\sum_{j=0}^{103}p_jt^j$.
The product of $d$ complements is either zero or $\theta^l$, so for independent samples from this law
\[
 \E\left(1+(b-1)\prod_{i=1}^d(1-X_i)\right)^{m_1}
   =1+\sum_{l=0}^{103d}[t^l]P(t)^d\,\big((1+(b-1)\theta^l)^{m_1}-1\big).
\]
Thus integer polynomial multiplication gives all the needed probabilities after clearing denominators. The edge term is a double sum. The file \code{trials.json} gives the data.

For the deeper trials substitute the data from \code{levels.json} into
\eqref{eq:recursive}. The matrices, all $q_i$, the exponents and the
number $t$ below are specified as integers divided by $10^{14}$.
The verifier checks their domains, dimensions and row sums. It
remains to evaluate the bound rigorously without expanding the
tree of all independent choices.

Each array of values of $F_j$ is symmetric in its arguments. To
compute the expectation at the next level, first raise its entries
to the given power and then apply one row of $P_{j+1}$ at a time.
After $s$ replacements in an array of arity $a$, the arguments are a
sorted tuple of $s$ new indices and a sorted tuple of $a-s$ old ones.
Each entry is obtained by summing over the missing old index with
the row probabilities. This needs just
\[
 \binom{n_{j+1}+s-1}{s}\binom{n_j+a-s-1}{a-s}
\]
entries at that stage. For example, at an intermediate step of the
cubic trial there are only $\binom{10}3=120$ distinct triples at a
level of width eight.

For large $d$ the very first vertex array would still be expensive.
The following polynomial estimate bypasses it. Choose
$t=(\sqrt b-1)/(\sqrt b+1)\in(0,1)$, so that
\[
       1+(b-1)x=\frac{|1+t e^{i\theta}|^2}{(1-t)^2},
       \qquad 2x-1=\cos\theta .
\]
Let $m=m_1$, $J=160$ and $B=10^{190}$. Starting with $u_0=B$, put
\[
       u_j=\left\lfloor u_{j-1}t\,(m-j+1)/j\right\rfloor
          \quad(1\le j\le J).
\]
Since each multiplier has modulus at most one, the coefficient
$u_j/B$ differs from $\binom mj t^j$ by at most $j/B$.
The binomial series and its truncated version $P$ therefore satisfy
\[
 \big|(1+t e^{i\theta})^m-P(e^{i\theta})\big|\le
 \epsilon=\frac{t^{J+1}}{1-t}+\frac{J(J+1)}{2B},
 \qquad P(z)=\sum_{j=0}^J(u_j/B)z^j .
\]
The exact modulus is below two. The error in its square is thus at
most $\epsilon(4+\epsilon)$. With $T_j$ the Chebyshev polynomials,
the square $|P|^2$ is a real polynomial in $x$ given by
\[
 \frac1{B^2}\sum_{h=0}^J c_h x^h=
 \frac1{B^2}\sum_{j=0}^J(2-\one_{\{j=0\}})T_j(2x-1)
                         \sum_{i=0}^{J-j} u_i u_{i+j}.
\]
All $c_h$ are exact integers. For a tuple of bottom rows
$\ell_1,\ldots,\ell_d$, compute the mean of this polynomial by
substituting
\[
         x^h\ \longmapsto\
     \prod_{a=1}^d\sum_i P_1(\ell_a,i)(1-q_i)^h .
\]
This is exact by independence. Rounding each row moment and each
partial product down to a multiple of $1/B$ loses at most $2d/B$
per monomial since all factors lie in $[0,1]$. Thus an interval of
radius
\[
       \epsilon(4+\epsilon)+\frac{2d}{B^3}\sum_h|c_h|
\]
around the computed value suffices before multiplication by
$(1-t)^{-2m}$. The checker verifies that this radius is below
$10^{-17}$. All subsequent expectations use the sorted tuples
described above. Appendix~\ref{ap:check} gives the rounding details.
For each of these trials the upper endpoint of \eqref{eq:recursive}
lies strictly below the stated decimal.
\end{proof}

Harangi's Table~5 in \cite{H} gives $0.45078520944$ for degree
three at five steps. The first row of Table~\ref{tab:multi} uses the same interpolation inequality at greater depth.

\section{Reproducing the numerical bounds}\label{ap:check}
The main programs verify the finite inequalities for the theorems and interpolation bounds in this paper. All trial points and partitions are supplied. No optimization or random sampling is needed. Run the following command from the directory containing \code{verify/} in the supplementary material.
\begin{center}
  \code{python3 -B verify/check.py}
\end{center}
Use Python 3.11 or later and its standard library, keeping assertions enabled. The optional argument \code{high}, \code{18} or \code{19} selects a single part. The complete transcript is in \code{verification/standard.log}.

\lead{The small-degree comparison}
For each $3\le d\le20$, \code{roots.py} brackets $q_*$ by checking $\lambda>1$ at $3/(D+3)$ and opposite signs of $f$ there and at $2/3$. After 106 bisections it checks the sign of $\chi_d-1$, the two bounds following \eqref{eq:typeII} and numerical consistency of the identities in Appendix~\ref{ap:min}. For $3\le d\le19$ it also verifies positivity of the three masses and evaluates Harangi's bound directly at $v=1/25000$. For instance,
\[
 \rho_{19}\le B(v)/\log\lambda<0.2005961242619252
           <0.2005961242696851<A_{19}.
\]
The left estimate bounds $\rho_{19}$ from above. The right estimate bounds the prediction from below.

\lead{Guide to the programs}
\begin{itemize}
 \item \code{comparison.py} checks the greedy and both second moment columns of Table~\ref{tab:lower} as explained in Appendix~\ref{ap:second}. The accompanying notes and the source of the local folding bounds have separate verifiers. The guide in \code{README.md} lists them by column.
 \item \code{roots.py}, \code{finite.py} and \code{infinite.py} check Appendices~\ref{ap:roots} and~\ref{ap:scalar}. The finite degree groups cover $20,\ldots,999$ consecutively. The two uniform tests use 13 intervals in the moment and 177 intervals in the integration variable for all $d\ge1000$.
 \item \code{stationary.py} checks \eqref{eq:other} and Table~\ref{tab:excess}. After 135 bisections for $q_*$ it brackets $R_A$ in $[9/10,1]$ and then the zero of $\Sigma_{\rm b}$ between the upper endpoint for $R_A$ and $1$, with 105 bisections each. The inner equation for $x$ uses $[10^{-6},3]$ and 143 bisections for a point input, 90 for an interval input. The final signs at both endpoints are checked in every bisection.
 \item \code{twostep.py} evaluates the two-step column of Table~\ref{tab:multi} using \code{trials.json}. The entries \code{L}, \code{m}, \code{r} and the weights have denominator $10^{14}$. They give the activity $b$, exponent, grid ratio $\theta$ and masses in order, ending with $p_\infty$. To enclose $e^u$ it checks $|u|\le4$, evaluates the degree-50 Taylor polynomial at $u/8$ with remainder at most $2/(2^{51}51!)<10^{-54}$, and raises the enclosure to the eighth power.
 \item \code{levels.py} checks the deepest trials in Table~\ref{tab:multi} using \code{levels.json} and the calculation in Appendix~\ref{ap:rows}. For each exponential the argument $u$ satisfies $|u|\le5$. The same Taylor bound as above applies to $u/16$, after which the enclosure is raised to the sixteenth power.
 \item \code{uppers.py} verifies the marginal ranges and all corner bounds of Appendix~\ref{ap:overlap}. Each partition is a binary tree. Every internal node bisects a specified coordinate and every leaf consumes one row of trial data. Both lists must be exhausted exactly.
 \item \code{param.py} encloses the parameters in Table~\ref{tab:plant}. The opposite signs at the two ends of each bisection bracket certify existence. Algebraic identities used to simplify the rate are proved separately. The interval consistency tests for these identities also detect transcription errors.
 \item \code{moment.py} checks Appendix~\ref{ap:near}. The script \code{roughcert.py} verifies the constants of Appendix~\ref{ap:far}, calls \code{curvature.py} and \code{planes.py} for Appendix~\ref{ap:projection}, and verifies the final comparison in each group.
\end{itemize}

\lead{Second implementation}
With \code{python-flint} 0.9.0 installed, run
\begin{center}
  \code{python3 -B verify/check.py arb}
\end{center}
For Table~\ref{tab:lower} the program \code{comparison\_arb.py} isolates all complex roots of the stationary polynomial and checks the entropy at each real interior candidate. The script \code{check\_arb.py} recomputes the two-step column of Table~\ref{tab:multi} using ball arithmetic and exact polynomial powers. For the small degrees it bisects the direct entropy $H(p_q)-dH(r_{p_q})/2$ and uses the simplified $V(v),E(v)$ from Appendix~\ref{ap:strict}. For Appendix~\ref{ap:further} it normalizes the weights $xB(x),xR^D,x^2,\ldots,x^d$ with their binomial multiplicities and computes the two entropies directly. For Appendix~\ref{ap:scalar} it uses first derivatives and monotonicity on a different subdivision. For degrees 18 and 19, \code{check\_boundary\_arb.py} uses power series for the overlap gradients, direct diagonalization in the curvature test and ball arithmetic for the convolutions, with orders 76 and eight in the two series of Appendix~\ref{ap:projection}.

For Table~\ref{tab:multi} the optional \code{levels\_arb.py} uses 960-bit ball arithmetic and a different polynomial for the first vertex average. It interpolates $(1+(b-1)x)^{m_1}$ at the $N=194$ shifted Chebyshev roots. On the shifted Bernstein ellipse of parameter $R=13/10$ the base has positive real part and modulus below 42, as $1<b<40$. The interpolation error is at most $168R^{1-N}/(R-1)$. Indeed the Chebyshev coefficients for $j>0$ have modulus at most $84R^{-j}$ by the Laurent expansion on the circle, and each higher Chebyshev mode interpolates to zero or to a signed lower mode at the roots. Summing twice the tail from $N$ proves the bound.

\subsection{Integer enclosures}
The module \code{iv.py} stores interval endpoints as integers in units $10^{-54}$. It rounds outwards by integer division and integer square roots. The same units are used for the moment convolutions in Appendix~\ref{ap:projection}. For the few exponentials at $0\le x\le10$ in \code{infinite.py}, sum the Taylor series through order 40 and bound the tail by twice the next term, since the ratios are at most $10/42$ thereafter.

To evaluate $\log x$ for rational $x>0$, write $x=2^k u$ with $1\le u<2$ and let $v=(u-1)/(u+1)$. Then
\[
  \log u=2\sum_{j=0}^{79}\frac{v^{2j+1}}{2j+1}+R,\qquad
 0\le R\le \frac{2(1/3)^{161}}{161(1-1/9)}<2^{-246}.
\]
The same bound with $v=1/3$ gives $\log 2$. For the internal unit $h=2^{-246}$ round each product and division downwards. The error in $v$ is at most $h$ and in its square at most $2h$. The odd powers retain error at most $2h$, since the inherited errors contribute at most $2h/9+2h/3$ and rounding adds at most $h$. Each divided term therefore costs at most $3h$, giving total error at most $481h<600h$ including the tail. For each endpoint the program checks $600(1+|k|)2^{-246}<10^{-54}$. After flooring the approximation to $k\log2+\log u$ in the external units, subtract one more unit at the lower end and add two at the upper end. This covers either sign of $k$.

\end{document}